\documentclass[11pt]{article}
\usepackage[T1]{fontenc}
\usepackage{lmodern}

\usepackage{amsmath,amsthm,amssymb}
\usepackage[dvipsnames]{xcolor}
\usepackage{enumerate}
\usepackage{graphicx}
\usepackage{cite}
\usepackage{comment}
\usepackage{oands}
\usepackage{tikz}
\usepackage{changepage}
\usepackage{bbm}
\usepackage{mathtools}
\usepackage[margin=1in]{geometry}
\usepackage{enumitem}
\usepackage{todonotes}
\usepackage{accents}
\usepackage{mathrsfs}

\usepackage[pdftitle={SDP exponent for triangulations},
  pdfauthor={Jacopo Borga},
colorlinks=true,linkcolor=NavyBlue,urlcolor=RoyalBlue,citecolor=PineGreen,bookmarks=true,bookmarksopen=true,bookmarksopenlevel=2,unicode=true,linktocpage]{hyperref}

\theoremstyle{plain}
\newtheorem{thm}{Theorem}[section]
\newtheorem{cor}[thm]{Corollary}
\newtheorem{lem}[thm]{Lemma}
\newtheorem{prop}[thm]{Proposition}

\def\@rst #1 #2other{#1}
\newcommand\MR[1]{\relax\ifhmode\unskip\spacefactor3000 \space\fi
  \MRhref{\expandafter\@rst #1 other}{#1}}
\newcommand{\MRhref}[2]{\href{http://www.ams.org/mathscinet-getitem?mr=#1}{MR#2}}

\theoremstyle{definition}
\newtheorem{defn}[thm]{Definition}
\newtheorem{remark}[thm]{Remark}
\newtheorem{ques}[thm]{Question}

\numberwithin{equation}{section}

\def\alb#1\ale{\begin{align*}#1\end{align*}}
\def\allb#1\alle{\begin{align}#1\end{align}}
\newcommand{\eqb}{\begin{equation}}
\newcommand{\eqe}{\end{equation}}
\newcommand{\eqbn}{\begin{equation*}}
\newcommand{\eqen}{\end{equation*}}

\newcommand{\BB}{\mathbbm}

\newcommand{\op}{\operatorname}

\newcommand{\bd}{\mathbf}

\newcommand{\frk}{\mathfrak}

\newcommand{\wt}{\widetilde}

\newcommand{\mcl}{\mathcal}

\newcommand{\bdy}{\partial}

\newcommand{\el}{l}

\newcommand{\dist}{\op{d}}

\newcommand{\LDP}{\op{LDP}}
\newcommand{\LDPM}{\mathcal{L}}
\newcommand{\cntZ}{\mathsf Z}
\newcommand{\cntL}{\mathsf L}
\newcommand{\cntR}{\mathsf R}
\newcommand{\cntX}{\mathsf X}

\newcommand{\eqd}{\stackrel{\mathrm d}{=}}
 
\let\originalleft\left
\let\originalright\right
\renewcommand{\left}{\mathopen{}\mathclose\bgroup\originalleft}
\renewcommand{\right}{\aftergroup\egroup\originalright}

\let\originalsim\sim
\renewcommand{\sim}{{\originalsim}} 

\usepackage[capitalise,noabbrev]{cleveref}

\title{Tightness of longest directed path distances in bipolar-oriented planar maps}
\date{ }
\author{
\begin{tabular}{c} Jacopo Borga\footnote{jborga@mit.edu} \\[-3pt]\small MIT \end{tabular} 
\begin{tabular}{c} Ewain Gwynne\footnote{ewain@uchicago.edu} \\[-3pt]\small University of Chicago \end{tabular} 
\begin{tabular}{c} Oriol Solé-Pi\footnote{oriolsp@mit.edu} \\[-3pt]\small MIT \end{tabular}
}

\begin{document}

\maketitle

\begin{abstract}
    We study infinite bipolar-oriented planar maps with Boltzmann weights depending on the left and right boundary lengths of their faces. Such maps belong to the $\gamma$-Liouville quantum gravity (LQG) universality class for $\gamma \in (0,\sqrt 2)$.  We show that appropriately re-scaled longest directed path distances on such maps are tight with respect to a Gromov-Hausdorff-like topology. Each possible subsequential limit is positive definite, satisfies the reverse triangle-inequality, can be realized as a measurable function of a $\gamma$-LQG cone decorated by an SLE$_{16/\gamma^2}$ curve, and is translation invariant in law. The (subsequential) limit can be thought of as a directed version of the $\gamma$-LQG metric or, alternatively, an LQG analog of the directed landscape. 

    We also obtain exact expressions for the exponents governing the lengths of longest increasing subsequences in several models of random permutations related to bipolar-oriented planar maps. These include Baxter permutations, strong-Baxter permutations, plane permutations and Schnyder wood permutations. 
\end{abstract}

\tableofcontents

\bigskip

\noindent\textbf{Acknowledgments.} We thank Johannes B\"aumler for helpful discussions which inspired the proof of \eqref{eq:concentration_LDP2} in  Proposition~\ref{prop:concentration_around_median}. J.B.\ was partially supported by NSF grant DMS-2441646 and an Alfred P.\ Sloan Research Fellowship. E.G. was partially supported by NSF grants DMS-2245832 and DMS-2550535. Part of this project was discussed during the workshop \emph{New Interactions between Probability and Geometry} at IPAM in January 2026. We thank the organizers of the workshop and IPAM for their hospitality.

\medskip 

\noindent\textbf{AI usage statement.} An AI tool was used for literature search and during the revision of this manuscript to check for possible errors, typographical mistakes, and language issues. It was not used to develop the mathematical ideas, results, or proofs.  All suggested changes were reviewed by the authors, who take full responsibility for the final content of the paper.

\section{Introduction}

\subsection{Overview}

A planar map is a connected graph drawn in the complex plane $\BB C$ in such a way that no two edges cross, viewed modulo orientation-preserving homeomorphisms. Many models of random planar maps are believed to converge, in certain topologies and under appropriate scaling, to $\gamma$-Liouville quantum gravity ($\gamma$-LQG) surfaces with parameter $\gamma \in (0,2]$. There is a vast literature concerning Liouville quantum gravity surfaces and their connections to random planar maps: see, e.g., the expository articles~\cite{sheffield-icm,gwynne-ams-survey,bp-lqg-notes}. Random planar maps that are believed to converge to $\gamma$-LQG are said to be in the \textbf{$\gamma$-LQG universality class}. For example, uniform planar maps belong to the $\sqrt{8/3}$-LQG universality class, uniformly sampled planar maps decorated by spanning trees belong to the $\sqrt{2}$-LQG universality class, and uniformly sampled planar maps decorated by a bipolar orientation belong to the $\sqrt{4/3}$-LQG universality class.

There are several different senses in which random planar maps are believed to converge to LQG. The simplest of these modes of convergence to formulate (but certainly not the simplest to prove) is as follows. One can ask for Gromov-Hausdorff convergence of random planar maps, equipped with their appropriately re-scaled graph distance, to $\gamma$-LQG surfaces, equipped with their canonical metric, as constructed in~\cite{dddf-lfpp,gm-uniqueness}. So far, this type of convergence has been established only for uniform random planar maps with various local constraints toward $\sqrt{8/3}$-LQG; see, e.g.,~\cite{legall-uniqueness,miermont-brownian-map}. 
More precisely, these works show that uniform planar maps converge in the Gromov-Hausdorff sense to so-called Brownian surfaces, which were shown to be equivalent to $\sqrt{8/3}$-LQG surfaces in~\cite{lqg-tbm1,lqg-tbm2}. 

For planar maps in the $\gamma$-LQG universality class for $\gamma\not=\sqrt{8/3}$, graph distances are much less well understood. The appropriate scaling for graph distances in this case is expected to be $n^{-1/d_\gamma}$, where $d_\gamma$ is the Hausdorff dimension of the $\gamma$-LQG metric, but this dimension is not known explicitly for $\gamma\not=\sqrt{8/3}$. 
Moreover, tightness of re-scaled graph distances has not been established for any random planar map models in the $\gamma$-LQG universality class when $\gamma\not=\sqrt{8/3}$. 

Nevertheless, some models of random planar maps have been shown to converge to $\gamma$-LQG for general $\gamma\in (0, 2)$ in other senses, which are not directly connected to any notion of distances on the map. These include convergence under various embeddings into the plane~\cite{hs-cardy-embedding,gms-tutte} and mating-of-trees convergence; see the survey~\cite{ghs-mating-survey}. 
  
In this paper, we will study a class of models of bipolar-oriented random planar maps (Definition~\ref{def-bipolar}), which belong to the $\gamma$-LQG universality class for any $\gamma\in (0, \sqrt 2)$. These maps are equipped with two natural notions of \textbf{directed distance}, corresponding to the maximal and minimal lengths of directed paths joining two points (Definition~\ref{def-ldp-edges}). Note that these notions of directed distance do not correspond to metrics; they are distances only in the sense that they are defined by optimizing over paths. 

We will show (Theorem~\ref{thm:main-res}) that the infinite-volume versions of the above bipolar-oriented random planar maps, equipped with their suitably re-scaled longest directed path distance, are tight with respect to a Gromov-Hausdorff-like topology, which we introduce in Section~\ref{sect:defn-top+disc} -- we cannot work with the ordinary Gromov-Hausdorff topology since directed distances do not define a metric. We will also show that every possible subsequential limit satisfies the reverse triangle-inequality, is positive definite, can be realized as a measurable function of a $\gamma$-LQG cone decorated by an SLE$_{16/\gamma^2}$ curve, and is translation invariant in law.

One can think of the (subsequential) limiting object as a directed version of the $\gamma$-LQG metric, or equivalently as an LQG analog of the directed landscape of~\cite{dov-dl}; see the discussion at the end of Section~\ref{sect-main-res-sta} for more explanations. We expect that the subsequential limit is unique; proving this is a goal for future work. We also expect that analogous tightness statements hold for shortest directed path distances, but in this paper we treat only the longest directed path case. 

Along the way, we will also determine the asymptotic behavior of the longest increasing subsequence for various models of random permutations which are closely related to bipolar orientations (Section~\ref{sect-applications-examples}). These include uniform Baxter permutations, strong-Baxter permutations, plane permutations and Schnyder wood permutations.

Our proofs build on earlier works~\cite{bg-bipolar-directed, bgw-bipolar-universality} that establish various integrability properties for directed distances in bipolar-oriented random planar maps; see, for instance, Proposition~\ref{prop-cell-ldp} below. We also build on the work~\cite{davit-oriol-bipolar-joint} which establishes (joint) mating-of-trees convergence for the random bipolar oriented maps (and their reflected maps) studied in this paper; see, for instance, Proposition~\ref{prop:Wn-convergence}. Novel contributions of the present paper include defining a suitable topology of convergence, proving concentration bounds for longest directed path distances, and establishing the desired properties of the subsequential limit.

\subsection{Weighted bipolar-oriented planar maps and LDP-distances}\label{sect:orient}

\begin{defn} \label{def-bipolar}
A \textbf{directed planar map} is a planar map together with an orientation on its edges. The orientation is \textbf{acyclic} if there are no directed cycles. The orientation is \textbf{bipolar} if it is acyclic and has at most one \textbf{source} (vertex with only outgoing edges) and  at most one \textbf{sink} (vertex with only incoming edges).\footnote{For a finite planar map, an acyclic orientation always has at least one source and at least one sink, but for an infinite planar map, the source, the sink, or both, can be ``at $\infty$''.}
See the map on the left-hand side of Figure~\ref{fig-bipolar} for an illustration.
\end{defn}

For a finite planar map $\frk m$, the \textbf{external face} is the unbounded complementary connected component of the union of the edges of $\frk m$.
For a finite bipolar-oriented planar map with exactly one source and one sink, we always assume that both the sink and the source are on the boundary of the external face.
We write $\mcl V(\frk m)$, $\mcl E(\frk m)$, and $\mcl F(\frk m)$ for the sets of vertices, edges, and faces of $\frk m$, respectively, with the external face omitted from $\mcl F(\frk m)$ whenever one is specified.

\begin{defn} \label{def-ldp-edges}
For a directed planar map $\frk m$ and edges $e,f\in \mcl E (\frk m)$, we write $\op{LDP}_{\frk m}(e,f)$ 
(resp.\ $\op{SDP}_{\frk m}(e,f)$) for the \textbf{length of the longest} (resp.\ \textbf{shortest}) \textbf{directed path} in $\frk m$ whose first edge is $e$ and whose last edge is $f$, if at least one such path exists.\footnote{In this paper, we introduce LDP- and SDP-distances on edges rather than on vertices, as considered in earlier work; see, for example,~\cite{bgw-bipolar-universality}. One of the reasons this is advantageous for us is that the KMSW procedure introduced below is a bijection between the steps of a walk $\mathcal Z$ and the edges of the corresponding map (and not the vertices). {We remark that, starting from LDP- and SDP- distances on vertices, one could also define $\LDP_\mathfrak m(e,f)$ and $\op{SDP}_\mathfrak m(e,f)$ for all $e\neq f$ simply as $1 + \LDP_\mathfrak m(e^+ , f^-)$ and  $1 + \op{SDP}_\mathfrak m(e^+ , f^-)$, respectively. Here, the $-$ and $+$ superscripts indicate the starting and ending points of each edge, in that order.}} 
If there is no directed path from $e$ to $f$, we instead write $\op{LDP}_{\frk m}(e,f) = -\infty$ and $\op{SDP}_{\frk m}(e,f) = \infty$. Here, by the length of a path starting at $e$ and ending at $f$, we mean the number of edges it contains other than $e$. For example, under this convention, $\op{LDP}_{\frk m}(e,e)=\op{SDP}_{\frk m}(e,e)=0$ for every edge $e\in \mcl E (\frk m)$. 
\end{defn}

We now recall the setting of \cite{bgw-bipolar-universality}. Whenever we speak about \emph{left} and \emph{right}, we always refer to left and right with respect to the orientation of the map (and not with respect to how we draw the map on the plane).
For each face $f$ of a finite planar map with a bipolar orientation, 
the boundary of $f$ contains a unique source $s_f$ and a unique sink $t_f$. 
The boundary of $f$ can then be decomposed into two directed paths from $s_f$ to $t_f$: 
a left boundary path and a right boundary path; i.e.\ the left (resp.\ right) boundary path is the one which lies to the left (resp.\ right) if we stand at the source $s_f$ and look toward the sink $t_f$. 
We say that a face $f$ is of \textbf{type} $(a,b)$ if the left boundary path has $a$ edges 
and the right boundary path has $b$ edges.

\begin{defn}[Random weighted bipolar-oriented planar maps]\label{defn:doub-or-map-1}
    Fix $n,\el,r\in \BB Z_{\geq 1}$.
	Let $\frk M_n=\frk M_{n,\el,r}$ denote the set of planar maps with a bipolar orientation having $n$ total edges, $\el $ left boundary edges, and $r $ right boundary edges. Assume that $\frk M_n$ is nonempty (see \cite[Theorem 6]{kmsw-bipolar} for some conditions).
    Fix also some weights
    \begin{equation}\label{eq:defn-weights}
        \omega_{a,b}\ge 0
    \qquad \text{ for all } (a,b)\in\BB Z^2_{\geq 1},
    \end{equation}
    and let $\Omega=(\omega_{a,b})_{a,b\geq 1}$.
    
  	The \textbf{random $\Omega$-weighted bipolar-oriented planar map} $M_n$ of size $n$  (and with $\el $ left boundary edges and $r $ right boundary edges) 
    is the random directed map with distribution:
	\begin{equation}\label{eq:distr-stbilized}
		\BB P(M_n = \frk m_n) = 
		\begin{cases}
			\frac{\prod_{a,b\geq 1} (\omega_{a,b})^{f_{a,b}(\frk m_n)}}{C_{n,\el,r}},\qquad \text{if $\frk m_n\in\frk M_n$,}\\[4pt]
			0,\qquad\qquad\qquad\qquad\quad\,\,\,\,\,\,\text{otherwise,}
		\end{cases}
	\end{equation}
    where $f_{a,b}(\frk m_n)$ denotes the number of faces of type $(a,b)$ and $C_{n,\el,r}>0$ is a normalizing constant.\footnote{We are implicitly assuming that the weights are so that $\prod_{a,b\geq 1} (\omega_{a,b})^{f_{a,b}(\frk m_n)}>0$ for at least one $\mathfrak m_n\in\frk M_n$.}
\end{defn}

For the rest of the paper, we fix a choice of weights $\Omega=(\omega_{a,b})_{a,b\geq 1}$ such that there exists $\eta\in(0,1)$ with
    \begin{equation}\label{eq:ass-weights-1}
        \sum_{a,b\geq 1}
    \bigl(a^{2+\eta}+b^{2+\eta}\bigr)\,
    \omega_{a,b}
    <\infty
    \end{equation}
    and
    \begin{equation}\label{eq:ass-weights-2}
    \sum_{a,b\geq 1}
    (a-1)\,\omega_{a,b}
    =
    \sum_{a,b\geq 1}
    (b-1)\,\omega_{a,b}
    =
    1.
    \end{equation}
We also require that there exists $a\neq b$ such that
\begin{equation}\label{eq:ass-weights-3}
    \omega_{a,b}\neq 0.
\end{equation}
We provide various concrete examples covered by our framework in Section~\ref{sect-applications-examples}.
The two assumptions \eqref{eq:ass-weights-1}-\eqref{eq:ass-weights-2} ensure that there exists a centered probability distribution
$\nu=(\nu(x,y))_{(x,y)\in\mathcal I}$  with marginals having finite $(2+\eta)$-moments on the set
\[
\mathcal I=\{(1,-1)\}\cup \{(-x,y):x,y\in \mathbb Z_{\ge 0}\}
\] 
defined as follows:
\begin{equation}\label{eq:nu-distrib}
    \nu(x,y)=
    \begin{cases}
    c \, \omega_{y+1,-x+1}, & \text{if } (x,y)\in \mathcal I \setminus\{(1,-1)\}, \\
    c, & \text{if } (x,y)=(1,-1).
    \end{cases}
\end{equation}
where
$c=\left(1+\sum_{a,b\geq 1}\omega_{a,b}\right)^{-1}<\infty$.
Hence, setting $(L,R)\sim \nu$, we have that
\begin{equation}\label{eq:exp-var-coord}
    \BB{E}[L]=\BB{E}[R]=0,
\qquad
0<\sqrt{\BB{V}ar(L)}=:\sigma_L<\infty,
\qquad
0<\sqrt{\BB{V}ar(R)}=:\sigma_R<\infty,
\end{equation}
as well as 
\begin{equation}\label{eq:moment-assumption}
\BB{E}[|L|^{2+\eta}]<\infty\quad\text{ and }\quad\BB{E}[|R|^{2+\eta}]<\infty.
\end{equation}
Moreover, thanks to the assumption in \eqref{eq:ass-weights-3},
\begin{equation}\label{eq:defn-corr}
    \op{Cov}(L,R)=\rho\,\sigma_L\sigma_R
\quad \text{for some } \quad \rho=\rho(\Omega)\in(-1,0).
\end{equation}
For the rest of the paper, we also fix $\gamma\in(0,\sqrt{2})$ so that
\begin{equation}\label{eq:rho-corr}
	\rho=-\cos(\gamma^2\pi/4)\in (-1,0).
\end{equation}

The map $M_n$ in \eqref{eq:distr-stbilized} can be encoded via the \textbf{KMSW bijection} of Kenyon, Miller, Sheffield, and Wilson~\cite{kmsw-bipolar} by a (conditioned) walk with i.i.d.\ increments in $\mcl I$
distributed as $(L,R)$; see Definition~\ref{def-kmsw} and Lemma~\ref{lem:walk-encoding}. This encoding will be a fundamental tool for our results.

The \textbf{infinite $\Omega$-weighted bipolar-oriented planar map}  is a {random} infinite bipolar-oriented planar map $(M_{-\infty,\infty},\lambda_0 )$, equipped with a directed root edge $\lambda_0$, with no source or sink (the source is at $-\infty$ and the sink is at $\infty$). By \cite[Proposition 2.11]{bgw-bipolar-universality-prelim}, there exist fixed left and right boundary lengths $\ell,r$ and an increasing sequence of sizes $n_k\to\infty$ such that random $\Omega$-weighted bipolar-oriented planar maps with $n_k$ edges and these boundary lengths, rooted at a uniformly chosen edge, converge to $(M_{-\infty,\infty},\lambda_0)$ in the (directed) Benjamini–Schramm~\cite{Benjamini-Schramm-topology} local topology. The limiting law is the same for every boundary pair and size sequence satisfying the hypotheses of that proposition.

As we will see in Section~\ref{sect:KMSW}, the bi-infinite version of the KMSW bijection identifies the rooted map $(M_{-\infty,\infty},\lambda_0)$ with an (unconditioned) bi-infinite walk
\begin{equation}\label{eq:inf-walk-encoding-intro}
    \mcl Z:\BB Z\to \BB Z^2
\end{equation}
with i.i.d.\ increments in $\mcl I$ distributed as $(L,R)$. Here and below, we index the walk so that the root edge $\lambda_0$ is the time $0$ edge and fix the additive constant by taking $\mcl Z_0=0$. Thus, the KMSW bijection can be used in either direction: starting from $\mcl Z$ one constructs $M_{-\infty,\infty}$, while $(M_{-\infty,\infty},\lambda_0)$ determines the increments of $\mcl Z$. More precisely, at each time $i\in\BB Z$, the increment $\mcl Z_i-\mcl Z_{i-1}$ corresponds to an oriented edge
$\lambda_i=(\lambda_i^-,\lambda_i^+)$ of $M_{-\infty,\infty}$, and $i\mapsto\lambda_i$ is a bijection from $\BB Z$ to $\mcl E(M_{-\infty,\infty})$.

We will also consider the \textbf{reflected KMSW bijection}. Fix an orientation-reversing homeomorphism $\varrho:\BB C\to\BB C$ and apply the same bi-infinite KMSW bijection to the reflected map $\varrho(M_{-\infty,\infty})$, rooted at $\varrho(\lambda_0)$. Exchanging the two coordinates of the resulting KMSW walk gives a bi-infinite walk
\begin{equation}\label{eq:inf-walk-encoding-dual-intro}
    \wt{\mcl Z}\mathrel{=}(\wt{\mcl L},\wt{\mcl R}):\BB Z\to\BB Z^2,
\end{equation}
indexed so that $\varrho(\lambda_0)$ is the time $0$ edge and centered by fixing $\wt{\mcl Z}_0=0$. The increments of $\wt{\mcl Z}$ are i.i.d.\ in $-\mcl I$ and distributed as $(-L,-R)$. For each $i\in\BB Z$, let
$\wt\lambda_i=(\wt\lambda_i^-,\wt\lambda_i^+)\in\mcl E(M_{-\infty,\infty})$ be the preimage under $\varrho$ of the edge of $\varrho(M_{-\infty,\infty})$ corresponding to time
$i$ in the reflected exploration. Then $\wt\lambda_0=\lambda_0$, and $i\mapsto\wt\lambda_i$ is also a bijection from $\BB Z$ to
$\mcl E(M_{-\infty,\infty})$. In particular, $\mcl Z$ and $\wt{\mcl Z}$ give two KMSW orderings of the edges of the same map; see Section~\ref{sect-discr-flow} for further details.

\medskip

For $a,b\in\BB Z$ with $a\leq b$, let $M_{a,b}$ be the submap\footnote{To be precise, this is a map with some missing edges on the boundary following our Definition~\ref{defn:planar-map-with-missing-edges}. See the precise  definition of the KMSW bijection in Definition~\ref{def-kmsw} for more details.} of $(M_{-\infty,\infty},\lambda_0 )$ explored by the primal KMSW bijection between time $a$ and time $b$. In other words, $M_{a,b}$ is the directed map obtained by applying the KMSW bijection of Definition~\ref{def-kmsw} to the walk $\mcl Z|_{[a,b]}$, where $\mcl Z$ is the same $\BB Z^2$-valued walk in \eqref{eq:inf-walk-encoding} encoding the infinite bipolar-oriented map $M_{-\infty,\infty}$. 
The map $M_{a,b}$ need not be bipolar-oriented since, for a vertex on the boundary of $M_{a,b}$, it could be that all of the incoming (or outgoing) edges for this vertex are not contained in $M_{a,b}$; see, for instance, the map $\frk{m}_7$ in Figure~\ref{fig-kmsw}. However, $M_{a,b}$ is believed to exhibit the same behavior in the bulk as an $\Omega$-weighted bipolar-oriented planar map of size $n$. In terms of LQG, the map $M_{a,b}$ is the discrete analog of a mated-CRT map cell; and for this reason, we will often call $M_{a,b}$ a \textbf{cell}.

We define the \textbf{LDP-diameter} of $M_{a,b}$ as follows
\begin{equation}\label{eq-defn-diameter}
    \LDPM(M_{a,b}) := \sup\left\{ \op{LDP}_{M_{a,b}}(e,f): e,f\in \mcl E(M_{a,b}) \right\},
\end{equation}
where here we recall that {$\op{LDP}_{M_{a,b}}(e,f) = -\infty$ if there is no directed path in $M_{a,b}$ from $e$ to $f$.}

The main key input from~\cite{bgw-bipolar-universality} is the following result.

\begin{prop}[{\cite[Corollary 1.12]{bgw-bipolar-universality}}]\label{prop-cell-ldp}
Set
\begin{equation}\label{eq:defn-alpha}
    \alpha=\alpha(\gamma):=\frac{2}{4-\gamma^2}.
\end{equation}
For each $\delta \in (0,1)$, there exists $C = C(\delta) >1$ such that for each $n\in\BB Z_{\geq 1}$, it holds with probability at least $1-\delta$ that 
\eqb  \label{eqn-cell-ldp}
 C^{-1} n^{\alpha} \leq \LDPM(M_{0,n})+1 \leq C n^{\alpha}.  
\eqe  
\end{prop}

\subsection{The scaling limit of weighted bipolar maps in the Peanosphere sense}\label{sect-peano-scaling}

It is possible to argue, using the KMSW bijection and  the mating-of-trees theory~\cite{wedges}, that the infinite $\Omega$-weighted bipolar-oriented planar map $M_{-\infty,\infty}$ should be in the universality class of $\gamma$-LQG with $\gamma$ as in~\eqref{eq:rho-corr}. We now make this claim a bit more precise. This will also give us the opportunity to introduce the main objects we will consider later to define the scaling limit for LDP distances in $M_{-\infty,\infty}$.

Fix $\gamma\in (0,\sqrt{2})$ as in \eqref{eq:rho-corr} and set
\begin{equation}\label{eq:defn-theta-tilde}
	\kappa=16/\gamma^2\in(8,\infty) \qquad\text{and}\qquad
	\wt \theta=\frac{\pi \gamma^2}{4-\gamma^2}\in(0,\pi).
\end{equation}

Let $\Phi$ be a random generalized function on $\BB C$ corresponding to a  $\gamma$-Liouville quantum cone $(\BB C, \Phi, 0, \infty)$, and let $\mu_\Phi$ be its associated $\gamma$-LQG area measure and $\nu_\Phi$ be its associated $\gamma$-LQG length measure. We will review the most important properties of these objects in Section~\ref{sec-intro-lqg-area}, but for now, the reader can just think of $\mu_\Phi$ as a random, non-atomic, locally finite Borel measure on $\BB C$, with infinite total mass and which assigns positive mass to every nonempty open subset of $\BB C$. Similarly, the reader can think of $\nu_\Phi$ as a random, non-atomic, locally finite measure which assigns an LQG length to segments of the SLE-type curves arising below, with every non-trivial segment having positive length.

Let $\Psi$ be a whole-plane GFF independent of $\Phi$. Let $\eta,\wt\eta : \BB R\to\BB C$ be  two space-filling counterflow lines of $\Psi$ with angles 0 and $\wt \theta- \pi$, both of parameter $\kappa$, in the sense of~\cite{ig4}. In particular, $\eta$ and $\wt\eta$ are two (coupled) space-filling SLE$_{\kappa}$.  We will review the definition of these random curves in Section~\ref{sect:LQG-SLE}, but for now, the reader can just think
of $\eta$ and $\wt\eta$ as a pair of (coupled) random non-self-crossing space-filling curves in $\BB C$, each visiting almost
every point of $\BB C$ exactly once.

We parametrize each of $\eta$ and $\wt\eta$ by $\mu_\Phi$-LQG mass, i.e., for all $a,b\in\BB R$ with $a<b$,
\begin{equation*}
	\mu_\Phi(\eta([a,b])) = \mu_\Phi(\wt\eta([a,b])) = b-a,
\end{equation*}
and $\eta(0)=\wt\eta(0)=0$.

Recall the discrete bi-infinite walks $\mcl Z$ and $\wt{\mcl Z}$ encoding $M_{-\infty,\infty}$ from \eqref{eq:inf-walk-encoding-intro} and \eqref{eq:inf-walk-encoding-dual-intro}. We now introduce their continuum counterparts.

\begin{figure}[t]
\begin{center}
\includegraphics[width=\textwidth]{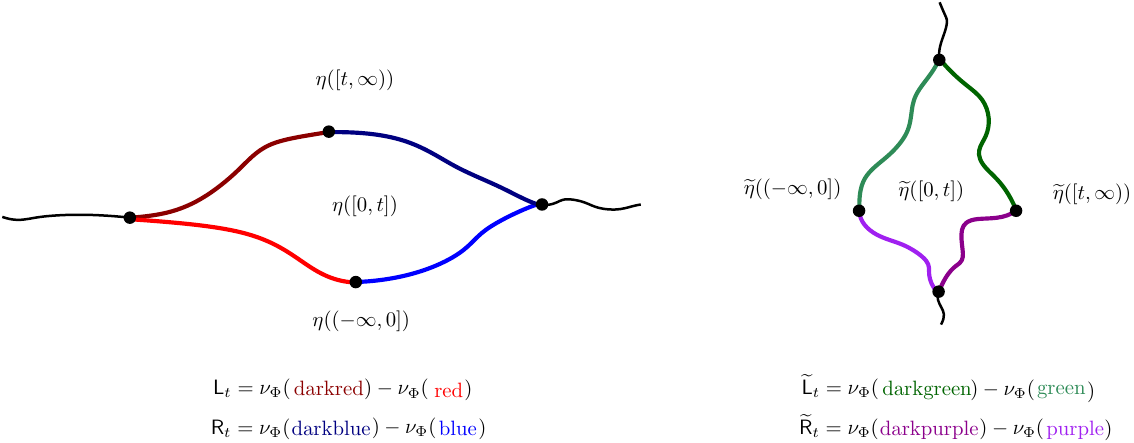}  
\caption{\label{fig-mating-BM} 
\textbf{Left:} Illustration for the mating-of-trees boundary length process $\cntZ=(\cntL,\cntR)$ in \eqref{eq:moft-bm-1}. \textbf{Right:} Illustration for the mating-of-trees boundary length process $\wt \cntZ=(\wt \cntL, \wt \cntR)$ in \eqref{eq:moft-bm-2}.} 
\end{center}
\end{figure}

Let 
\begin{equation}\label{eq:moft-bm-1}
    \cntZ=(\cntL,\cntR):\BB R\to\BB R^2
\end{equation}
be the mating-of-trees boundary length process associated with $(\Phi,\eta)$. More precisely, $\cntL_t$ (resp.\ $\cntR_t$) records the net change, relative to time $0$, in the $\nu_\Phi$-LQG length of the left (resp.\ right) outer boundary of $\eta((-\infty,t])$. For example, $\cntL_t$ is the $\nu_\Phi$-length of the portion of the left outer boundary of $\eta((-\infty,t])$ that is not contained in the left outer boundary of $\eta((-\infty,0])$, minus the $\nu_\Phi$-length of the portion of the latter boundary that is not contained in the former; see the left-hand side of Figure~\ref{fig-mating-BM}. We define 
\begin{equation}\label{eq:moft-bm-2}
    \wt {\cntZ}=(\wt{\cntL},\wt{\cntR}):\BB R\to\BB R^2
\end{equation}
analogously using $\wt\eta$ in place of $\eta$. For both explorations, left and right are to be interpreted with respect to the original embedding; see the right-hand side of Figure~\ref{fig-mating-BM}.

By the mating-of-trees theorem \cite[Theorem 1.9]{wedges}, each of $\cntZ$ and $\wt{\cntZ}$ is, up to a deterministic multiplicative normalization, a two-sided two-dimensional Brownian motion. We choose this normalization so that
\begin{equation}\label{eq:mot-BM-covariance}
    \op{Var}(\cntL_t)=\op{Var}( \cntR_t)=|t|,\qquad\op{Cov}(\cntL_t, \cntR_t)
    =
    -\cos\left(\frac{\pi\gamma^2}{4}\right)|t|=\rho |t|,
\end{equation}
and the same holds with $( \cntL, \cntR)$ replaced by $(\wt{\cntL},\wt{\cntR})$. The Brownian motions $\cntZ$ and $\wt {\cntZ}$ are not independent, and their joint coupling is induced by the coupling of $\eta$ and $\wt\eta$ through the common GFF $\Psi$. Moreover, $\cntZ$ (or equivalently $\wt \cntZ$) determines $(\BB C, \Phi, 0, \infty,\eta,\wt \eta)$, thanks to~\cite[Theorem 1.11]{wedges}, and $\eta$ and $\wt\eta$ determine each other~\cite[Theorem 1.16]{ig4}.

\begin{thm}[{\cite[Theorem 1.4]{davit-oriol-bipolar-joint}}]\label{thm-peano-conv-bip-joint}
    The infinite $\Omega$-weighted bipolar-oriented planar map $M_{-\infty,\infty}$, together with the reflected map $\wt M_{-\infty,\infty}$, converges jointly in law in the mating-of-trees sense to the curve-decorated quantum surface $(\BB C, \Phi, 0, \infty, \eta, \wt\eta)$ described above. That is, the pair of discrete walks 
    $(\mcl Z,\wt{\mcl Z})$ encoding $M_{-\infty,\infty}$ from \eqref{eq:inf-walk-encoding-intro} and \eqref{eq:inf-walk-encoding-dual-intro}, after interpolating $\mcl Z$ (resp.\ $\wt{\mcl Z}$) and dividing time by $n$ and space by $(\sigma_L\sqrt{n},\sigma_R\sqrt{n})$ (resp.\ $(\sigma_L\sqrt{n},\sigma_R\sqrt{n})$), converges in distribution (with respect to uniform convergence on compact subsets of $\mathbb R$) to the pair of two-dimensional Brownian motions $(\cntZ,\wt{\cntZ})$ introduced above.
\end{thm}

\subsection{Defining the topology for the scaling limit}\label{sect:defn-top+disc}

\subsubsection{A preliminary discussion}

Recall the two coupled space-filling SLE$_{\kappa}$ curves $\eta$ and $\wt\eta$ parametrized by $\mu_\Phi$-LQG mass, introduced in Section~\ref{sect-peano-scaling}.

\begin{defn} \label{def-sle-order} 
For $z,w\in\BB C$, we say that $z$ and $w$ are \textbf{ordered}, denoted $z\preceq w$, if there exist times $u \leq  v$ and $\wt u \leq \wt v$ such that 
\[
\eta(u) = \wt\eta(\wt u) = z\qquad\text{ and }\qquad \eta(v) = \wt\eta(\wt v) = w.
\] 
We say that a path $P : [a,b] \to \BB C$ is \textbf{directed} if whenever $a\leq s \leq t \leq b$, we have $P(s) \preceq P(t)$. 
\end{defn}
 
The main goal of this paper is to show that the $\op{LDP}$ distance function on the map $M_{-\infty,\infty}$ admits subsequential scaling limits. 
To do this, we need to make a suitable choice of topology. This is a somewhat subtle point. To explain why, we first discuss some possible choices of topology that do not work, and then explain the topology we will actually use. If the reader just wants to see the definition of our topology, they can skip to Section~\ref{sec-top-define}.  

If we were working with undirected distances, the natural choice of topology would be the one induced by the Gromov-Hausdorff distance for metric spaces. However, there is not an obvious analog for directed distances. As a possible alternative, we can view $\op{LDP}_{M_{-\infty,\infty}}$ as the function
\eqb  \label{eqn-ldp-on-vertex}
\op{LDP}_{M_{-\infty,\infty}} : \left\{ (e,f) \in \mcl E(M_{-\infty,\infty}) \times \mcl E(M_{-\infty,\infty}) \,:\, \text{$\exists$ a directed path from $e$ to $f$} \right\} 
\to \BB Z_{\geq 0}  .
\eqe
We want to say that $\op{LDP}_{M_{-\infty,\infty}}$ converges, under appropriate scaling, to a function 
\eqb  \label{eqn-ldp-on-plane}
D : \left\{ (z,w) \in \BB C \times \BB C \,:\, z\preceq w \right\} 
\to [0,\infty)  ,
\eqe 
where $D(z,w)$ is interpreted as the ``longest LQG length of a directed path from $z$ to $w$''. Here, ``$\preceq$'' and ``directed'' are defined as in Definition~\ref{def-sle-order}. 

\[\text{What is the right topology of convergence?}\]

As a naive first attempt, if we embed $M_{-\infty,\infty}$ into $\BB C$ in some reasonable manner (e.g., the Tutte embedding, as considered in~\cite{gms-tutte}), then~\eqref{eqn-ldp-on-vertex} defines $\op{LDP}_{M_{-\infty,\infty}}$ as a function from a subset of $\BB C\times\BB C$ to $\BB R$. We could then ask for convergence of this function, re-scaled appropriately, with respect to some variant of the topology of uniform convergence on compact subsets of $\BB C\times\BB C$. There are several difficulties with this. (We remark that very similar difficulties arise if we instead ask for convergence with respect to the Gromov-Hausdorff-function topology, as defined in~\cite[Appendix A]{amy-cle-tightness}.)

First, the function $\op{LDP}_{M_{-\infty,\infty}}$ is not defined on all of $\BB C\times \BB C$ or even on a set which becomes dense in $\BB C\times\BB C$ as $n\to\infty$. This is the easiest issue to deal with. Instead of requiring convergence with respect to the topology of uniform convergence on compacts, we can require that the \emph{graph} of $\op{LDP}_{M_{-\infty,\infty}}$, viewed as a subset of $\BB C\times\BB C \times\BB R$, converges (under appropriate scaling) with respect to the local Hausdorff distance on $\BB C\times\BB C\times \BB R$ to the graph of a continuous function $\left\{ (z,w) \in \BB C \times \BB C \,:\, z\preceq w \right\}  \to [0,\infty)$. This type of convergence has similar features to uniform convergence of the function on compact subsets of $\BB C\times\BB C$, but with the major advantage that we can talk about convergence of functions which are not all defined on the same subset of $\BB C\times\BB C$. We will use this idea in the actual topology we define below. 

Second, in order to show convergence of $\op{LDP}_{M_{-\infty,\infty}}$ under some embedding of $M_{-\infty,\infty}$ into $\BB C$, we would first need a scaling limit result for the underlying map $M_{-\infty,\infty}$ under an appropriate embedding. Establishing such a scaling limit result is a major open problem: see, e.g.,~\cite{kmsw-bipolar,gms-tutte,ghs-mating-survey} for some discussion of this point. 

\begin{figure}[t]
\begin{center}
\includegraphics[width=1\textwidth]{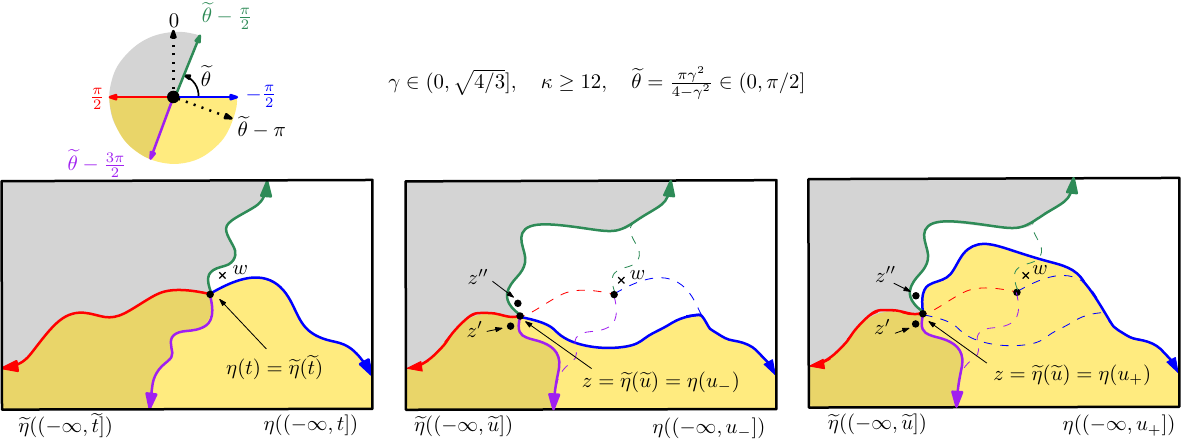}  
\caption{\label{fig-SLEs-intersections-k12} 
A diagram for \eqref{eqn-ldp-discont} when $\gamma\leq \sqrt{4/3}$ or, equivalently, $\kappa\geq 12$.
\textbf{Left:} The set $\eta((-\infty,t])$ is shown in gold. Its boundary is the union of the red and blue paths. The set $\wt \eta((-\infty,\wt t])$ is shown in gray. Its boundary is the union of the green and purple paths. We will use the same conventions for the middle and right diagrams, but with different values of $t$ and $\wt t$.
\textbf{Middle:} Here the SLE $\eta$ is shown until the first  time $u_-$ it hits $z$ and the SLE $\wt \eta$ is shown until the first (and only) time $\wt u$ it hits $z$. Note that there is at least one directed path from the point $z'$ to the  point $w$ because $z'$ lies in $\eta((-\infty,u_-))\cap \wt\eta((-\infty,\wt u))$ and $w$ lies in $\eta((u_-,\infty))\cap \wt\eta((\wt u,\infty))$.
\textbf{Right:} Here the SLE $\eta$ is shown until the second time $u_+$ it hits $z$ and the SLE $\wt \eta$ is shown until the first (and only) time $\wt u$ it hits $z$. Note that there cannot be a directed path from the point $z''$ to the  point $w$ because $w$ lies in $\eta((-\infty,u_+))$ and $z''$ lies in $\eta((u_+,\infty))$. } 
\end{center}
\end{figure}

Third, and perhaps most subtly, we do not expect the scaling limit $D$ of $\op{LDP}_{M_{-\infty,\infty}}$ to be a continuous function on a subset of $\BB C\times\BB C$. The reason is as follows.\footnote{In this discussion, we will rely on several standard facts regarding the behavior of the boundaries of the SLEs $\eta$ and $\wt\eta$. As this is meant to be an informal discussion to justify our topology, readers who are less familiar with the SLE/LQG literature may simply accept these facts without proof. Any facts that are needed for a fully rigorous argument will be explained in detail, and the appropriate background references will be provided.} Suppose $z \in \BB C$ is hit twice by $\eta$, say $\eta(u_-) = \eta(u_+) = z$ with $u_- < u_+$ (equivalently, $z \in \bdy\eta((-\infty,t])$ for some $t\in\BB R$ with $\eta(t) \not= z$); see Figure~\ref{fig-SLEs-intersections-k12}. Let $w\in\BB C$ with $z \preceq w$ (Definition~\ref{def-sle-order}). It is natural to expect that the ``longest LQG length of a directed path from $z$ to $w$'' is strictly larger than the ``longest LQG length of a directed path from $z$ to $w$ which is contained in $\eta([u_+,\infty))$. Indeed, by Definition~\ref{def-sle-order}, a directed path from $z$ to $w$ is only required to be contained in $\eta[u_-,\infty)$, so in the former case there are more possible directed paths to consider (in fact, if $w$ is not hit by $\eta$ after $u_+$, there might not be \emph{any} directed paths from $z$ to $w$ in $\eta[u_+,\infty)$; see the right panel in Figure~\ref{fig-SLEs-intersections-k12}). Consequently, we might have
\eqb  \label{eqn-ldp-discont} 
\lim_{\eta(-\infty,u_-] \ni z' \to z} D(z',w) \not= \lim_{\eta[u_+,\infty) \ni z'' \to z} D(z'',w) .
\eqe 
Another way of thinking about this is that $z$ corresponds to (at least two) different points from the perspective of $D$, similarly to how a single point on the boundary of a domain in $\BB C$ can correspond to two or more different prime ends. We remark that a similar phenomenon appears for the chemical distance metric on the conformal loop ensemble gasket for $\kappa\in (4,8)$~\cite{amy-cle-tightness,my-cle-uniqueness}. 

\begin{figure}[t]
\begin{center}
\includegraphics[width=1\textwidth]{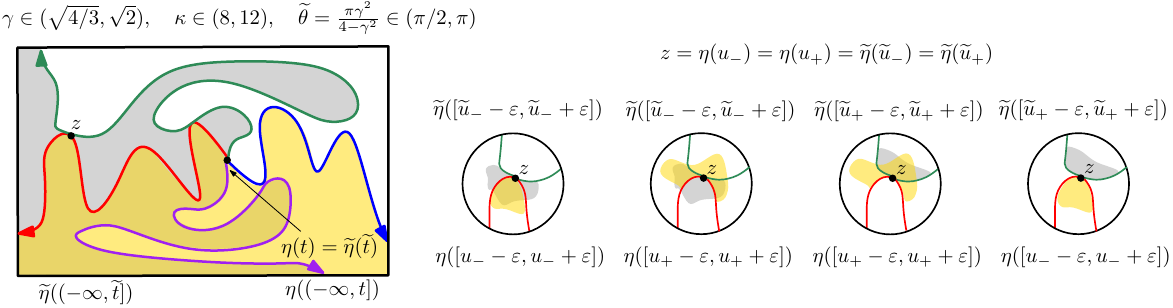}  
\caption{\label{fig-SLEs-intersections-ksmall} 
A diagram for \eqref{eqn-ldp-discont} when $\gamma> \sqrt{4/3}$ or, equivalently, $\kappa\in (8,12)$.
\textbf{Left:} The set $\eta((-\infty,t])$ is shown in gold. Its boundary is the union of the red and blue paths. The set $\wt \eta((-\infty,\wt t])$ is shown in gray. Its boundary is the union of the green and purple paths. In this regime, the boundaries can intersect at uncountably many points.
\textbf{Right:} The sets $\eta([u-\varepsilon,u+\varepsilon])\cap\wt{\eta}([\wt u-\varepsilon,\wt u+\varepsilon])$ in \eqref{eq:eps-int-SLE} when $(u,\wt u)\in\{(u_-,\wt u_-),(u_+,\wt u_-),(u_+,\wt u_+),(u_-,\wt u_+)\}$, where yellow is used for $\eta([ u-\varepsilon, u+\varepsilon])$ and gray is used for $\wt{\eta}([\wt u-\varepsilon,\wt u+\varepsilon])$. Note that in the last case the gray and gold regions can only intersect each other along their boundaries.}
\end{center}
\end{figure}

In light of this discussion, it is natural to associate a point $z$ of the complex plane $\BB C$ with all pairs of times $\bd u   = (u  , \wt u )$  such that $\eta (u ) = \wt\eta (\wt u )=z$. As remarked in~\cite[Remark 5.3]{miller-wu-dim},  each point $z$ of the complex plane $\BB C$ is hit at most 3 times by each of $\eta$ and $\wt\eta$.
In particular, if $z \in \BB C$ is hit twice by $\eta$, say $\eta(u_-) = \eta(u_+) = z$ with $u_- < u_+$; but once by $\wt\eta$, say $\wt\eta(\wt u)=z$, then the two ``sides'' of $z$ are associated with the pairs of times $(u_-  , \wt u )$ and $(u_+  , \wt u )$.
When $\gamma\in (0,\sqrt{4/3}]$, i.e.\ $\kappa\geq 12$, there are countably many points which are hit twice by both SLEs $\eta$ and $\wt\eta$.\footnote{In this regime, flow lines from different families
cannot merge or bounce off one another, and each pair has at
most one intersection away from its starting points, necessarily
a crossing; see \cite[Theorems~1.7 and~1.9]{ig4} and
\cite[Lemma~3.2]{bg-permuton-msrble}. All multiple points lie on boundary flow lines started at rational points \cite[Section~2.1(vi)]{bg-permuton-msrble}, giving countability by a countable union.}
However, when $\gamma\in(\sqrt{4/3},\sqrt{2})$, i.e.\ $\kappa\in (8,12)$, there exist (uncountably many) points of $\BB C$ that are hit twice by both SLEs. This is because the boundaries of $\eta((-\infty,t])$ and $\wt \eta((-\infty,\wt t])$ can intersect each other~\cite[Lemma~4.12]{bg-permuton-msrble}; see Figure~\ref{fig-SLEs-intersections-ksmall}.

Consider the touching configuration depicted on the left-hand side of Figure~\ref{fig-SLEs-intersections-ksmall}. Let $z$ be the common double point shown there, and write its hitting times as
$u_-<u_+$ and $\wt u_-<\wt u_+$, so that 
\[
\eta(u_-) = \eta(u_+) = z\qquad \text{and}\qquad \wt\eta(\wt u_-) = \wt\eta(\wt u_+) = z.
\]
Then, following the previous discussion, the point $z$ should be associated with the four pairs of times $(u_-,\wt u_-)$,  $(u_+,\wt u_-)$, $(u_+,\wt u_+)$ and $(u_-,\wt u_+)$. In this configuration, the pair $(u_-,\wt u_+)$ is the only one of
the four that fails the nonempty-interior condition below. At a crossing all four pairs satisfy the condition, and in other touching
configurations the excluded pair can be different; see the proof of~\cite[Proposition~4.9(ii)]{bg-permuton-msrble}. The reason is as follows. Starting with the configuration depicted on the left-hand side of Figure~\ref{fig-SLEs-intersections-ksmall}, if one considers the set 
\begin{equation}\label{eq:eps-int-SLE}
    I_{\varepsilon}(u,\wt u):=\eta([u-\varepsilon,u+\varepsilon])\cap\wt{\eta}([\wt u-\varepsilon,\wt u+\varepsilon])
\end{equation}
with $(u,\wt u)\in\{(u_-,\wt u_-),(u_+,\wt u_-),(u_+,\wt u_+)\}$, 
then this set has non-empty interior for every $\varepsilon>0$; whereas if $(u,\wt u)=(u_-,\wt u_+)$, the set has empty interior for $\varepsilon>0$ small enough; see~\cite[Proposition 4.9(ii) and Lemma 4.13]{bg-permuton-msrble}.
Thus, in a certain sense, the time pair $(u_-,\wt u_+)$ corresponds to a spurious intersection between $\eta$ and $\wt \eta$; see the right-hand side of Figure~\ref{fig-SLEs-intersections-ksmall} for some additional explanations.

\subsubsection{Definition of the topology}\label{sec-top-define}

In light of the discussions in the previous section, it is natural to view the ``directed LQG metric'' not as a function on $\left\{ (z,w) \in \BB C \times \BB C \,:\, z\preceq w \right\}$ but rather as a function on a set where points are counted with multiplicity at most the number of times they are hit by $\eta$ times the number of times they are hit by $\widetilde\eta$, where only those pairs of hitting times satisfying the condition in~\eqref{eqn-cont-supp} are retained. A convenient way to do this is to look at pairs of times for $\eta$ and $\wt\eta$.  
To this end, we define the set of pairs of times
\begin{align}\label{eqn-cont-supp}
\mcl U   := \Big\{ \bd u   = (u  , \wt u ) \,:\, \eta (u ) = \wt\eta (\wt u )\ \quad\text{and}\quad \forall\ \varepsilon>0,\,\, I_{\varepsilon}(u,\wt u)\text{ has nonempty interior}\ \Big\}, 
\end{align}
where $I_{\varepsilon}(u,\wt u)$ is as in \eqref{eq:eps-int-SLE}.
We think of elements of $\mcl U$ as corresponding to points in $\BB C$, but counted with multiplicity. For $\bd u = (u,\wt u) , \bd v = (v,\wt v) \in  \BB R^2$, define 
\eqb \label{eqn-order}
\bd u \leq \bd v \quad\iff \quad u \leq  v \quad\text{and} \quad \wt u \leq \wt v .
\eqe
We then set
\allb \label{eqn-cont-pairs}
\mcl W  &:= \left\{ (\bd u ,\bd v) \in \mcl U  \times \mcl U  \,:\, \bd u \leq \bd v \right\}    .
\alle
We will view the (subsequential) scaling limit of the LDP distance function on $M_{-\infty,\infty}$ as a function 
\[D : \mcl W \to [0,\infty),\]
where $D(\bd u ,\bd v)$ should be thought of as the ``longest LQG length of a directed path from $z=\eta(u)=\wt\eta(\wt u)$ to $w=\eta(v)=\wt\eta(\wt v)$''.

To talk about convergence, we need to define the discrete analogs of the sets $\mcl U$ and $\mcl W$. 
For $i \in\BB Z$, let $\lambda_i = (\lambda_i^-,\lambda_i^+)$ be the time $i$ edge in the KMSW bijection for $M_{-\infty,\infty}$; see Section~\ref{sect:KMSW} for more details. Recall from the discussion around \eqref{eq:inf-walk-encoding-dual-intro} the reflected KMSW bijection, which is the KMSW bijection for the map obtained from $M_{-\infty,\infty}$ by applying an orientation-reversing homeomorphism $\BB C \to \BB C$, followed by exchanging the two coordinates of the encoding walk. Recall also that $\wt\lambda_i = (\wt\lambda_i^-,\wt\lambda_i^+) \in \mcl E (M_{-\infty,\infty}) $ denotes the time $i$ edge for the reflected KMSW bijection. Each of $i\mapsto \lambda_i$ and $i\mapsto \wt\lambda_i$ is a bijection from $\BB Z$ to $\mathcal{E}(M_{-\infty,\infty})$.

For $n\in\BB N$, we define the re-scaled discrete Peano curves\footnote{The term ``Peano curve'' is used here in a discrete, combinatorial sense. Indeed, the KMSW ordering $(\lambda_i)_{i\in\BB Z}$ visits every edge of $M_{-\infty,\infty}$ exactly once. Thus, although $\eta^n$ is an edge-valued, piecewise constant map rather than a continuous curve in the plane, it gives a space-filling traversal of the entire edge set of $M_{-\infty,\infty}$. The same applies to $\wt\eta^n$, with the edges visited in the reflected KMSW order. The terminology also reflects the fact that these discrete explorations play the role of the space-filling SLE curves appearing in the continuum setting.} $\eta^n,\wt\eta^n : \BB R\to \mcl E (M_{-\infty,\infty})$ by
\eqb \label{eqn-discrete-peano}
\eta^n(u) = (\eta^{-,n}(u) , \eta^{+,n}(u)) := \lambda_{\lfloor u n \rfloor}  \quad\text{and} \quad
\wt\eta^n(\wt u)= (\wt\eta^{-,n}(\wt u) , \wt\eta^{+,n}(\wt u)) := \wt\lambda_{\lfloor \wt u n \rfloor} . 
\eqe 
We stress that $\eta^n(u) , \wt\eta^n(\wt u) \in \mcl E (M_{-\infty,\infty})$. 
Analogously to~\eqref{eqn-cont-supp}, we define the discrete set
\allb  \label{eqn-discrete-supp}
\mcl U^n &:= \left\{ \bd u   = (u  , \wt u ) \in \frac{1}{n} \BB Z^2 \,:\, \eta^n(u ) = \wt\eta^n(\wt u ) \right\} 
\alle 
We note that there is a bijection between $\mcl E (M_{-\infty,\infty})$ and $\mcl U^n$, obtained by sending $\bd u$ to the edge $\eta^n(u) = \wt\eta^n(\wt u)$. This is in contrast to the continuum setting, where multiple points of $\mcl U$ can correspond to the same point of $\BB C$.

By Lemma~\ref{lem:reachable-edges}, a directed path whose first edge is $e$ and whose last edge is $f$ exists if and only if $e$ precedes or equals $f$ in both the primal and reflected KMSW orderings. Hence,
analogously to~\eqref{eqn-cont-pairs}, it makes sense to define, using the notation~\eqref{eqn-order},
\allb \label{eqn-discrete-pairs}
\mcl W^n &:= \left\{ (\bd u ,\bd v) \in \mcl U^n \times \mcl U^n \,:\, \bd u \leq \bd v \right\} .
\alle

Recall~Definition~\ref{def-ldp-edges}, as well as the exponent $\alpha=\alpha(\gamma)$ from \eqref{eq:defn-alpha}. We define the re-scaled LDP distance 
\[
D^n : \mcl W^n \to [0,\infty)
\]
by setting $D^n(\bd u , \bd v)$ to be $n^{-\alpha}$ times the length of the longest directed path in $M_{-\infty,\infty}$ whose first edge is $\eta^n(u) = \wt\eta^n(\wt u)$ and whose last edge is $\eta^n(v) = \wt\eta^n(\wt v)$. Equivalently, 
\begin{align}
    \label{eqn-discrete-dist}
D^n(\bd u ,\bd v) :=& \,n^{-\alpha}\op{LDP}_{M_{-\infty,\infty}} \big(\eta^{n}(u) ,  \eta^{n}(v) \big)   \\
=&\, n^{-\alpha}  \op{LDP}_{M_{-\infty,\infty}}\big(\wt\eta^{n}(\wt u) ,  \wt\eta^{n}(\wt v) \big) . \notag
\end{align}    
A directed path of length $n^{\alpha} D^n(\bd u , \bd v)$ whose first edge is $\eta^n(u) $ and whose last edge is $\eta^n(v) $ is called an \textbf{LDP geodesic} from $\eta^n(u)$ to $\eta^n(v)$. 

Our topology of convergence will be convergence of the graph of the function $D^n : \mcl W^n \to [0,\infty)$ to the graph of a function $D : \mcl W \to [0,\infty)$, {with respect to a certain notion of local Hausdorff distance.}

\begin{defn}[Local graph topology]\label{def-graph-topology}
Let $X$ be a proper metric space, and suppose that $X$ is equipped
with a distinguished point $0\in X$. Given a subset $A\subset X$ and a
function $f:A\to \BB R$, for each $C\subset A$ we set
\begin{equation}\label{eq:graph-defn}
\op{Graph}(C,f)
:=
\{(x,f(x)) : x\in C\}
\subset X\times \BB R.
\end{equation}

Let $\mathcal{C}_{\bullet}[X,\BB R]$ denote the collection of pairs $(A,f)$, where
$A\subset X$ is closed, $0\in A$, and $f:A\to \BB R$ is continuous. For
$(A_1,f_1),(A_2,f_2)\in\mathcal{C}_{\bullet}[X,\BB R]$, define the {\textbf{local graph metric} by setting}
\begin{equation}\label{eq:local-graph-distance}
d_{\mathrm{LG}}\bigl((A_1,f_1),(A_2,f_2)\bigr):=\int_0^\infty e^{-r}\Bigl(1\wedge d_{\mathrm H}\bigl(\op{Graph}(A_1\cap\overline{B_r(0)},f_1),\op{Graph}(A_2\cap \overline{B_r(0)},f_2)\bigr)\Bigr)\,dr,
\end{equation}
where $d_{\mathrm H}$ denotes the Hausdorff distance on $X\times \BB R$ and
$\overline{B_r(0)}$ denotes the closed ball of radius $r$ centered at
$0$ in $X$.
{We equip $\mathcal{C}_{\bullet}[X,\BB R]$ with the \textbf{local graph topology}
induced by the metric $d_{\mathrm{LG}}$}.
\end{defn}

Since $X$ is proper and $A$ is closed, the set
$A\cap\overline{B_r(0)}$ is compact for every $r>0$. Hence, by
continuity of $f$,
\[
\op{Graph}(A\cap\overline{B_r(0)},f)
\]
is a nonempty compact subset of $X\times \BB R$. In particular, the
Hausdorff distances appearing in \eqref{eq:local-graph-distance} are
finite and well defined. Moreover, thanks to Proposition~\ref{prop:top-is-polish}, the convergence \[(A_n,f_n)\to(A,f)\] is equivalent to the convergence 
\begin{equation}\label{eq:all-but-count}
    d_{\mathrm H}\left( \op{Graph}(A_n\cap\overline{B_r(0)},f_n), \op{Graph}(A\cap\overline{B_r(0)},f) \right) \to 0
\end{equation}
for all but countably many $r>0$. In addition, Proposition~\ref{prop:top-is-polish} ensures that  the space $\mathcal{C}_{\bullet}[X,\BB R]$ endowed with the local graph topology of Definition~\ref{def-graph-topology} is Polish.

\begin{remark}\label{rmk:not-complete}
We point out that the metric space $(\mathcal{C}_{\bullet}[X,\BB R],d_{\mathrm{LG}})$ is not complete. For example, let
$X=[-1,1]$, $A_n=X$, and $f_n(x):=\tanh(nx)$.
Then $\op{Graph}(A_n,f_n)$ converges in Hausdorff distance to the set
\[
([-1,0]\times\{-1\})
\cup
(\{0\}\times[-1,1])
\cup
([0,1]\times\{1\}).
\]
Hence $(A_n,f_n)$ is Cauchy with respect to $d_{\mathrm{LG}}$. However,
the limiting closed set is not the graph of a function, since its fiber
above $0$ is the interval $[-1,1]$. Thus $(A_n,f_n)$ has no limit in
$\mathcal{C}_{\bullet}[X,\BB R]$, so $d_{\mathrm{LG}}$ is not complete.
\end{remark}

\begin{remark}\label{rmk:all-butcount}
	The quantifier ``for all but countably many $r>0$'' in \eqref{eq:all-but-count} cannot in general be replaced by ``for every $r>0$''. Indeed, for instance, let $X=\BB R$, let $A_n=\{0,1+1/n\}$ and $A=\{0,1\}$ and let $f_n\equiv f\equiv 0$. Then $(A_n,f_n)\to(A,f)$ with respect to $d_{\mathrm{LG}}$. In fact, for every $r\neq 1$,
	\[
	d_{\mathrm H}\left(
	\op{Graph}(A_n\cap\overline{B_r(0)},f_n),
	\op{Graph}(A\cap\overline{B_r(0)},f)
	\right)\to 0.
	\]
	However, at $r=1$ we have $A_n\cap\overline{B_1(0)}=\{0\}$ for every $n$, but $A\cap\overline{B_1(0)}=\{0,1\}$. So the corresponding Hausdorff distance is equal to $1$.
\end{remark}

\medskip

In this work, we apply Definition~\ref{def-graph-topology} with $X=\mathbb{R}^4$ endowed with the {$\ell^\infty$}-norm and with the distinguished point being the origin.

\subsection{Tightness for the LDP-distance and properties of the subsequential limit}\label{sect-main-res-sta}

We can now state the first main result of this paper. 

\begin{thm}\label{thm:main-res} 
Recall the definitions of $\mcl W^n$  and  $D^n$ from \eqref{eqn-discrete-pairs} and \eqref{eqn-discrete-dist} and of $\mcl W$ from \eqref{eqn-cont-pairs}.
For every sequence of positive integers tending to $\infty$, there exists a subsequence $\mcl N\subset \BB N$ and a random continuous function $D : \mcl W \to [0,\infty)$ such that the following is true. As $\mcl N \ni n \to\infty$, we have (in the notation introduced just above) the convergence in law 
\begin{equation}\label{eq:tightness-statement}
    (\mcl W^n , D^n) \xlongrightarrow[]{\dist} (\mcl W  , D )
\end{equation} 
with respect to the local graph topology. Moreover, in the notation~\eqref{eq:graph-defn}, we have the following convergence in law as $\mcl N \ni n \to\infty$: for all  $R>0$,
\begin{equation}\label{eq:subsequential-lim-all-R}
    \op{Graph}(\mcl W^n\cap [-R,R]^4 , D^n) \xlongrightarrow[]{\dist}  \op{Graph}(\mcl W \cap [-R,R]^4 , D) 
\end{equation}
with respect to the Hausdorff distance on $\BB R^4 \times \BB R$. 

Furthermore, $(\mcl W  , D )$ satisfies the following properties:
\begin{enumerate}
\item\label{item:reverse-triangle-ineq} \textit{(Reverse triangle-inequality)} A.s., for $\bd u , \bd v , \bd w \in \mcl U$ such that $\bd u \leq \bd v \leq \bd w$,
\eqbn
D(\bd u , \bd w) \geq D(\bd u , \bd v ) + D(\bd v , \bd w) .
\eqen

\item\label{item:positive-definite} \textit{(Positive definite)}
A.s., for every $(\bd u,\bd v)\in\mcl W$,
\begin{equation}\label{eq:non-deg-impl}
    \bd u=\bd v \Longrightarrow D(\bd u,\bd v)=0 \Longrightarrow \eta(u)=\eta(v).
\end{equation}
(The last equality is equivalent to
$\wt\eta(\wt u)=\wt\eta(\wt v)$.)
Moreover, when $\gamma\in(0,\sqrt{4/3}]$, also the converse implication $\eta(u)=\eta(v)\Longrightarrow D(\bd u,\bd v)=0$ holds; but when $\gamma\in(\sqrt{4/3},\sqrt{2})$, this implication fails: there exist $(\bd u,\bd v)\in\mcl W$ such that $\eta(u)=\eta(v)$ and $D(\bd u,\bd v)>0$.

{\item\label{item:measurability} \textit{(Measurability)} A.s., $D$ is a measurable function of the mating of trees Brownian motion $\cntZ$ in \eqref{eq:moft-bm-1} (equivalently, $\tilde \cntZ$ in \eqref{eq:moft-bm-2}). In particular, $D$ is a measurable function of the $\mathrm{LQG}$ cone field $\Phi$ and the space-filling $\mathrm{SLE}$ $\eta$ (equivalently, $\tilde\eta$).}

\item\label{item:translation-invariance} \textit{(Translation invariance)} 
Fix $u\in\BB R$ and let $\wt u\in\BB R$ be the a.s.\ unique time such that $\eta(u)=\wt\eta(\wt u)$. Set $\bd u=(u,\wt u)\in\mcl U$. Then 
\[ 
\left(\mcl W-(\bd u,\bd u), D(\cdot+\bd u,\cdot+\bd u)\right) \overset{d}{=}(\mcl W,D). 
\]
\end{enumerate}
\end{thm}

Some remarks are in order.
\begin{itemize}
    \item We stress that it is non-trivial that the subsequential limits in \eqref{eq:tightness-statement} are themselves graphs of \emph{continuous} functions $D:\mcl W\to[0,\infty)$. Indeed, recall from Remark~\ref{rmk:not-complete} that $\mathcal{C}_{\bullet}[X,\BB R]$ is not complete when equipped with the metric $d_{\mathrm{LG}}$. 
    
    \item The two convergence statements above encode slightly different information. The convergence in \eqref{eq:subsequential-lim-all-R} asserts convergence in law of the truncated graphs for every fixed radius $R>0$. This statement by itself does not immediately imply \eqref{eq:tightness-statement}. In our proof of \eqref{eq:tightness-statement}, we use a coupling on which the truncated graphs converge almost surely for almost every $R>0$, and then apply the dominated convergence theorem to the integral in \eqref{eq:local-graph-distance} defining $d_{\mathrm{LG}}$. 
    
    \item Conversely, the convergence in \eqref{eq:tightness-statement} does not by itself imply \eqref{eq:subsequential-lim-all-R} for every fixed $R>0$. Indeed, under an almost sure realization of convergence in the local graph topology, the corresponding truncated graphs converge in Hausdorff distance at every \emph{regular} radius of the limiting graph, and hence at all but countably many radii for each realization. At an exceptional radius, however, truncation need not be continuous with respect to the local graph topology; recall Remark~\ref{rmk:all-butcount}. Thus, a separate argument is needed to obtain \eqref{eq:subsequential-lim-all-R} simultaneously for every fixed $R>0$.

    \item While for every $n$ the discrete distance function $D^n$ can be reconstructed entirely from the KMSW encoding walk $\mathcal Z$ (resp.\ $\wt{\mathcal Z}$), which in turn converges to the mating of trees Brownian motion $\cntZ$ (resp.\ $\wt{\cntZ}$), the measurability part of the statement of Theorem~\ref{thm:main-res} is non-trivial. Indeed, measurability between two random variables is generally not preserved under joint convergence in law.

    \item The translation invariance property in Item~\ref{item:translation-invariance} is the continuum analog of the invariance of the law of $M_{-\infty,\infty}$ under re-rooting at a deterministic KMSW time. Since points are represented by pairs of times for $\eta$ and $\wt\eta$, re-rooting at $\eta(u)$ amounts to subtracting $u$ from the first coordinate and the corresponding random time $\wt u$ from the second coordinate. This explains the simultaneous translation of $\mcl W$ and the arguments of $D$ in Item~\ref{item:translation-invariance}.
\end{itemize}

We now explain how the subsequential limit $D$ in Theorem~\ref{thm:main-res} is related to the directed LQG metrics discussed in \cite[Section~2.3]{bg-bipolar-directed}. For $\gamma\in(0,2)$ and $\wt\theta\in(0,\pi)$, that work considers a $\gamma$-quantum cone with field $\Phi$, decorated by two coupled whole-plane space-filling $\operatorname{SLE}_{16/\gamma^2}$ curves $\eta$ and $\wt\eta$. These curves are counterflow lines of a common whole-plane GFF $\Psi$ independent of $\Phi$, with angles $0$ and $\wt\theta-\pi$, respectively. One declares $z\preceq w$ if $z$ and $w$ are visited in this order by both curves, and calls a path directed if it is increasing with respect to this ordering. For $\gamma\in(0,\sqrt{2})$, the ordering and directed paths in Definition~\ref{def-sle-order} are precisely those obtained from this construction at the angle 
\begin{equation}\label{eq:special-angle}
    \wt\theta=\wt\theta_*(\gamma) :=\frac{\pi\gamma^2}{4-\gamma^2}. 
\end{equation} 
This angle is special: the quantum surface obtained by restricting $\Phi$ to the forward region $\{w\in\mathbb C:0\preceq w\}$ is an LQG wedge of weight $\gamma^2/2$. Such a wedge admits a mating-of-trees encoding by a correlated Brownian motion conditioned to stay in a half-plane; see \cite[Remark~2.3]{bg-bipolar-directed} for more detailed explanations. At this angle, the directed LQG metrics are also expected to have additional solvability properties: in particular, their Busemann functions along the interfaces $\partial\eta((-\infty,t])$ (or $\partial\wt \eta((-\infty,t])$) are predicted to be stable L\'evy processes~\cite{bgw-bipolar-universality}.

For the above notion of directedness, \cite[Conjecture~2.2]{bg-bipolar-directed} predicts a longest-path directed $\gamma$-LQG metric, interpreted as a limit of suitable regularizations of the  LQG length of a longest directed path. Accordingly, the function $D$ in Theorem~\ref{thm:main-res} should be viewed as a subsequential candidate for this metric at $\wt\theta=\wt\theta_*(\gamma)$. Our work refines that conjecture: $D$ is defined on $\mathcal W\subset\mathcal U\times\mathcal U$, rather than directly on pairs of points of $\mathbb C$. As explained in Section~\ref{sect:defn-top+disc}, we need to distinguish different visits of $\eta$ or $\wt\eta$ to the same point in the plane in order to obtain a continuous limiting distance function. We refer to \cite[Section~2.3]{bg-bipolar-directed} for further discussion of directed LQG metrics.

\subsection{Applications to finite bipolar maps and permutations}\label{sect-applications-examples}

The tools that we develop in this paper will allow us to determine the growth exponent of the length of the longest directed path (LDP) and the length of the longest increasing subsequence (LIS) for certain models of finite bipolar-oriented maps and permutations.

\begin{defn}
    Let $S_n$ be the set of permutations of $[n]$. For a permutation $\sigma\in\bigcup_{n=1}^\infty S_n$, we write $\op{LIS}(\sigma)$ to denote the length of the longest increasing subsequence of $\sigma$. More precisely, for $\sigma\in S_n$, $\op{LIS}(\sigma)$ is the largest integer $L\geq 1$ such that there exist integers $1\leq a_1<a_2<\dots<a_L\leq n$ with 
    \[
    \sigma(a_1)<\sigma(a_2)<\dots<\sigma(a_L).
    \]
\end{defn}

The results stated below will all be proven in Section~\ref{sect:applications}.

\medskip

\noindent\textbf{\emph{Uniform Baxter permutations and bipolar-oriented maps.}}
Let us begin by discussing what is arguably our most important result in this direction, namely, that the LIS of uniform random Baxter permutations grows as $n^{3/4+o(1)}$.

\begin{defn}
A \textbf{Baxter permutation} is a permutation $\sigma$ that avoids the vincular patterns $2\underline{41}3$ and $3\underline{14}2$. That is,
\begin{itemize}
    \item there do not exist indices $1\leq i<j<j+1<k\leq n$ such that
        \begin{align*}
            \sigma(j+1)<\sigma(i)<\sigma(k)<\sigma(j);
        \end{align*}
    \item there do not exist indices $1\leq i<j<j+1<k\leq n$ such that
        \begin{align*}
            \sigma(j)<\sigma(k)<\sigma(i)<\sigma(j+1).
        \end{align*}
\end{itemize}
\end{defn}

Baxter permutations have been studied by multiple authors~\cite{baxter-permutation,dokos-pak-bipolar-permuton,bm-baxter-permutation,bhsy-baxter-permuton}, and they are known to be {in bijection with many other important classes of combinatorial objects, including bipolar-oriented planar maps}~\cite{bbf-baxter}.

Crucially for us, if $M_\sigma$ is the map corresponding to a Baxter permutation $\sigma$ under this bijection, then
\[
    \op{LIS}(\sigma)=\LDPM(M_\sigma)+1.
\]
(The additive constant comes from our convention that the length of a path starting at an edge does not count that first edge.) We prove this identity in Lemma~\ref{lem:applications-LIS-LDP} using the Hasse-diagram construction of the bijection. Thus, determining the LIS exponent for uniform Baxter permutations is equivalent to determining the LDP-diameter exponent for uniform bipolar-oriented maps.

\begin{thm}\label{thm:Baxter}
For each $n\in\mathbb Z_{\geq1}$, let $\sigma_n$ denote a uniform random Baxter permutation of size $n$, and $M_n$ denote a uniform random bipolar-oriented planar map with $n$ edges. Then, for each $\varepsilon>0$, it holds with probability tending to $1$ as $n\to\infty$ that
\[
    n^{\frac{3}{4}-\varepsilon}\leq \op{LIS}(\sigma_n) \leq n^{\frac34+\varepsilon}.
\]
Equivalently, for each $\varepsilon>0$, with probability approaching $1$ we have that
\[
    n^{\frac{3}{4}-\varepsilon}\leq \LDPM(M_n) \leq n^{\frac34+\varepsilon},
\]
where $\LDPM(M_n)$ denotes the diameter of $M_n$ under the $\mathrm{LDP}$ distance, as in \eqref{eq-defn-diameter}.
\end{thm}

\medskip

\noindent\textbf{\emph{Strong Baxter permutations and their corresponding maps.}}
Our next example concerns a subclass of Baxter permutations. A \textbf{strong Baxter permutation} is a permutation that avoids the vincular patterns $2\underline{41}3$, $3\underline{14}2$, and $3\underline{41}2$. The class of strong Baxter permutations has been studied, for instance, in~\cite{bouvel2018semi,borga-strong-baxter}.
As proved in Lemma~\ref{lem:applications-strong-Baxter}, the Baxter bijection restricts to a bijection between strong Baxter permutations and bipolar-oriented maps in which every internal face has type $(1,b)$ or $(a,1)$, with $a,b\geq1$. The same identity $\op{LIS}(\sigma)=\LDPM(M_\sigma)+1$ holds for this restriction.

\begin{thm}\label{thm:strong_Baxter}
For each $n\in\mathbb Z_{\geq1}$, let $\pi_n$ denote a uniform random strong Baxter permutation of size $n$. Denote by $q\in(0,1)$ the unique solution of $q^3=(1-q)^2$. Then, for each $\varepsilon>0$, with probability tending to $1$ as $n\to\infty$,
\[
    n^{\alpha-\varepsilon}\leq \op{LIS}(\pi_n) \leq n^{\alpha+\varepsilon},
\]
where $\alpha=\frac{1}{2-\frac{2}{\pi}\arccos\left(\frac{1-q}{2}\right)}\approx0.879$. The same holds for the $\mathrm{LDP}$ diameter of the corresponding random bipolar-oriented maps.
\end{thm}

\medskip

\noindent\textbf{\emph{Plane bipolar posets.}}
A plane bipolar poset is a bipolar-oriented planar map with no \emph{transitive edge}, where an edge is said to be transitive if there exists some other directed path connecting its two endpoints. As observed in~\cite{fusy2024enumeration}, this is equivalent to requiring that the left and right boundary paths of every internal face both have at least two edges. Equivalently, under the KMSW bijection, the only allowed steps are
\[
    (1,-1)
    \qquad\text{and}\qquad
    (-x,y),\quad x,y\geq1.
\]

There are two natural notions of size for plane bipolar posets: the number of edges and the number of vertices. They lead to different critical KMSW step distributions and hence to different directed-distance exponents. For the first notion, we have the following result.

\begin{thm}\label{thm:plane_permutations}
Let $P_n$ be a uniform random plane bipolar poset with $n$ edges. Denote by $q_{\mathrm e}\in(0,1)$ the unique solution of $q_{\mathrm e}^4=(1-q_{\mathrm e})^3$. Then, for each $\varepsilon>0$, it holds with probability tending to $1$ as $n\to\infty$ that the diameter $\LDPM(P_n)$ of $P_n$ under the $\mathrm{LDP}$ distance satisfies
\[
    n^{\alpha-\varepsilon}\leq \LDPM(P_n)\leq n^{\alpha+\varepsilon},
\]
where $\alpha=\frac{1}{2-\frac{2}{\pi}\arccos\left(\frac{2-q_{\mathrm e}}{2}\right)}\approx0.659$.
\end{thm}

\medskip

A \textbf{plane permutation} is a permutation avoiding the vincular pattern $2\underline{14}3$. Equivalently, $\sigma$ is a plane permutation if there do not exist indices $1\leq i<j<j+1<k\leq n$ such that
\[
    \sigma(j)<\sigma(i)<\sigma(k)<\sigma(j+1).
\]
Fusy, Narmanli, and Schaeffer~\cite[Section~5.1 and Proposition~5.3]{fusy2024enumeration} give a bijection between plane permutations of size $n$ and plane bipolar posets with $n+2$ vertices. If $P_\sigma$ denotes the poset corresponding to $\sigma$, then
\[
    \op{LIS}(\sigma)=\LDPM(P_\sigma);
\]
see Lemma~\ref{lem:applications-LIS-LDP}. Unlike the Baxter bijection, this bijection associates permutation points with non-pole vertices, rather than with edges.

\begin{thm}\label{thm:plane_permutations_LIS}
For each $n\in\mathbb Z_{\geq1}$, let $\sigma_n$ be a uniform random plane permutation of size $n$, and let $Q_n$ be a uniform random plane bipolar poset with $n+2$ vertices. Then, for every $\varepsilon>0$, with probability tending to $1$ as $n\to\infty$,
\[
      n^{5/8-\varepsilon}\leq\op{LIS}(\sigma_n)
      \leq n^{5/8+\varepsilon}.
\]
The same conclusion holds with $\LDPM(Q_n)$ in place of $\op{LIS}(\sigma_n)$.
\end{thm}

\medskip

\medskip

\noindent\textbf{\emph{Schnyder wood triangulations and permutations.}}
Our final example concerns \textbf{Schnyder wood triangulations}~\cite{schnyder-poset, schnyder-embedding}, i.e.\ planar triangulations whose internal edges are oriented and colored blue, green, and red according to Schnyder's rule; see~\cite[Definition~1.6]{bl-higher-permuton}. Schnyder-wood decorated triangulations have been studied in several works~\cite{fps-counting-bipolar, ghs-map-dist, lsw-schnyder-wood, bl-higher-permuton} and are known to be in the $1$-LQG universality class~\cite[Theorem 1.5]{lsw-schnyder-wood}.

\begin{figure}[t]
\centerline{\includegraphics[width=14cm]{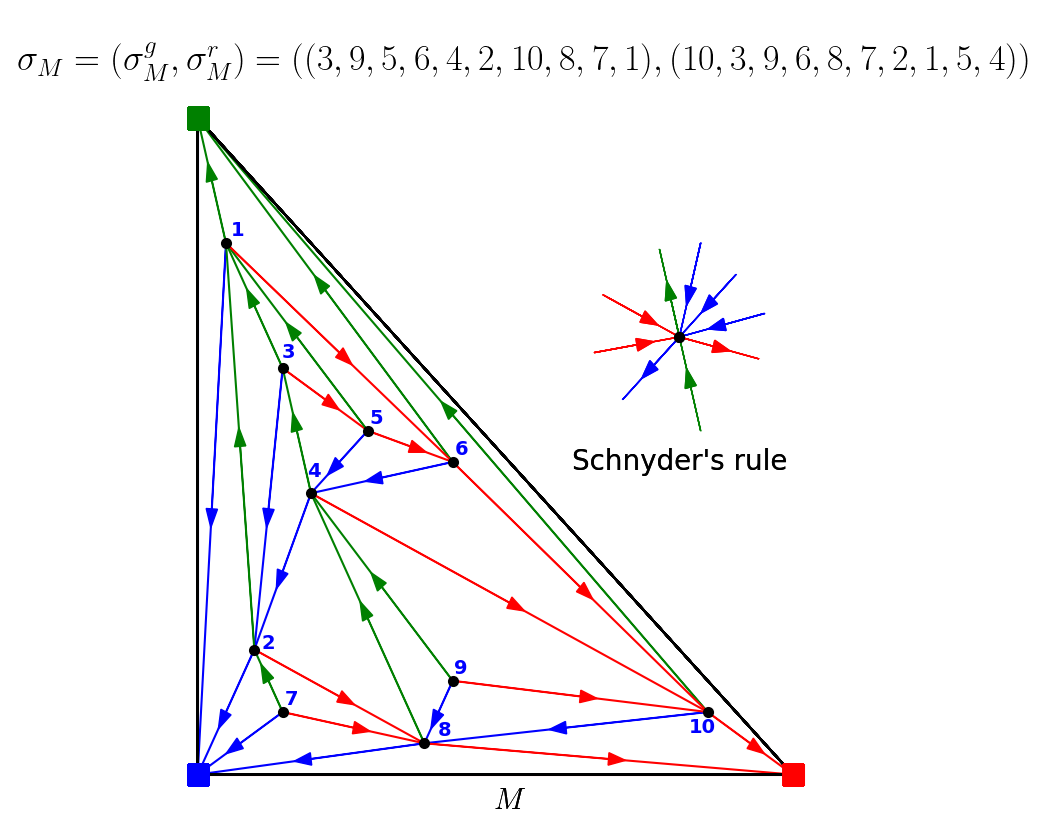}}
\caption{A Schnyder wood triangulation of size 10 with its corresponding Schnyder wood permutation at the top. The roots are colored in their respective colors. We include only the blue labels for clarity. }\label{fig:sampleschnyder}
\end{figure}

Following~\cite[Definition~1.7]{bl-higher-permuton}, we label the internal vertices in the order of the clockwise depth-first traversal of each of the three trees, and let $\sigma_M^g(i)$ and $\sigma_M^r(i)$ be the green and red labels of the vertex with blue label $i$; see Figure~\ref{fig:sampleschnyder}. The pair $\sigma_M=(\sigma_M^g,\sigma_M^r)$ is the corresponding \textbf{Schnyder wood permutation}. As shown in~\cite[Proposition~4.1] {bl-higher-permuton}, this correspondence is a bijection. We also associate with $M$ a bipolar-oriented map $B_M$ by deleting the green edges and the green root, reversing the blue edges, and orienting the remaining outer edge from the blue root to the red root.

\begin{thm}\label{thm:Schnyder}
For each $n\in\mathbb Z_{\geq1}$, let $M_n$ be a uniform random Schnyder wood triangulation with $n$ internal vertices, and let $\sigma_n=(\sigma_n^g,\sigma_n^r)$ be its corresponding Schnyder wood permutation. Then, for each $\varepsilon>0$, it holds with probability tending to $1$ as $n\to\infty$ that
\[
    n^{2/3-\varepsilon}\leq\op{LIS}(\tau_n)\leq n^{2/3+\varepsilon}
\]
for all $\tau_n\in\left\{\sigma_n^g,\sigma_n^r,\sigma_n^r\circ(\sigma_n^g)^{-1}\right\}$.\footnote{If we consider the three-dimensional permutation $\sigma_n=(\sigma_n^g,\sigma_n^r)$, which is represented by the point set $\{(i,\sigma_n^g(i),\sigma_n^r(i)):i\in[n]\}$, then its third two-dimensional marginal is obtained by projecting onto the second and third coordinates, yielding the graph of the permutation $\sigma_n^r\circ(\sigma_n^g)^{-1}$.} The same conclusion holds with $\LDPM(B_{M_n})$ in place of $\op{LIS}(\tau_n)$.
\end{thm}

It is natural to ask whether one can obtain an analog of Theorem~\ref{thm:Schnyder} for the length of the longest decreasing subsequence (LDS) of the two-dimensional marginals of uniform random Schnyder wood permutations. Recall the discussion at the end of Section~\ref{sect-main-res-sta}. In light of the description of the scaling limit of uniform random Schnyder wood permutations in~\cite[Proposition~1.11]{bl-higher-permuton}, one expects that the exponent for the LDS is the same as the exponent for longest directed path distances in $\gamma$-LQG with $\gamma=1$ and $\wt\theta=2\pi/3$. Indeed, going from increasing to decreasing subsequences amounts, in the continuum setting, to reversing the direction of one of the two space-filling SLE curves, which changes the angle between the two curves from $2\pi/3$ to $\pi/3$. Note that the resulting angle $\wt\theta$ is different from the special angle $\wt\theta_*(1)=\pi/3$ in \eqref{eq:special-angle} for which we study longest directed path distances in this paper.

\begin{ques}
What is the growth exponent for the length of the longest decreasing subsequence of the two-dimensional marginals of uniform random Schnyder wood permutations?
\end{ques}

\subsection{Proof techniques}

Recall the definitions of the maps $M_{a,b}$ and the LDP-diameter
$\LDPM(M_{a,b})$ from \eqref{eq-defn-diameter}. For any integer $n\geq 0$, we consider the (lower) median
\begin{equation}\label{eq:defn-m(n)}
    m(n):=\min\left\{m\in\mathbb Z_{\geq0}: \BB P[\LDPM(M_{0,n})\leq m]\geq 1/2\right\}.
\end{equation}
The first  input for Theorem~\ref{thm:main-res} is that $\LDPM(M_{0,n})$ exhibits superpolynomial concentration around $m(n)$. We first record that this median is of order $n^\alpha$. Indeed, the result in \cite{bgw-bipolar-universality} (recall Proposition~\ref{prop-cell-ldp}) immediately gives the following.

\begin{cor}\label{cor:scaling_m}
There exist two constants $c,C>0$ such that for all $n\in\mathbb N$,
\begin{equation}\label{eq:median-power-law}
c n^{\alpha} \leq m(n)+1\leq C n^{\alpha}.
\end{equation}
\end{cor}

The concentration around this scale is given by the following proposition.

\begin{prop}[Concentration bounds for $\LDP$]\label{prop:concentration_around_median}
There exist two positive constants $c>0$ and $C>0$ such that for every $\varepsilon,A>0$ and $n\in\mathbb Z_{\geq0}$, we have that
\begin{equation}\label{eq:concentration_LDP1}
\mathbb P\left[\LDPM(M_{0,n})< m({\lfloor\varepsilon n\rfloor})\right]\leq Ce^{-c\,\varepsilon^{-1}}\, ,
\end{equation}
and
\begin{equation}\label{eq:concentration_LDP2}
\mathbb P\left[\LDPM(M_{0,n})\geq A\cdot (m(n)+1)\right]\leq Ce^{-c\,A}\,.
\end{equation}
\end{prop}

In Section~\ref{sec:concentration}, we obtain the lower-tail bound by applying the median estimate to independent KMSW cells.
For the upper tail, we explore each cell until its LDP-diameter first exceeds $m(n)$, then start a new cell from that stopping time. Lemma~\ref{lem:LDP-control} ensures that each KMSW step increases the diameter by at most one. Since the diameter is integer-valued, it cannot jump past $m(n)+1$, so every completed cell has diameter exactly $m(n)+1$.
Decomposing directed paths across these cells then reduces the estimate to a geometric tail bound. Our stopping-time proof of the exponential upper-tail bound~\eqref{eq:concentration_LDP2} was inspired by discussions with Johannes Bäumler and is closely related to the argument of Bäumler and Hutchcroft in~\cite[Section~2.2]{BaeumlerHutchcroft2026}.

We point out that this is one place where our proof does not extend to SDP, since the deterministic control in Lemma~\ref{lem:LDP-control} is unavailable for SDP-distances.

\medskip

The second input for Theorem~\ref{thm:main-res} is the convergence result for the sets $\mathcal W^n$ and $\mathcal W$ introduced in~\eqref{eqn-discrete-pairs}~\text{and}~\eqref{eqn-cont-pairs}, which was established in \cite{davit-oriol-bipolar-joint} as a consequence of the mating-of-trees convergence in Theorem~\ref{thm-peano-conv-bip-joint}. Define, for convenience,
\[
\mathcal U_R^n:=\mathcal U^n\cap[-R,R]^2, \qquad \mathcal W_R^n:=\mathcal W^n\cap[-R,R]^4, 
\]
and analogously $\mathcal U_R$ and $\mathcal W_R$.

\begin{prop}[{\cite[Theorem 1.6]{davit-oriol-bipolar-joint}}]\label{prop:Wn-convergence}
Let $\mathcal Z^n,\wt{\mathcal Z}^{\,n}$ denote the centered, rescaled, linearly interpolated primal and reflected KMSW encoding walks appearing in Theorem~\ref{thm-peano-conv-bip-joint}. For every $k\in\mathbb N$ and every $R_1,\ldots,R_k>0$,
\begin{equation}\label{eq:Wn-joint-convergence}
    \left( \mathcal Z^n,\wt{\mathcal Z}^{\,n}, (\mathcal U_{R_j}^n,\mathcal W_{R_j}^n)_{j=1}^k \right) \xrightarrow[n\to\infty]{\mathrm d} \left( \cntZ,\wt \cntZ, (\mathcal U_{R_j},\mathcal W_{R_j})_{j=1}^k \right).
\end{equation} 
The convergence is with respect to the product of the locally uniform topologies for the walks and the Hausdorff topologies for the compact sets.

Here $(\cntZ,\wt \cntZ)$ has the joint law specified in Theorem~\ref{thm-peano-conv-bip-joint}, and $\mathcal U,\mathcal W$ are the sets defined in \eqref{eqn-cont-supp} and \eqref{eqn-cont-pairs}, constructed from the LQG cone and the SLE curves encoded by the same limiting Brownian motion $\cntZ$ appearing in~\eqref{eq:Wn-joint-convergence}.
\end{prop}

\paragraph{How we deduce Theorem~\ref{thm:main-res}.}
We first prove the tightness statements in Section~\ref{sec:tightness}. The LDP-diameter bounds in Proposition~\ref{prop:concentration_around_median} give tightness of the graphs of $D^n$ restricted to bounded boxes (Proposition~\ref{prop:tight-for-fixed-R}). The main difficulty is to show that their subsequential limits are themselves graphs of continuous functions. To this end, we divide both the primal and reflected KMSW explorations into cells corresponding to short time intervals. The upper-tail estimates, together with a union bound, show that the rescaled LDP-diameters of these cells are uniformly small with high probability. Using the characterization of directed reachability (Lemma~\ref{lem:reachable-edges}) in terms of the two KMSW orderings, we compare longest directed paths whose endpoint time pairs are close: the difference between their rescaled lengths is controlled by the diameters of the cells near their endpoints. This gives us the stochastic equicontinuity estimate~\eqref{eq:stochastic-equicontinuity}, which, together with the convergence of $\mathcal W^n$ to $\mathcal W$ established in Proposition~\ref{prop:Wn-convergence}, allows us to show that the subsequential limits of the graphs are themselves graphs of continuous functions. We then deduce the two convergence statements in Theorem~\ref{thm:main-res} by extracting compatible subsequential limits on an increasing sequence of boxes.

In Section~\ref{sect:prop-sub-lim}, we show that the subsequential limit $D$ satisfies the four properties stated in Theorem~\ref{thm:main-res}. To prove the reverse triangle-inequality (Section~\ref{sect:rev-triangle-inequality}), we concatenate longest directed paths in the discrete setting and then pass to the limit. Some care is needed when some of the time coordinates coincide, in which case we make use of our estimates for the LDP-diameters of small cells; see Lemma~\ref{lem:tied-coordinate-zero-distance}. 

To prove positive definiteness (Section~\ref{subsec:positive-definite}), we first deduce from the reverse triangular inequality that $D(\bd u, \bd u)=0$. To prove the second implication in \eqref{eq:non-deg-impl}, we proceed via contraposition: for ordered time pairs representing distinct planar points, we find a nontrivial SLE cell whose time pairs lie strictly between the given endpoints in both coordinates (see Lemma~\ref{lem:ordered-cell} and Figure~\ref{fig-pos-defn}). The lower bound for discrete LDP-diameters provides two time pairs in this cell with strictly positive limiting distance. The reverse triangle-inequality then gives strict positivity between the original endpoints. The two additional claims for $\gamma\in(0,\sqrt{4/3}]$ and $\gamma\in(\sqrt{4/3},\sqrt{2})$ are proved using the two different behaviors illustrated in Figures~\ref{fig-SLEs-intersections-k12}~and~\ref{fig-SLEs-intersections-ksmall}. 

Measurability (Section~\ref{sect:measr}) is proved by an argument based on the Efron-Stein inequality. We partition a bounded interval of primal KMSW time into small subintervals and consider the local limiting distance functions on the corresponding cells. By passing to the limit in the independent discrete encoding-walk segments and then conditioning on the limiting Brownian motion, we show that these limiting local distance functions are conditionally independent given $\sigma(\Phi,\eta,\wt\eta)$ (Proposition~\ref{prop:conditionally_independent_cells}). We also show that global distances can be reconstructed as suprema of sums of local distances (Lemma~\ref{lem:lem-mead-doist-G}). Resampling the distance function in one cell can decrease a global distance by at most that cell's diameter, and as the partition is refined, the largest such contribution tends to zero. The conditional Efron--Stein inequality, together with a second-moment bound from the upper-tail estimates, therefore forces the conditional variance of the distance function $D$ given $\sigma(\Phi,\eta,\wt\eta)$ to vanish. {This argument is inspired by the one used by the second author and Miller~\cite[Section 5]{local-metrics} to prove an analogous statement for the (undirected) LQG metric.}

Finally, translation invariance (Section~\ref{sect:trans-inv}) is obtained by passing the corresponding invariance of the discrete model to the limit. Re-rooting the discrete map at the edge with primal KMSW time $\lceil nu\rceil$ preserves its law, by stationarity of the increments of the bi-infinite encoding walk. We then pass the discrete invariance identity to the limit in the local graph topology.

\paragraph{How we deduce our applications.} The main tools that we use to study longest increasing subsequences and longest directed paths of permutations and finite maps are Proposition~\ref{prop-cell-ldp}, the superpolynomial concentration estimates from Proposition~\ref{prop:concentration_around_median}, and a certain estimate for random walks in cones first obtained by Denisov and Wachtel~\cite{DenisovWachtel2015}.

The random finite bipolar-oriented maps that we consider can be constructed by applying the KMSW bijection to a random walk\footnote{Applying the KMSW bijection to a walk with domain $[0,k]$ produces a map with $k+1$ edges. The precise value of $k$ here depends on the model being considered, but for the models in Theorems~\ref{thm:Baxter}--\ref{thm:plane_permutations}, it will always take the form $k=n+\Delta$ for some small integer constant $\Delta\geq 1$. The actual bipolar-oriented maps that we study in these theorems will be obtained by first applying the KMSW bijection and then erasing $\Delta+1$ edges from the resulting map. For Theorem~\ref{thm:plane_permutations_LIS}, which fixes the number of vertices, the walk's length is instead random; see Section~\ref{sect:applications-finite}.} $\mathcal Z:[0,k]\to\mathbb Z^2$ started at $(0,0)$ with i.i.d.\ increments distributed according to $\nu$ for some choice of weights $\Omega=(\omega_{a,b})_{a,b\geq 1}$ (as defined in \eqref{eq:nu-distrib}), and conditioned to satisfy some simple geometric constraints (see Lemma~\ref{lem:KMSW_details}).

Theorems~\ref{thm:Baxter},~\ref{thm:strong_Baxter},~\ref{thm:plane_permutations},~\ref{thm:plane_permutations_LIS}~and~\ref{thm:Schnyder} will all be proven in Section~\ref{sect:applications} using the same overarching strategy. The first step is to show that a random walk $\mathcal Z:[0,k]\to\mathbb Z^2$ started at $(0,0)$ with i.i.d.\ steps distributed according to $\nu$ satisfies the aforementioned geometric constraints with probability at least $k^{-c}$ for some fixed $c>0$; this step is where we require a result of Denisov and Wachtel~\cite{DenisovWachtel2015} regarding random walks in cones. With this in hand, the superpolynomial concentration of $\LDPM(M_{0,k})$ around its median $m(k)$ ensures that, even after conditioning on the event that the geometric constraints hold, $\LDPM(M_{0,k})$ remains close (i.e., within a multiplicative error of $n^{o(1)}$) to this quantity. Lastly, by Corollary~\ref{cor:scaling_m}, $m(k)$ grows like $k^{\alpha}$, where $\alpha$ can be computed using \eqref{eq:defn-alpha} and \eqref{eq:rho-corr}.

\section{Definitions and preliminary results}

\subsection{Notation}

Given two functions $f=f(n)$ and $g=g(n)$, we write $f=O(g)$ to indicate that there is a constant $C$ such that $|f(n)|\leq C|g(n)|$ for all $n$, and $f = \Omega(g)$ to indicate that there is a constant $c > 0$ such that $f(n)\geq c|g(n)|$ for all $n$. {Similarly, we write $f=o(g)$ to mean that for every constant $c>0$, $|f(n)|\leq c|g(n)|$ holds for all sufficiently large $n$.}

We say that a real-valued random variable $X$ stochastically dominates a real-valued random variable $Y$,
if
\[
\mathbb{P}(X>t) \geq \mathbb{P}(Y>t)
\qquad \text{for every } t\in\mathbb{R}.
\]

\subsection{The KMSW bijection}\label{sect:KMSW}

The exposition in this section follows closely~\cite[Section 3.2]{bgw-bipolar-universality}.
Recall that we assume all planar maps in this paper are equipped with an acyclic orientation of their edges and are drawn in the plane with the edges oriented from south-west to north-east.

\begin{figure}[t]
\begin{center}
\includegraphics[width=1\textwidth]{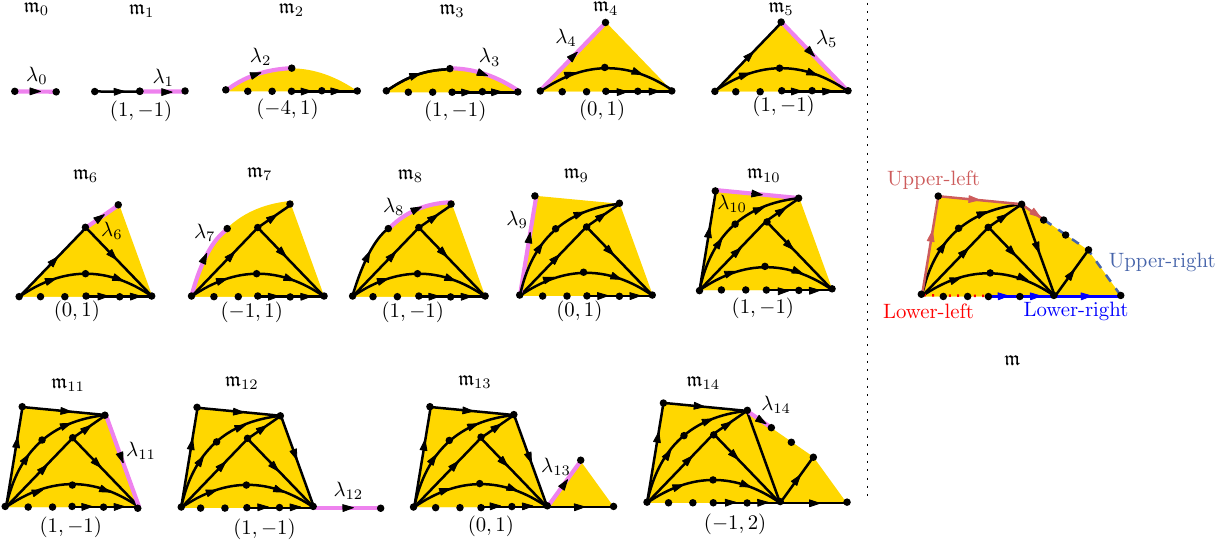}  
\caption{\label{fig-kmsw}  
\textbf{Left:} The directed maps with missing edges $\frk{m}_0,\dots, \frk{m}_{14}$ built from the KMSW bijection for a walk with $14$ steps. For convenience, the lower boundary edges are drawn along a horizontal line. The steps of the walk are shown underneath the maps. The active edges $\lambda_{j}$ are shown in violet. All edges are oriented from west to east.
\textbf{Right:} The final map $\frk{m} = \frk{m}_{14}$ with its four special boundary segments shown in different colors. Note that edges along the upper-left and lower-right boundary belong to $\frk{m}$, but edges along the lower-left and upper-right boundary do not.}
\end{center}
\end{figure}

\begin{defn}\label{defn:planar-map-with-missing-edges}
    A \textbf{planar map with missing edges} is a planar map $\frk m$ with two types of edges: \textbf{missing} and \textbf{non-missing} edges (we often refer to non-missing edges simply as edges). The missing edges are always on the boundary of the external face of $\frk m$ and are \emph{not} considered to be part of $\mcl E(\frk m)$. 
    A \textbf{directed planar map with missing edges}  is a planar map $\frk m$ with missing edges equipped with an orientation of the edges in $\mcl E(\frk m)$ that is acyclic. In particular, missing edges are \emph{not} oriented.
    See the right-hand side of Figure~\ref{fig-kmsw} for an example.
\end{defn}

The planar maps $\frk m$ with missing edges considered in this paper will always have the boundary of their external face divided into four (possibly empty)  sets of consecutive all missing or all non-missing edges. When the four sets are all non-empty, they alternate between missing and non-missing types. See again the map on the right-hand side of Figure~\ref{fig-kmsw} for an example.

\begin{defn}\label{defn:bound-edges}
    Given an oriented planar map $\frk m$ with missing edges, make the following definitions (see the map on the right-hand side of Figure~\ref{fig-kmsw}). 
\begin{itemize}
    \item The \textbf{upper-left} (resp.\ \textbf{lower-right}) \textbf{boundary} of $\frk m$ is defined to be the set of edges $e\in\mcl E(\frk m)$ lying on the boundary of the external face of $\frk m$  which are oriented so that the external face of $\frk m$ is  immediately to the left (resp.\ right) of $e$. For all of the maps we consider, the upper-left and lower-right boundaries of $\frk m$ will be (possibly empty) simple directed paths.
    \item The \textbf{upper-right} (resp.\ \textbf{lower-left}) \textbf{boundary} of $\frk m$ is defined to be the set of consecutive \emph{missing} edges $e\notin\mcl E(\frk m)$ between the terminal (resp.\ initial) vertex of the upper-left boundary and the terminal (resp.\ initial) vertex of the lower-right boundary.  
\end{itemize}
When the orientation of  $\frk m$ is bipolar and there are no missing edges, we simply call the upper-left boundary \textbf{left} boundary and the lower-right boundary \textbf{right} boundary.
\end{defn}
Our oriented planar maps (with possibly missing edges) will often have a single distinguished edge on the upper-left boundary of the map, called the \textbf{active edge} of the map. Note that, in particular, the active edge is in $\mcl E(\frk m)$.

\medskip
  
A key tool in the study of bipolar-oriented planar maps is the \textbf{Kenyon-Miller-Sheffield-Wilson (KMSW)} bijection~\cite{kmsw-bipolar}, which encodes a bipolar-oriented planar map by means of a walk on $\BB Z^2$. 
The encoding walk has increments in\footnote{The map obtained via the KMSW bijection in our setting is reflected so that the left and right boundaries are swapped as compared to the map in~\cite{kmsw-bipolar}. 
This is to make it so that the first (resp.\ second) coordinate of the encoding walk corresponds to the left (resp.\ right) boundary length, as in the continuum setting of~\cite{wedges}. Moreover, in this paper, we decided to draw all the maps with the orientation going from west to east (instead of from south to north as in~\cite{kmsw-bipolar}) in order to have horizontal (instead of vertical) boundaries in the figures.
} 
\begin{equation}\label{eq:set-steps}
    \mcl I=\left\{(1,-1)\right\}\cup \left\{(-x,y) : x,y\in \BB Z_{\geq 0} \right\}.
\end{equation}
The following definition explains how to construct a map from a walk. 

\begin{defn}[KMSW bijection] \label{def-kmsw}
Let $\frk Z : [0,n]\cap\BB Z \to\BB Z^2$ be a two-dimensional walk with increments 
\[\frk Z(j) -\frk Z(j-1) \in \mcl I.\] 
The \textbf{KMSW bijection} builds a map $\frk m = \frk m_n$ (possibly with some missing edges), equipped with an acyclic orientation, from $\frk Z$ through the following inductive procedure. See Figure~\ref{fig-kmsw} for an illustration. 

Let $(\frk m_0,\lambda_0)$ be the map consisting of a single directed active edge $\lambda_0$. The only non-empty boundaries of this map are the upper-left and lower-right boundaries (which coincide). We assume that this single edge is drawn in the plane so that it is oriented from west to east. 

Inductively, suppose $j\in [1,n]\cap\BB Z$ and a directed map $(\frk m_{j-1},\lambda_{j-1})$ with an active edge $\lambda_{j-1} \in \mcl E(\frk m_{j-1})$ (and possibly missing edges) has been defined and drawn in the plane so that all its edges are oriented from south-west to north-east. 
We let $(\frk m_j,\lambda_{j})$ be the directed map with an active edge (and possibly missing edges) obtained from $(\frk m_{j-1},\lambda_{j-1})$ as follows:
\begin{itemize}
\item If $\frk Z(j) - \frk Z(j-1) = (1,-1)$, we construct $(\frk m_j,\lambda_{j})$ in the following way:
\begin{itemize}
    \item If the upper-right boundary of $\frk m_{j-1}$ is not empty, we consider the missing edge of the upper-right boundary of $\frk m_{j-1}$ immediately to the east of $\lambda_{j-1}$ and construct $(\frk m_j,\lambda_{j})$ by adding this edge  to the set of edges of $\frk m_{j-1}$, orienting this edge from west to east and setting $\lambda_{j}$ equal to this new edge. See, for instance, how the map $\frk m_5$ is obtained from the map $\frk m_4$ in \cref{fig-kmsw}.
    
    \item Otherwise, we construct $(\frk m_j,\lambda_{j})$ by adding to the set of edges of $\frk m_{j-1}$ a new active edge $\lambda_{j}$ oriented from west to east, whose initial vertex coincides with the terminal vertex of $\lambda_{j-1}$. Note that $\lambda_{j}$ does not lie on the boundary of any non-external face of $\frk m_{j}$. See, for instance, how the map $\frk m_{12}$ is obtained from the map $\frk m_{11}$ in \cref{fig-kmsw}.
\end{itemize}

\item If $\frk Z(j) - \frk Z(j-1)= (-x,y)$, we construct $(\frk m_j,\lambda_j)$ by adding to $\frk m_{j-1}$ a new face $f_j$ of type $(y+1,x+1)$ as follows:
\begin{itemize}
    \item if the upper-left boundary of $\frk m_{j-1}$, excluding $\lambda_{j-1}$, contains at least $x$ edges, the path formed by $\lambda_{j-1}$ together with the $x$ edges immediately to the west of $\lambda_{j-1}$ forms the right boundary of $f_j$; while the left boundary of $f_j$ is formed by a new path of $y+1$ edges, with the first edge being $\lambda_{j}$ and the remaining $y$ edges being all new missing edges. See, for instance, how the map $\frk m_7$ is obtained from the map $\frk m_6$ or how the map $\frk m_{14}$ is obtained from the map $\frk m_{13}$  in \cref{fig-kmsw};
    \item otherwise, if the upper-left boundary of $\frk m_{j-1}$, excluding $\lambda_{j-1}$, contains $s$ edges, the path formed by $\lambda_{j-1}$ together with the $s$ edges immediately to the west of $\lambda_{j-1}$ and $x-s$ new missing edges forms the right boundary of $f_j$; while the left boundary of $f_j$ is formed by a new path of $y+1$ edges, with the first edge being $\lambda_{j}$ and the remaining $y$ edges being all new missing edges. See, for instance, how the map $\frk m_2$ is obtained from the map $\frk m_1$ in \cref{fig-kmsw}; 
\end{itemize}
\end{itemize}
We finally set $\frk m = \frk m_n$. 
\end{defn}

The map $\frk m$ produced by the KMSW bijection depends only on the increments of $\frk Z$, so it is unchanged if we replace $\frk Z$ by $\frk Z  + z$ for any $z\in\BB Z^2$.

\begin{remark} \label{remark-kmsw-infinite} 
Let $n\in\BB Z$. The KMSW bijection can still be defined for $\frk Z : \BB Z_{\geq n} \to \BB Z^2$  with increments 
 in $\mcl I$. In this case, we take $\frk{m}_{n,\infty}$ to be the increasing union of the maps $(\frk{m}_j)_{j\in\BB Z_{\geq n}}$ built during the KMSW bijection of Definition~\ref{def-kmsw}, where the maps are labeled so that $(\frk{m}_n,\lambda_n)$ denotes the initial map consisting of a single active oriented edge $\lambda_n$. Moreover, we set the edge in $\frk{m}_{n,\infty}$ corresponding to the initial active edge $\lambda_n$ to be the root edge of $\frk{m}_{n,\infty}$. The boundary of $\frk{m}_{n,\infty}$ is divided into four (possibly infinite or possibly empty) intervals of consecutive edges: the upper-left (resp.\ lower-left, lower-right, upper-right) boundary of $\frk m_{n,\infty}$ is the set of edges that belong to the upper-left (resp.\ lower-left, lower-right, upper-right) boundary of $\frk m_j$ for infinitely many $j$.

The KMSW bijection can also be defined for bi-infinite walks $\frk Z : \BB Z \to \BB Z^2$ with increments 
 in  $\mcl I$. In this case, we take  $\frk{m}_{-\infty,\infty}$ to be the union of the maps $(\frk{m}_{n,\infty})_{n\in\BB Z}$ -- note that these maps are nested; that is, $m_{n,\infty}$ is a submap of $m_{n-1,\infty}$ for every $n\in\BB Z$ -- where the maps $\frk{m}_{n,\infty}$ are obtained from $\frk Z |_{[n,\infty)}$ using the KMSW bijection described in the previous paragraph. 
 Moreover, we set the edge in $\frk{m}_{-\infty,\infty}$ corresponding to the active edge $\lambda_0$ to be the root edge of $\frk{m}_{-\infty,\infty}$. 
 The boundary of $\frk{m}_{-\infty,\infty}$ is divided into four (possibly-infinite and possibly-empty) intervals of consecutive edges: the upper-left (resp.\ lower-left, lower-right, upper-right) boundary of $\frk m_{-\infty,\infty}$ is the set of edges that belong to the upper-left (resp.\ lower-left, lower-right, upper-right) boundary of $\frk{m}_{n,\infty}$ for infinitely many $n$.  Note that it is possible for all four boundary intervals of $\frk{m}_{-\infty,\infty}$ to be empty; in this case, $\frk{m}_{-\infty,\infty}$ has no boundary.
 \end{remark}

\begin{lem}[{\cite[Theorem 2]{kmsw-bipolar},\cite[Corollary 2.6]{bgw-bipolar-universality-prelim}}]\label{lem:KMSW_details}
\label{lem:walk-encoding}
    Let $\mcl J$ be a subset of $\mcl I$ containing the step $(1,-1)$,
    and let $\el,r,n\in\BB Z_{\geq 1}$. The KMSW bijection restricts to a
    bijection between the following two sets.
    \begin{itemize}
        \item Walks with increments in $\mcl J$ that start at $(0,0)$,
        end at $(\el-1,-r+1)$, have $n-1$ total steps, and stay in
        $[0,\infty)\times[-r+1,\infty)$.
        
        \item Bipolar-oriented maps\footnote{We stress that these maps
        have no missing edges.} with $n$ total edges, having only faces
        of type $(y+1,-x+1)$ with
        $(x,y)\in\mcl J\setminus\{(1,-1)\}$, $\el$ left boundary edges,
        and $r$ right boundary edges.
    \end{itemize}
    
    Moreover, let
    $\mcl Z:[0,n-1]\cap \BB Z\to\BB Z^2$ be a random walk started at $(0,0)$
    with i.i.d.\ increments distributed according to $\nu$ as in
    \eqref{eq:nu-distrib}, conditioned to have all its increments in
    $\mcl J$, to end at $(\el-1,-r+1)$, and to stay in
    $[0,\infty)\times[-r+1,\infty)$. Assume that this conditioning event has positive probability.
    Then the image $M_n$ of $\mcl Z$
    under the KMSW bijection is distributed according to
    \begin{equation}\label{eq:finite distrib}
        \BB P(M_n=\frk m_n)
        =
        \frac{1}{C_{n,\el,r}^{\mcl J}}
        \prod_{(x,y)\in\mcl J\setminus\{(1,-1)\}}
        \left(\omega_{y+1,-x+1}\right)^{
        f_{y+1,-x+1}(\frk m_n)},
    \end{equation}
    where $C_{n,\el,r}^{\mcl J}>0$ is a normalizing constant and
    $f_{a,b}(\frk m_n)$ denotes the number of faces of type $(a,b)$
    in $\frk m_n$. That is, $M_n$ is a random $\Omega$-weighted
    bipolar-oriented planar map of size $n$, with $\el$ left boundary
    edges and $r$ right boundary edges, conditioned to have only face
    types corresponding to steps in $\mcl J$
    (recall Definition~\ref{defn:doub-or-map-1}).
\end{lem}

\subsubsection{Preliminary lemmas}

We state a series of simple results that will be used in later sections.

 \begin{lem}\label{lem:LDP-control}
  We have the following bound for the LDP-diameter of two consecutive KMSW maps: 
      \[
        \LDPM(\frk{m}_{n+1})\leq\LDPM(\frk{m}_{n})+1 \qquad\text{for all $n\geq 0$.}
      \]
 \end{lem}

 \begin{proof}
     {Each step of the KMSW bijection (Definition~\ref{def-kmsw}) adds a single non-missing edge to the oriented planar map. Moreover, the edge $\lambda_{n+1}$ added when passing from $\mathfrak m_n$ to $\mathfrak m_{n+1}$ is always the last edge of the directed path that makes up the upper-left boundary of the map $\mathfrak m_{n+1}$. Using that the upper right boundary of $\mathfrak m_{n+1}$ consists exclusively of missing edges, one can show inductively that any directed path in this map which contains $\lambda_{n+1}$ must in fact have $\lambda_{n+1}$ as its last step. In particular, given a directed path in $\mathfrak m_{n+1}$ which goes through $\lambda_{n+1}$, we can produce a directed path in $\mathfrak m_{n}$ by simply ignoring its last edge. Directed paths in $\mathfrak m_{n+1}$ which do not contain $\lambda_{n+1}$ are already directed paths in $\mathfrak m_n$. In any case, given a directed path of length $\LDPM(\mathfrak m_{n+1})$ in $\mathfrak m_{n+1}$, there exists a directed path in $\mathfrak m_n$ of length at least $\LDPM(\mathfrak m_{n+1})-1$. This implies the desired inequality.}
  \end{proof}

Let  
\begin{equation}\label{eq:inf-walk-encoding}
    \mcl Z:\BB Z\to \BB Z^2
\end{equation}
be a bi-infinite walk
with i.i.d.\ increments in $\mcl I$
distributed as $(L,R)$ from \eqref{eq:exp-var-coord} normalized so that $\mcl Z(0)=0$.  Recall that we denote by $M_{-\infty,\infty}$ the corresponding map obtained via the KMSW bijection of Definition~\ref{def-kmsw}; and we call it the \textbf{infinite $\Omega$-weighted bipolar-oriented planar map}.
In particular, for each time $i \in\BB Z$, we denote by 
\[\lambda_i = (\lambda_i^-,\lambda_i^+)\] the oriented edge corresponding to the increment $\mcl Z_i-\mcl Z_{i-1}$.
The map $M_{-\infty,\infty}$ has no source or sink. The rooted map $(M_{-\infty,\infty},\lambda_0)$ has the local-limit characterization stated in Section~\ref{sect:orient}; see~\cite[Proposition 2.11]{bgw-bipolar-universality-prelim}.

Recall also that $M_{a,b}$ is the directed submap (with missing edges) of $M_{-\infty,\infty}$ obtained by applying the KMSW bijection of Definition~\ref{def-kmsw} to the walk $\mcl Z|_{[a,b]}$.

\begin{lem}\label{lem:indep-equid-maps}
    Fix $2k$ integers $n^1_{s}\leq n^1_{e} \leq n^2_{s}\leq n^2_{e}\leq \dots \leq n^k_{s}\leq n^k_{e}$. The maps $\{M_{n^i_{s}, n^i_{e}}\}_{i=1}^k$ are jointly independent. Moreover, $M_{n^i_{s},n^i_{e}}\eqd M_{0,n^i_{e}-n^i_{s}}$.
\end{lem}

\begin{proof}
    This is a simple consequence of the definition of the KMSW bijection (recall Remark~\ref{remark-kmsw-infinite}) and the fact that the walk $\mathcal Z$ has i.i.d.\ increments.
\end{proof}

\subsubsection{Reflected KMSW bijection and discrete flow lines}\label{sect-discr-flow}

\begin{figure}[t!]
\begin{center}
\includegraphics[width=0.9\textwidth]{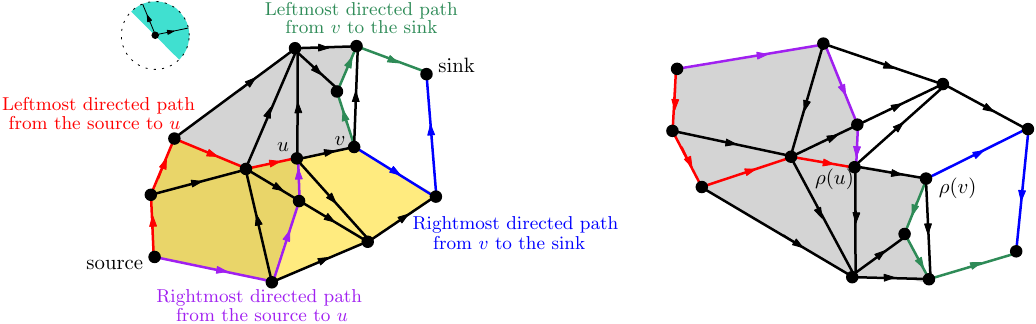}   
\caption{\label{fig-bipolar} 
\textbf{Left:}  A bipolar-oriented planar map, drawn so that edges are directed from south-west to north-east (i.e., edges can point in the direction highlighted in turquoise in the top-left circle).
The four colored directed paths are the analogues of the colored paths introduced in the infinite setting. The KMSW bijection  first explores the edges in the yellow area and then the edges in the complementary region.
\textbf{Right:} The bipolar-oriented planar map on the left is now shown after applying an orientation-reversing homeomorphism. The reflected KMSW bijection first explores the edges in the gray area and then the edges in the complementary region. The corresponding gray area is also shown on the left.
}
\end{center}
\end{figure}

We also consider the \textbf{reflected KMSW bijection}, which is the KMSW bijection applied after reflecting the planar embedding, followed by exchanging the two coordinates of the encoding walk. More precisely, fix an orientation-reversing homeomorphism $\varrho:\BB C\to\BB C$ and let\footnote{We stress that applying an orientation-reversing homeomorphism is not equivalent to just reversing all edge orientations.}
\[
    \wt M_{-\infty,\infty}:=\varrho(M_{-\infty,\infty}),
\]
rooted at the edge $\varrho(\lambda_0)$; see Figure~\ref{fig-bipolar} for an example in the finite setting.

Although the KMSW bijection of Lemma~\ref{lem:walk-encoding} is stated for finite maps, it naturally extends to the present bi-infinite setting. Indeed, one can exhaust $\wt M_{-\infty,\infty}$ by finite KMSW submaps and apply the inverse finite KMSW bijection to each of them. By the uniqueness of the finite KMSW bijection, the resulting finite sequences of increments are compatible on overlapping submaps. They therefore determine a bi-infinite sequence of increments in $\mcl I$, unique up to a translation of its time index. We choose the time indexing so that the root edge $\varrho(\lambda_0)$ corresponds to the increment between time $-1$ and $0$. After exchanging the two coordinates and fixing the additive constant by requiring $\wt{\mcl Z}(0)=0$, this determines a unique bi-infinite walk
\begin{equation}\label{eq:inf-walk-encoding-dual}
    \wt{\mcl Z}\mathrel{=}(\wt{\mcl L},\wt{\mcl R}):\BB Z\to\BB Z^2.
\end{equation}
For each $i\in\BB Z$, let
\[
    \wt\lambda_i=(\wt\lambda_i^-,\wt\lambda_i^+)
    \in\mcl E(M_{-\infty,\infty})
\]
be the image under $\varrho^{-1}$ of the edge of $\wt M_{-\infty,\infty}$ corresponding to time $i$ in the reflected exploration. In particular, $\wt\lambda_0=\lambda_0$.

Applying the KMSW bijection to $(\wt{\mcl R},\wt{\mcl L})$ gives $\wt M_{-\infty,\infty}$, and hence gives back $M_{-\infty,\infty}$ after applying $\varrho^{-1}$. Moreover, $\wt{\mcl Z}$ has i.i.d.\ increments in $-\mcl I$ distributed as $(-L,-R)$ from \eqref{eq:exp-var-coord}. We stress that the walk $\wt{\mcl Z}$ is determined by $M_{-\infty,\infty}$, which in turn is determined by the walk $\mcl Z$ in \eqref{eq:inf-walk-encoding}. Applying the same argument with the roles of $M_{-\infty,\infty}$ and $\wt M_{-\infty,\infty}$ reversed shows, conversely, that $\mcl Z$ is determined by $\wt{\mcl Z}$. Thus, $\mcl Z$ and $\wt{\mcl Z}$ determine each other.

\medskip

We have the following property for directed paths in $M_{-\infty,\infty}$.

\begin{lem}\label{lem:directed-path-KMSW}
    Let $P$ be a directed path in $M_{-\infty,\infty}$. The order in which the edges of $P$ appear along the path is consistent with the order in which they are added by the KMSW bijection. (The same statement holds with the reflected KMSW bijection in place of the KMSW bijection.)

    As a consequence, if $e_1$ and $e_2$ are edges of $P\cap M_{a,b}$, with $e_1$ preceding $e_2$ along $P$, then the portion of $P$ from $e_1$ to $e_2$ is entirely contained in $M_{a,b}$.
\end{lem}

\begin{proof}
We prove the claim for the KMSW bijection, then the proof for the reflected KMSW bijection is similar.

By inspection of the KMSW bijection (Definition~\ref{def-kmsw}), when a new edge is added, it cannot be followed by an edge which was added at an earlier time. Consequently, if $e_1,e_2,\ldots,e_k$ are the edges of a directed path in the order in which they are traversed, then their KMSW indices are increasing. This proves the first assertion.

Now suppose that $e_1,e_2\in M_{a,b}$. The edges of $M_{a,b}$ are precisely those added during the KMSW bijection between times $a$ and $b$. Hence, by the first assertion, every edge of $P$ lying between $e_1$ and $e_2$ is also added between the times at which $e_1$ and $e_2$ are added, and therefore belongs to $M_{a,b}$.
\end{proof}

\medskip

As explained in~\cite[Section 1.2]{kmsw-bipolar}, the edges incident to any vertex $v$ of $M_{-\infty,\infty}$ form two contiguous blocks in cyclic order: one consisting of incoming edges and one consisting of outgoing edges. Consequently, there is a unique leftmost outgoing edge from $v$, and similarly, a unique rightmost outgoing edge. Starting from $v$ and repeatedly traversing the leftmost outgoing edge from the current vertex produces the {\textbf{leftmost directed path} from $v$ to $\infty$; leftmost directed paths will be shown in green in all figures. The \textbf{rightmost directed path} from $v$ to $\infty$ is defined analogously; it will be shown in blue in the figures.
Applying the same construction after reversing all edge orientations, and then reversing the resulting paths, defines the \textbf{leftmost} and \textbf{rightmost directed paths} from $\infty$ to $v$, which will be shown in red and purple, respectively. For brevity, we often refer to these paths only by their corresponding color.}

\medskip

\begin{figure}[t!]
\begin{center}
\includegraphics[width=.55\textwidth]{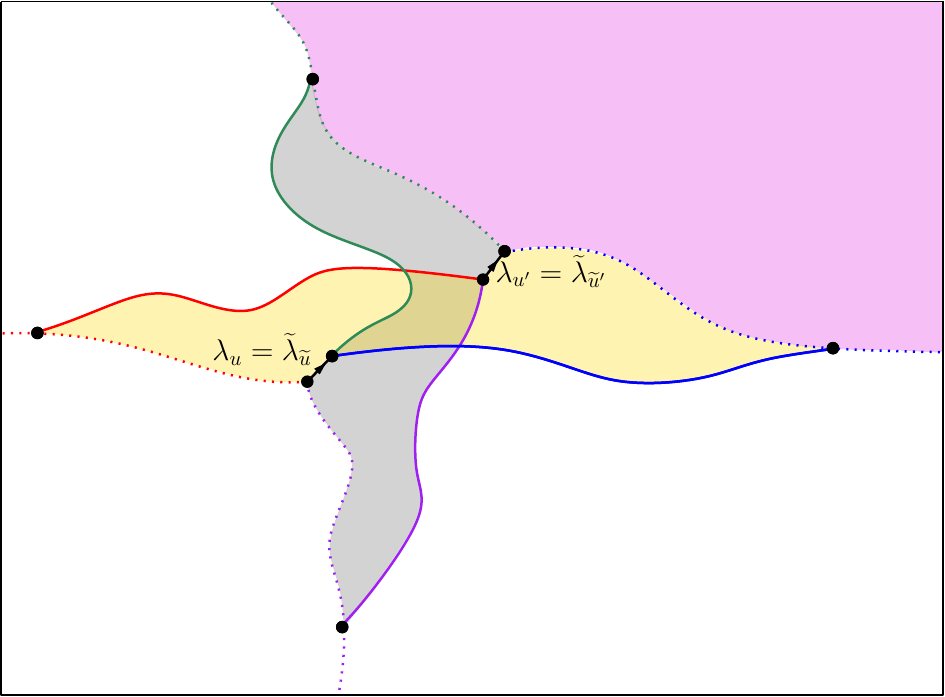}  
\caption{\label{fig-KMSW-flow}  
The green, blue, purple and red paths, as defined in Section~\ref{sect-discr-flow}, from the vertices of  $\lambda_u=\wt \lambda_{\wt u}$ and $\lambda_{u'}=\wt \lambda_{\wt u'}$ are shown. The regions corresponding to $\{\lambda_{i}\}_{i\in[ u,  u']\cap \BB Z}$ and $\{\wt \lambda_{i}\}_{i\in[\wt u, \wt u']\cap \BB Z}$ are highlighted in yellow and gray, respectively. The dotted edges on the boundary of each region are not included in $\{\lambda_{i}\}_{i\in[ u,  u']\cap \BB Z}$ and $\{\wt \lambda_{i}\}_{i\in[\wt u, \wt u']\cap \BB Z}$.
The violet region corresponds to the edges $\{\lambda_i:i> u'\}\cap\{\wt\lambda_j:j> \wt u'\}$. Note that the blue and green dotted edges on the boundary of that region are included in $\{\lambda_i:i> u'\}\cap\{\wt\lambda_j:j> \wt u'\}$.
}
\end{center}
\end{figure}

Fix now $u\leq u'$. The red paths from $\infty$ to $\lambda_u^-$ and $\lambda_{u'}^-$, the blue paths from $\lambda_u^+$ and $\lambda_{u'}^+$ to $\infty$, and the edges $\lambda_u$ and $\lambda_{u'}$ bound a possibly degenerate region. By the KMSW bijection in  Definition~\ref{def-kmsw}, the set of edges
\[
    \{\lambda_i:i\in[u,u']\cap\BB Z\}
\]
consists precisely of all edges in the interior of this region, together with $\lambda_u$, $\lambda_{u'}$, the segment of the red path from the last common vertex of the two red paths (which exists by the backward analogue of~\cite[Lemma 2.15]{bgw-bipolar-universality-prelim})\footnote{For each integer $i$, the red path ending at $\lambda_i^-$, together with $\lambda_i$, forms the non-missing upper-left boundary of the past KMSW map $M_{-\infty,i}$. For $i<j$, passing from $M_{-\infty,i}$ to $M_{-\infty,j}$ involves only finitely many KMSW steps, so these boundaries differ by finitely many edges. Hence the two red paths agree sufficiently far in the past and have a last common vertex.} to $\lambda_{u'}^-$, and the segment of the blue path from $\lambda_u^+$ to the first common vertex of the two blue paths. No other boundary edge belongs to this set. This region is shown in yellow in Figure~\ref{fig-KMSW-flow}; the included colored boundary segments are solid, whereas the excluded ones are dotted.

Similarly, fix $\wt u\leq\wt u'$. The purple paths from $\infty$ to $\wt\lambda_{\wt u}^-$ and $\wt\lambda_{\wt u'}^-$, the green paths from $\wt\lambda_{\wt u}^+$ and $\wt\lambda_{\wt u'}^+$ to $\infty$, and the edges $\wt\lambda_{\wt u}$ and $\wt\lambda_{\wt u'}$ bound a possibly degenerate region. The set
\[
    \{\wt\lambda_i:i\in[\wt u,\wt u']\cap\BB Z\}
\]
consists precisely of all edges in the interior of this region, together with $\wt\lambda_{\wt u}$, $\wt\lambda_{\wt u'}$, the segment of the purple path from the last common vertex of the two purple paths to $\wt\lambda_{\wt u'}^-$, and the segment of the green path from $\wt\lambda_{\wt u}^+$ to the first common vertex of the two green paths. No other boundary edge belongs to this set. This region is shown in gray in Figure~\ref{fig-KMSW-flow}; the included colored boundary segments are solid, whereas the excluded ones are dotted.

\begin{lem}\label{lem:reachable-edges}
    The set of edges of $M_{-\infty,\infty}$ that can be reached from an edge $\lambda_u=\wt \lambda_{\wt u}$ by a directed path is equal to $\{\lambda_i:i\geq u\}\cap\{\wt\lambda_j:j\geq \wt u\}$.
\end{lem}

\begin{proof}
Suppose first that $e$ is the last edge of a directed path whose first edge is $\lambda_u=\wt\lambda_{\wt u}$. Applying Lemma~\ref{lem:directed-path-KMSW} to this path and, after applying $\varrho$, to the corresponding path in $\wt M_{-\infty,\infty}$ gives
\[
    e=\lambda_i=\wt\lambda_j
    \qquad\text{for some }i\geq u\text{ and }j\geq\wt u.
\]
This proves one inclusion.

Conversely, let
\[
    e=\lambda_i=\wt\lambda_j,
    \qquad i\geq u,\quad j\geq\wt u.
\]
There is nothing to prove if $e=\lambda_u$. By the two contour descriptions preceding the lemma, the set
\[
    \bigl(\{\lambda_k:k\geq u\}
    \cap\{\wt\lambda_\ell:\ell\geq\wt u\}\bigr)
    \setminus\{\lambda_u\}
\]
is precisely the set of edges lying in the closed region between the green and blue paths from $\lambda_u^+$ to $\infty$, with both boundary paths included. 

Every vertex of this region other than $\lambda_u^+$ has an incoming edge contained in the region. Indeed, for a boundary vertex this is the preceding edge of the green or blue path. An interior vertex has an incoming edge, and such an edge cannot come from outside the region without crossing one of its boundary paths.

Starting with the one-edge path consisting of $e$, repeatedly prepend such an incoming edge at its initial vertex. Each time an edge is prepended, both of its KMSW indices are strictly smaller than those of the former first edge, by Lemma~\ref{lem:directed-path-KMSW}. Since all of the prepended edges remain in the displayed intersection, their indices are bounded below by $u$ and $\wt u$. The procedure therefore terminates after finitely many steps, necessarily when the initial vertex of the resulting path is $\lambda_u^+$. Prepending $\lambda_u$ gives a directed path whose first edge is $\lambda_u$ and whose last edge is $e$.
\end{proof}

\subsection{Space-filling whole-plane SLEs and LQG surfaces}\label{sect:LQG-SLE}

In this section, we review several definitions and preliminary results concerning space-filling whole-plane SLEs and LQG. For readers unfamiliar with these objects, we emphasize that, in order to understand the statements and proofs in this paper, it suffices to take as given the properties stated in Sections~\ref{sec-intro-lqg-area}, \ref{sec:SLE_as_flow}, and \ref{sect:SLES}.

\subsubsection{Properties of the Liouville quantum gravity area measure}\label{sec-intro-lqg-area}

The $\gamma$-quantum cone $(\BB C,\Phi,0,\infty)$ is a special type of LQG surface introduced in \cite[Section~4.3]{wedges}. Its precise definition will not be important for our purposes.
If $\Phi$ is the field associated with a $\gamma$-quantum cone $(\BB C,\Phi,0,\infty)$, then $\Phi$ is a minor modification of the whole-plane GFF, and one can define the \textbf{LQG area measure} $\mu_\Phi$ on $\BB C$, which is a limit of regularized versions of $e^{\gamma \Phi} \,d^2 z$, where $d^2z$ denotes Lebesgue measure on $\BB C$~\cite{kahane,shef-kpz,rhodes-vargas-log-kpz}. See also~\cite{bp-lqg-notes} for an introduction to LQG theory.

Almost surely, the measure $\mu_\Phi$ has the following properties:
\begin{enumerate}
	\item $\mu_\Phi$ assigns positive mass to every nonempty open set~\cite[Theorem 2.1]{bp-lqg-notes};
	\item $\mu_\Phi$ assigns zero mass to every point~\cite[Theorem 2.1]{bp-lqg-notes};
	\item $\mu_\Phi$ is mutually singular with respect to Lebesgue measure~\cite[Proposition~3.4 and the subsequent discussion]{shef-kpz}.
    \item The union of the sets of multiple points of $\eta$ and $\wt\eta$ has zero $\mu_\Phi$-measure~\cite[Proof of Proposition~1.13]{bhsy-baxter-permuton}.
\end{enumerate}

\subsubsection{Space-filling SLEs from the flow lines of a whole-plane Gaussian free field}\label{sec:SLE_as_flow}

Let\footnote{Many results stated in this section generalize to the case $\kappa > 4$ but for the purposes of this paper it is enough to consider $\kappa \geq 8$.} $\kappa \geq 8$. The \textbf{whole-plane space-filling SLE$_\kappa$} from $\infty$ to $\infty$ is a random non-self-crossing space-filling curve $\eta$ in the complex plane $\BB C$ which starts and ends at $\infty$.

We give here a brief description of the construction of the whole-plane space-filling SLE$_\kappa$ curve $\eta$ from the flow lines of a whole-plane Gaussian free field (GFF), following~\cite[Section 1.2.3]{ig4} (see also~\cite[Section 1.4.1]{wedges}). The fundamental idea of the definition is based on the so-called SLE \emph{duality}, which states that when $\kappa \geq 8$ the outer boundary of an SLE$_\kappa$ curve stopped at a given time should consist of one or more SLE$_{16/\kappa}$-type curves~\cite{zhan-duality1,zhan-duality2,dubedat-duality,ig1,ig4}. Let
\begin{equation*}
	\chi:=\frac{\sqrt\kappa}{2}-\frac{2}{\sqrt\kappa}.
\end{equation*}
Let $\Psi$ be a whole-plane GFF viewed modulo additive multiples of $2\pi\chi$, as in~\cite{ig4}. 
Also, fix an angle $\theta\in[-\pi/2,\pi/2]$. We invite the reader to compare the next explanations with the left-hand sides of Figure~\ref{fig-SLEs-intersections-k12} (for the case $\kappa\geq 12$) and Figure~\ref{fig-SLEs-intersections-ksmall} (for the case $\kappa\in(8,12)$).  For $z\in\BB Q^2$, let $\beta_z^L$ and $\beta_z^R$ be the flow lines of $e^{i\Psi/\chi}$ started from $z$, in the sense of~\cite[Theorem 1.1]{ig4}, with angles\footnote{We measure angles in counter-clockwise order, where zero angle corresponds to the north direction.} $\theta$ and $\theta-\pi$, respectively.\footnote{In all our figures, when $\theta=\pi/2$, we always draw $\beta_z^L$ and $\beta_z^R$ in red and blue; while when $\theta=\wt{\theta}-\pi/2$ we always draw $\beta_z^L$ and $\beta_z^R$ in green and purple. Recall that $\wt{\theta}$ is as in \eqref{eq:defn-theta-tilde}. In particular, the angle gap between the blue and the green flow line is exactly $\wt{\theta}$.} 
Each of these flow lines is a whole-plane SLE$_{16/\kappa}(2-16/\kappa )$ curve from $z$ to $\infty$. Importantly, the GFF $\Psi$ establishes a coupling between these curves. Moreover, these flow lines will be the left and right outer boundaries of the space-filling SLE$_\kappa$ $\eta$ stopped when it hits the point $z$. 

By~\cite[Theorem 1.9]{ig4}, for distinct $z,w\in\BB Q^2$, the flow lines $\beta_z^L$ and $\beta_z^R$ cannot cross $\beta_w^L \cup \beta_w^R$.  Furthermore, a.s.\ the flow lines $\beta_z^L$ and $\beta_w^L$ (resp.\ $\beta_z^R$ and $\beta_w^R$) eventually merge into each other.

We define a total ordering on $\BB Q^2$ by declaring that $z$ comes before $w$ if and only if $w$ lies in a connected component of $\BB C\setminus (\beta_z^L\cup \beta_z^R)$ which lies to the right of $\beta_z^L$ and to the left of $\beta_z^R$. It follows from~\cite[Theorem 1.16]{ig4} (see also~\cite[Footnote 4]{wedges}) that there is a unique space-filling path $\eta$ from $\infty$ to $\infty$ which hits the points of $\BB Q^2$ in the prescribed order and is continuous when it is time-parametrized, e.g., as in \eqref{eq:time-parm-SLE}.  This curve $\eta$ is defined to be the \textbf{space-filling SLE$_\kappa$ counterflow line of $\Psi$ from $\infty$ to $\infty$ of angle\footnote{In this paper we are using the convention that a counterflow line of angle $\theta$ has the \emph{same} direction as a flow line of angle $\theta$. We point out that in other papers (for instance, \cite{ig1}) the authors might use the opposite convention, that is, a counterflow line of angle $\theta$ has the \emph{opposite} direction to a flow line of angle $\theta$.} $\theta-\pi/2$}.

The law of the curve $\eta$ does not depend on $\theta$, but the coupling of $\eta$ with $\Psi$ depends on $\theta$. In particular, if $\eta$ and $\wt \eta$ are the space-filling SLE counterflow lines of $\Psi$ with angles $0$ and $\wt\theta-\pi$ as in Section~\ref{sect-peano-scaling}, then $\eta$ and $\wt\eta$ are coupled together in a non-trivial way. By~\cite[Theorem 1.16]{ig4}, each of $\eta$ and $\wt \eta$ (viewed modulo time parametrization) is a.s.\ given by a measurable function of the other.

\subsubsection{Basic definitions and facts about space-filling whole-plane SLEs}\label{sect:SLES}

Let $\kappa \geq 8$. Recall that the \textbf{whole-plane space-filling SLE$_\kappa$} from $\infty$ to $\infty$ is a random non-self-crossing space-filling curve $\eta$ in the complex plane $\BB C$ which starts and ends at $\infty$. We view $\eta$ as a curve defined modulo monotone increasing time re-parametrization. We  record some of its qualitative properties which follow from the construction in~\cite{ig4} and will be often used in this paper. 

\begin{enumerate}
	\item The curve $\eta$ is a two-sided version of chordal SLE$_\kappa$; see \cite[Section 6.1]{lawler-book} for an introduction to chordal SLEs. It can be obtained as a local limit of chordal SLE$_\kappa$ by zooming in near a fixed interior point and recentering the full curve’s time parametrization at its hitting time of that point. In particular, for any two times $s < t$ the region $\eta([s,t])$ is simply connected.  All these facts follow from the construction of space-filling SLEs from flow lines as detailed in \cref{sec:SLE_as_flow} and \cite[Proposition 2.10]{ig4}.
	
	\item For each fixed $z\in\BB C$, the left and right outer boundaries of $\eta$ stopped when it hits $z$ are a pair of coupled whole-plane SLE$_{16/\kappa}(2-16/\kappa)$ curves from $z$ to $\infty$ (whole-plane SLE$_{16/\kappa}(\rho)$ for $\rho > -2$ is a variant of whole-plane SLE introduced in~\cite[Section 2.1]{ig4}).  In particular, they are two interior flow lines of a whole-plane GFF whose angles differ by $\pi$. These flow lines intersect only at their common starting point $z$.

	\item Almost surely, $\eta([a,b])$ has nonempty interior for every $a<b$. Let $\mu$ be a locally finite, non-atomic Borel measure on $\BB C$ which assigns positive mass to every nonempty open set and zero mass to the multiple points of $\eta$. Then $\eta$ admits a continuous parametrization on an open interval $I\subseteq\BB R$ such that 
    \begin{equation}\label{eq:time-parm-SLE} 
    \mu(\eta([a,b]))=b-a \qquad\text{for all }a,b\in I\text{ with }a<b. 
    \end{equation} 
    Moreover, $\eta:I\to\BB C$ is proper: $\eta^{-1}(K)$ is compact in $I$ for every compact $K\subseteq\BB C$. This follows from \cite[Lemma~8.11]{wedges}, since properness is preserved by the increasing homeomorphism defining the time change.

    \item Consider $(\Phi,\eta,\widetilde\eta)$ as in Section~\ref{sect-peano-scaling}, with both curves parametrized by $\mu_\Phi$-LQG mass and normalized so that $\eta(0)=\widetilde\eta(0)=0$. For each deterministic $t\in\mathbb R$, let $\widetilde t:=\inf\{s\in\mathbb R: \widetilde\eta(s)=\eta(t)\}$. Then there exists a random $a_t\in\mathbb C\setminus\{0\}$ such that, setting $f_t(z):=a_tz+\eta(t)$ and $Q:=2/\gamma+\gamma/2$, we have 
    \[ 
        \bigl( \Phi\circ f_t+Q\log|a_t|, f_t^{-1}\circ\eta(\cdot+t), f_t^{-1}\circ\widetilde\eta(\cdot+\widetilde t) \bigr) \stackrel{d}{=} (\Phi,\eta,\widetilde\eta). 
    \] 
    The coordinate change preserves the LQG mass parametrizations, since $\mu_{\Phi\circ f_t+Q\log|a_t|}(A)=\mu_\Phi(f_t(A))$ for every Borel set $A\subset\mathbb C$. We refer to this property as \textbf{re-rooting invariance}. The corresponding statement with only the decoration $\eta$ is given by \cite[Theorem~1.9]{wedges}. It extends to the coupled pair because $\widetilde\eta$, viewed modulo time parametrization, is a conformally covariant measurable function of $\eta$ viewed modulo time parametrization; see \cite[Theorem~1.16]{ig4}.

	\item For each fixed $z\in\BB C$, a.s.\ $\eta$ hits $z$ exactly once. The maximum number of times that $\eta$ hits any $z\in\BB C$ is 3 \cite[Lemmas~8.12-8.13 and (8.9)]{wedges}. Furthermore, it is a.s.\ the case that any point $z$ that $\eta$ hits more than once lies on a flow line or dual flow line started at a different rational point~\cite[Lemma 8.11]{wedges}.
	
	\item  A \textbf{merge point} of $\eta$, seen as a space-filling SLE$_\kappa$ counterflow line of a whole-plane GFF of angle zero, is a point $z\in \BB C$ such that, for some two distinct points $x, y \in \BB C$ with rational
	coordinates, the $\pi/2$-angle flow lines (or the $-\pi/2$-angle flow lines)  started at $x$ and $y$ merge at $z$.
	Almost surely, all merge points are triple points.
	A.s., every triple point is a merge point and the set of merge points of $\eta$ is countable.
	
	\item\label{item7_SLE} Let now $\eta$ and $\wt \eta$ be the space-filling SLE counterflow lines of $\Psi$ with angles $0$ and $\wt\theta-\pi$, as in Section~\ref{sect-peano-scaling} and with $\wt\theta$ defined as in \eqref{eq:defn-theta-tilde}.  
    For each deterministic $z\in\mathbb C$, let $\tau_z$ and $\widetilde\tau_z$ be the almost surely unique times at which $\eta$ and $\widetilde\eta$ visit $z$, respectively. Thanks to \cite[Theorem 1.7]{ig4} (see also~\cite[Lemma 3.2]{bg-permuton-msrble} for a more detailed statement), if $\kappa\ge12$, then almost surely 
    \[ 
    \partial\eta((-\infty,\tau_z]) \cap \partial\widetilde\eta((-\infty,\widetilde\tau_z]) =\{z\}. 
    \]
    
	However, when $\kappa\in (8,12)$, there exist (uncountably many) points of $\BB C$ that are hit twice by both SLEs. This is because the boundaries of $\eta((-\infty,\tau_z])$ and $\wt \eta((-\infty,\wt \tau_z])$ can intersect each other multiple times; recall Figure~\ref{fig-SLEs-intersections-ksmall}.
\end{enumerate}

\section{Concentration bounds for LDP}\label{sec:concentration}

In this section, we prove Proposition~\ref{prop:concentration_around_median}.

\begin{proof}[Proof of Proposition~\ref{prop:concentration_around_median}]
We prove the two bounds in the proposition statement separately.

\medskip

\noindent\emph{\textbf{Step 1: Proof of \eqref{eq:concentration_LDP1}.}} 
Write $n_\varepsilon:=\lfloor \varepsilon n\rfloor$. If $n_\varepsilon=0$, then $m(n_\varepsilon)=0$ and the probability to be bounded is zero, so we may assume that $n_\varepsilon\geq1$. Thanks to Lemma~\ref{lem:indep-equid-maps}, we can find within $M_{0,n}$ $t:=\lfloor n/n_\varepsilon\rfloor$ jointly independent planar maps (with missing edges) \[M_{0,n_\varepsilon}, M_{n_\varepsilon,2n_\varepsilon},\ldots,M_{(t-1)n_\varepsilon,tn_\varepsilon}.\] Each of these planar maps is distributed as $M_{0,\lfloor \varepsilon n\rfloor}$. Hence, by the definition of the median, each map $M_{in_\varepsilon,(i+1)n_\varepsilon}$ has at least a $1/2$ probability of containing a directed path of length at least $m(\lfloor \varepsilon n\rfloor)$. Since a directed path in any one of the maps $M_{in_\varepsilon,(i+1)n_\varepsilon}$ also constitutes a directed path in $M_{0,n}$, we have that \[\mathbb P\left[\LDPM(M_{0,n})< m(n_\varepsilon)\right] \leq \prod_{i=0}^{t-1} \left(1-\BB P\left[\LDPM(M_{in_\varepsilon,(i+1)n_\varepsilon}) \geq m(n_\varepsilon)\right]\right) \leq \left(\frac{1}{2}\right)^t=O\left(\frac{1}{2^{\varepsilon^{-1}}}\right),\] where in the last step we used that $t\geq\varepsilon^{-1}-1$.

\medskip

\noindent\emph{\textbf{Step 2: Proof of \eqref{eq:concentration_LDP2}.}} 
We fix $n$ and inductively define a sequence of integers $0=\tau_{0}<\tau_{1}<\ldots$ by setting
\[\tau_{k}:=\inf\left\{j\geq\tau_{k-1}+1\mid\LDPM(M_{\tau_{k-1},j})> m(n)\right\}\]
for all positive integers $k\geq 1$.

Note that the differences $\tau_{k}-\tau_{k-1}$, as $k$ ranges over all positive integers, are i.i.d.\ thanks to Lemma~\ref{lem:indep-equid-maps}.
It is clear that $\tau_1> n$ if and only if $\LDPM(M_{0,n})\leq m(n)$, and thus $\tau_1>n$ occurs with probability at least $1/2$ by definition of $m(n)$. Hence,
\begin{equation}\label{eq:tau_increment_bound}
\mathbb P\left[\tau_{k}-\tau_{k-1}> n\right]=\mathbb P\left[\tau_1> n\right]\geq \frac{1}{2}\,.
\end{equation}
Define $K$ as
\[
K:=\inf\left\{k\geq 1\mid\tau_{k}-\tau_{k-1}\geq n\right\}\,.
\]
By definition, $K\geq 1$, and~\eqref{eq:tau_increment_bound} tells us that $K$ is stochastically dominated by a random variable with law $\op{Geom}(1/2)$.

Since each step of the KMSW bijection can only increase the length of the longest directed path by at most $1$ (see Lemma~\ref{lem:LDP-control}), we get that
\begin{equation}\label{eq:m(n)-equal}
    \LDPM(M_{\tau_{k-1},\tau_k})=m(n)+1\quad\text{ for all $k\geq 1$.}
\end{equation}
Now, let $P$ be any directed path in $M_{0,n}$. Thanks to Lemma~\ref{lem:directed-path-KMSW}, the intersection $P_k:=P\cap M_{\tau_{k-1},\tau_k} $ is again a (possibly empty) directed path.
We assign length zero to empty paths.
Since $\tau_K-\tau_{K-1}\ge n$ by the definition of $K$, we have that $\tau_K\ge n$. Hence, $[0,n]\subseteq \cup_{k=1}^K[\tau_{k-1},\tau_k]$ and the subpaths $P_1,\ldots,P_K$ cover $P$. Therefore,
\[
|P|
\leq \sum_{k=1}^K |P_k|+K
\leq \sum_{k=1}^K \LDPM\left(M_{\tau_{k-1},\tau_k}\right)+K\,.
\]
Taking the maximum over all directed paths $P$ in $M_{0,n}$ gives
\[
\LDPM(M_{0,n})
\leq
\sum_{k=1}^K \LDPM\left(M_{\tau_{k-1},\tau_k}\right)+K
\stackrel{\eqref{eq:m(n)-equal}}{=}
K \, (m(n)+2)
\leq 2K\,(m(n)+1)\,.
\]
Recalling that $K$ is dominated by a variable with law $\op{Geom}(1/2)$, the result follows from a simple upper tail estimate for geometric random variables.
\end{proof}

\section{Proofs of tightness and continuity of the limiting metric}\label{sec:tightness}

The main goal of this section is to prove the tightness results in~\eqref{eq:tightness-statement}--\eqref{eq:subsequential-lim-all-R} of Theorem~\ref{thm:main-res}.

\smallskip

Recall the definition of the sets 
$\mcl U$ and $\mcl W$ from \eqref{eqn-cont-supp} and \eqref{eqn-cont-pairs}, and their discrete counterparts $\mcl U^n$ and $\mcl W^n$ from \eqref{eqn-discrete-supp} and \eqref{eqn-discrete-pairs}.
{In preparation for the proofs of~\eqref{eq:tightness-statement} and \eqref{eq:subsequential-lim-all-R}, we will begin by obtaining two preliminary results (namely, Proposition~\ref{prop:tight-for-fixed-R} and Lemma~\ref{lem:equicontinuity_estimate}). We notify the reader that certain ideas and constructions appearing in this section will be used later in Section~\ref{sect:prop-sub-lim} to establish the different properties listed in Theorem~\ref{thm:main-res} for the subsequential limit $(\mcl W, D)$.}

\medskip

Recall that $m(k)$ is the median of $\LDPM(M_{0,k})$, as introduced in~\eqref{eq:defn-m(n)}. Thanks to  \eqref{eq:median-power-law}, there exist two constants $c,C>0$ such that for all $k\in\mathbb N$,
\begin{equation*}
   c k^{\alpha} \leq m(k)+1\leq C k^{\alpha}.
\end{equation*}
Combining this with the upper-tail estimate in \eqref{eq:concentration_LDP2} of Proposition~\ref{prop:concentration_around_median} and the stationarity property of Lemma~\ref{lem:indep-equid-maps}, we get that there exist two (possibly different) constants $c,C>0$ such that, for every
$a\in\mathbb Z$, $k\in\mathbb N$, and $A\geq 1$,
\begin{equation}
    \mathbb P\left[ \LDPM(M_{a,a+k})>A k^{\alpha}\right]\leq C e^{-cA}.\label{eq:cell-upper-tail}
\end{equation}
The same estimate holds with $M$ replaced by $\widetilde M$, after possibly changing $c$ and $C$. Indeed, set $\widetilde\Omega=(\widetilde\omega_{a,b})_{a,b\ge1}$, where $\widetilde\omega_{a,b}:=\omega_{b,a}$. Recall from Section~\ref{sect-discr-flow} that the ordinary KMSW encoding $(\wt{\mcl R},\wt{\mcl L})$ of the reflected map has i.i.d.\ increments distributed as $(-R,-L)$. By~\eqref{eq:nu-distrib}, this is the increment law corresponding to $\widetilde\Omega$. The transposed weights still satisfy~\eqref{eq:ass-weights-1}--\eqref{eq:ass-weights-3}, and since $\op{Corr}(-R,-L)=\rho$, the values of $\gamma$ and $\alpha$ remain the same. We now apply Corollary~\ref{cor:scaling_m} and Proposition~\ref{prop:concentration_around_median} to $\widetilde\Omega$. Together with the stationarity of the encoding increments, these results give~\eqref{eq:cell-upper-tail} for $\widetilde M$. By decreasing $c$ and increasing $C$ if necessary, we can take the same constants in both estimates.

\subsection{Preliminary result 1: Tightness for fixed \texorpdfstring{$R$}{R}.} 
{Here, we prove the following proposition.}

\begin{prop}\label{prop:tight-for-fixed-R}
    For each fixed $R>0$, the sequence 
        \begin{equation*}
            \Gamma_n^R := \op{Graph} \left( \mathcal W^n\cap[-R,R]^4,D^n \right)
        \end{equation*}
    is tight in the space of nonempty compact subsets of $\mathbb R^4\times\mathbb R$, equipped with the Hausdorff topology.
\end{prop}

\begin{proof} 
Recall the definition of the maps $M_{a,b}$ and of the LDP-diameter 
$\LDPM(M_{a,b})$ from \eqref{eq-defn-diameter}.
Proposition~\ref{prop-cell-ldp} ensures that for each $\delta \in (0,1)$ there exists $C = C(\delta) >1$ such that, for each $n\in\BB Z_{\geq 1}$ {and each $k\in\mathbb Z$}, it holds with probability at least $1-\delta$ that{
\begin{equation}\label{eqn-cell-ldp-2}
    C^{-1} n^{\alpha} \leq \LDPM(M_{k,k+n})+1 \leq C n^{\alpha}.    
\end{equation}}
Fix now $R>0$. If
\[ (\mathbf u,\mathbf v) \in \mathcal W^n\cap[-R,R]^4, \] 
then the edge $e_{\mathbf u}$ corresponding to $\mathbf u$ and the edge $e_{\mathbf v}$ corresponding to $\mathbf v$ are both contained in the map $M_{\lfloor-Rn\rfloor,\lceil Rn\rceil}$ (recall~\eqref{eqn-discrete-peano}). Hence, thanks to Lemma~\ref{lem:directed-path-KMSW}, every edge of any directed path from $e_{\mathbf u}$ to $e_{\mathbf v}$ is contained in the map $M_{\lfloor-Rn\rfloor,\lceil Rn\rceil}$. Consequently, recalling the definition in \eqref{eqn-discrete-dist}, we obtain that 
\begin{equation}
    \sup_{(\mathbf u,\mathbf v)\in \mathcal W^n\cap[-R,R]^4}D^n(\mathbf u,\mathbf v)\leq n^{-\alpha} \LDPM(M_{\lfloor-Rn\rfloor,\lceil Rn\rceil}).
    \label{eq:local-D-bound}
\end{equation}
It follows from \eqref{eqn-cell-ldp-2} that the right side of \eqref{eq:local-D-bound} is tight. Hence, for every $\delta>0$, there exists $K=K(R,\delta)>0$ such that
\[ 
\mathbb P\left[ \Gamma_n^R\subset[-R,R]^4\times[0,K] \right]\geq 1-\delta,\qquad \text{for every $n\geq 1$.}
\] 
We further observe that $\Gamma_n^R$ is nonempty, since $\mathcal W^n\cap[-R,R]^4$ is nonempty: it includes the point $((0,0),(0,0))$.
The space of nonempty closed subsets of the compact set $[-R,R]^4\times[0,K]$ is compact for the Hausdorff topology, by the Blaschke selection theorem. Hence, for each fixed $R>0$, the sequence $\{\Gamma_n^R\}_{n\in\mathbb N}$ is tight in the space of nonempty compact subsets of $\mathbb R^4\times\mathbb R$ equipped with the Hausdorff topology.
\end{proof}

\subsection{Preliminary result 2: Cell decomposition and stochastic equicontinuity.}

Fix $R>0$ and $\varepsilon\in(0,1)$. {Divide $[-R,R]$ into at most $2R\varepsilon^{-1}+1$ closed intervals of length  $\varepsilon$ (except possibly the last interval) which intersect only at their endpoints}. For each such interval $I$, let $I^+$ be the union of $I$ with the intervals immediately preceding and following it. Thus, $I^+$ has a length of at most $3\varepsilon$, and every interval of length at most $2\varepsilon$ is contained in some $I^+$; this fact will be useful later in the proof of Lemma~\ref{lem:equicontinuity_estimate}.

Let $\Delta_{n,R}(\varepsilon)$ be $n^{-\alpha}$ times the maximum, over all intervals $I$ in this partition, of
\begin{equation}\label{eq:defn-Delta}
    \LDPM(M_{\lfloor n\inf I^+\rfloor,\lceil n\sup I^+\rceil}) \quad\text{and}\quad  \LDPM(\wt M_{\lfloor n\inf I^+\rfloor, \lceil n\sup I^+\rceil}),
\end{equation}
where we recall that $\wt{M}_{a,b}$ is the map obtained by applying the KMSW bijection to the walk $(\wt{\mathcal R},\wt{\mathcal L})$ in \eqref{eq:inf-walk-encoding-dual} from time $a$ to time $b$.
There are $O_R(\varepsilon^{-1})$ such intervals. 

{For each $n\in\mathbb Z_{\geq1}$, $R>0$ and $\varepsilon\in(0,1)$, we define
\begin{equation}\label{eq:defn-omega}
    \omega_{n,R}(\varepsilon) := \sup\Bigl\{\left|D^n(\mathbf u,\mathbf v)-D^n(\mathbf u',\mathbf v')\right|:(\mathbf u,\mathbf v),(\mathbf u',\mathbf v')\in\mathcal W^n\cap[-R,R]^4,\notag\left\|(\mathbf u,\mathbf v) - (\mathbf u',\mathbf v')\right\|_\infty\leq\varepsilon\Bigr\}.
\end{equation}
The second preliminary result that we need is the following lemma.}

{
\begin{lem}\label{lem:equicontinuity_estimate}
Let $\Delta_{n,R}(\varepsilon)$ be as in \eqref{eq:defn-Delta}. For every $R>0$, we have that 
\begin{equation}
    \lim_{\varepsilon\to0}\limsup_{n\to\infty}\mathbb P\left[\Delta_{n,R}(\varepsilon) > C_0\varepsilon^{\alpha}\log\varepsilon^{-1}\right]=0.
    \label{eq:small-cell-goes-to-zero}
\end{equation} Furthermore, for every $\zeta>0$,
\begin{equation}
\lim_{\varepsilon\to0}\limsup_{n\to\infty}\mathbb P\left[\omega_{n,R}(\varepsilon)>\zeta\right]=0.
    \label{eq:stochastic-equicontinuity}
\end{equation}
\end{lem}}

{Note that, since $\varepsilon^{\alpha} \log\varepsilon^{-1}\rightarrow0 $ as $\varepsilon\to0$, \eqref{eq:small-cell-goes-to-zero} tells us that the LDP diameters of all KMSW cells of time length of order $\varepsilon n$, after multiplication by $n^{-\alpha}$, are uniformly small with probability tending to one.}

\begin{proof}[Proof of Lemma~\ref{lem:equicontinuity_estimate}]
The estimate in~\eqref{eq:cell-upper-tail} and a union bound imply that
\begin{equation}
    \mathbb P\left[\Delta_{n,R}(\varepsilon)> A\varepsilon^{\alpha}\right]
    \leq C_R\varepsilon^{-1}e^{-cA},
    \label{eq:small-cell-tail}
\end{equation}
uniformly for all sufficiently large $n$ (how large $n$ needs to be may depend on $\varepsilon$), for some suitable constants $c$ and $C_R$ (which are independent of $n$ and $\varepsilon$).
{
Taking $A=C_0\log\varepsilon^{-1}$ in \eqref{eq:small-cell-tail}, where $C_0$ is sufficiently large, gives precisely
\[ \lim_{\varepsilon\to0}\limsup_{n\to\infty}\mathbb P\left[\Delta_{n,R}(\varepsilon) > C_0\varepsilon^{\alpha}\log\varepsilon^{-1}\right]=0,
\] as desired.}

{The main content of the lemma lies in the second claim.
In order to prove \eqref{eq:stochastic-equicontinuity}, we compare LDP distances between nearby points of $\mathcal W^n$.} Let
\[ (\mathbf u,\mathbf v), (\mathbf u',\mathbf v') \in\mathcal W^n\cap[-R,R]^4 \]
and assume that
\begin{equation}\label{eq:uv-u'v'} \left\| (\mathbf u,\mathbf v)-(\mathbf u',\mathbf v') \right\|_\infty \leq\varepsilon. \end{equation}
Write
$\mathbf u=(u,\wt u), \mathbf u'=(u',\wt u'),$
and similarly $\mathbf v=(v,\wt v), \mathbf v'=(v',\wt v').$

We claim that
\begin{equation}
    \left|D^n(\mathbf u,\mathbf v) - D^n(\mathbf u',\mathbf v') \right|\leq 2\Delta_{n,R}(\varepsilon).
    \label{eq:endpoint-comparison}
\end{equation}
First, assume that $u=v$ (or, equivalently, that $\mathbf u=\mathbf v$). Then, $D^n(\mathbf u,\mathbf v)=0$ and, by \eqref{eq:uv-u'v'}, \[v'-u'\leq |v'-v|+|v-u'|=|v'-v|+|u-u'|\leq 2\varepsilon.\] In particular, $[u',v']\subset I^+$ for some interval $I^+$ as constructed {above~\eqref{eq:defn-Delta}}, and thus $D^n(\mathbf u',\mathbf v')\leq \Delta_{n,R}(\varepsilon)$, implying \eqref{eq:endpoint-comparison}. The case where $u'=v'$ is symmetrical. Therefore, for the rest of the proof, we assume that \[u<v\quad \text{and}\quad u'<v'.\]

Suppose now that $u'\geq v$. Since $u<v$ and $u'<v'$, we must have that $u<v\leq u'< v'$. Moreover, \eqref{eq:uv-u'v'} implies that $u'-u$ and $v'-v$ are both at most $\varepsilon$, so it is also true that $v-u\leq \varepsilon$ and $v'-u'\leq \varepsilon$. Hence, $[u,v]$ and $[u',v']$ are each contained in some interval of the form $I^+$, as defined in the previous step. As a consequence, $D^n(\mathbf u,\mathbf v)$ and $D^n(\mathbf u',\mathbf v')$ are both at most $\Delta_{n,R}(\varepsilon)$, and \eqref{eq:endpoint-comparison} follows. The cases where $\wt u'\geq \wt v$, $u\geq v'$ or $\wt u\geq\wt v'$ can be handled analogously. 

Thus, we assume from now on that {
\begin{equation*} \max\{u,u'\}< \min\{v,v'\}\quad\text{and} \quad\max\{\wt u,\wt u'\}< \min\{\wt v,\wt v'\}.\end{equation*}}
We first compare $D^n(\mathbf u,\mathbf v)$ to $D^n(\mathbf u',\mathbf v)$ and claim that 
\begin{equation}\label{eq:partial-goal}
    \left|D^n(\mathbf u,\mathbf v) - D^n(\mathbf u',\mathbf v) \right|\leq \Delta_{n,R}(\varepsilon).
\end{equation}
Let $P$ be an LDP geodesic whose first edge is
$ \eta^n(u)=\wt\eta^n(\wt u)$ and whose last edge is $ \eta^n(v)=\wt\eta^n(\wt v)$. We assume that 
$\wt u\leq \wt u'$ 
and consider two different cases depending on whether $ u\leq  u'$ or $u>u'$. (As the reader will see from the proof below, the case where $\wt u> \wt u'$ can then be treated in exactly the same way.)

\begin{figure}[t!]
\begin{center}
\includegraphics[width=.45\textwidth]{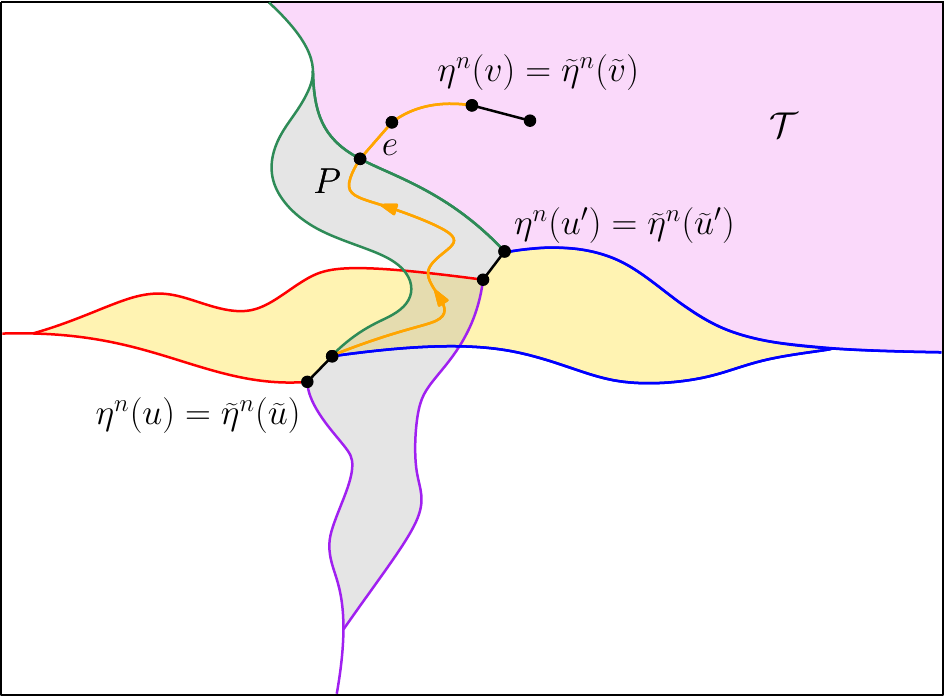}  
\caption{\label{fig-Step2.1}  
The green, blue, purple and red paths from the vertices of $\eta^n(u)$ and $\eta^n(u')$,  as defined in Section~\ref{sect-discr-flow}, are shown. The region corresponding to $\mathcal T$ is shown in violet. The regions corresponding to $\eta^n([u,u'])$ and $\wt{\eta}^n([\wt u,\wt u'])$ are highlighted in gold and gray, respectively. The geodesic path $P$ (orange) is contained in the union of $\mathcal T$ and one of the sets $\eta^n([u,u'])$ and $\wt\eta^n([\wt u,\wt u'])$. We denote by $e$ the first edge of $P$ which lies within $\mathcal T$. There exists a directed path from $\eta^n(u')$ to $e$ and, thus, a directed path from $\eta^n(u')$ to $\eta^n(v)$ of length at least the number of edges in $P\cap \mathcal T$.}

\end{center}
\end{figure}

\medskip

\noindent\textit{Case 1:} $u\leq u'$\textit{.} See Figure~\ref{fig-Step2.1}. In this case, since $P$ must be contained in $\eta^n([u,\infty))\cap\wt{\eta}^n([\wt u,\infty))$, then, in particular, it must be contained in the union of $\eta^n([u,u'])$, $\wt{\eta}^n([\wt u,\wt u'])$, and the set $\mathcal T:=\eta^n([u'+1/n,\infty))\cap\wt\eta^n([\wt u'+1/n,\infty))$.

Thanks to Lemma~\ref{lem:directed-path-KMSW}, the geodesic $P$ can be split into two sections, one lying completely within $\eta^n([u,u'])\cup\wt{\eta}^n([\wt u,\wt u'])$, and another lying completely within $\mathcal T$; see Figure~\ref{fig-Step2.1}. Both sections are nonempty: the first one contains $\eta^n(u)=\wt\eta^n(\wt u)$, and the second one contains $\eta^n(v)=\wt\eta^n(\wt v)$ (recall that $v> u',\wt v>\wt u'$, so $v\geq u'+1/n$ and $\wt v\geq \wt u'+1/n$). Moreover, Lemma~\ref{lem:directed-path-KMSW} also implies that the first section must be completely contained in $\eta^n([u,u'])$ or completely contained in $\wt{\eta}^n([\wt u,\wt u'])$.

By \eqref{eq:uv-u'v'}, 
\[u'-u\leq \varepsilon\qquad\text{and}\qquad\wt u'-\wt u\leq \varepsilon,\] so $[u,u']$ and $[\wt u,\wt u']$ are each contained in some interval of the form $I^+$, as defined {above~\eqref{eq:defn-Delta}}. Thus, the first section of $P$ consists of at most $n^\alpha\Delta_{n,R}(\varepsilon)+1$ edges. Let $e$ be the first edge of $P$ that belongs to $\mathcal T$. Recalling the definition of $\mathcal T$ and using Lemma~\ref{lem:reachable-edges}, this edge can be reached from $\eta^n(u')=\wt{\eta}^n(\wt u')$ by a directed path. Thus, the section of $P$ that lies within $\mathcal T$ can be augmented to a directed path from $\eta^n(u')=\wt{\eta}^n(\wt u')$ to $\eta^n(v)=\wt\eta^n(\wt v)$. It follows that 
\[
D^n(\mathbf u',\mathbf v)\geq D^n(\mathbf u,\mathbf v)-\Delta_{n,R}(\varepsilon).
\]

On the other hand, thanks to Lemma~\ref{lem:reachable-edges}, there is a directed path from $\eta^n(u)=\wt{\eta}^n(\wt u)$ to $\eta^n(v)=\wt \eta^n(\wt v)$ that goes through $\eta^n(u')=\wt{\eta}^n(\wt u')$, which implies that \[D^n(\mathbf u',\mathbf v)\leq D^n(\mathbf u,\mathbf v)\,.\] This completes the proof of \eqref{eq:partial-goal} in this case.

\medskip

\noindent\textit{Case 2:} $u> u'$\textit{.} See Figure~\ref{fig-Step2.2}. In this case, since $P$ must be contained in $\eta^n([u,\infty))\cap\wt{\eta}^n([\wt u,\infty))$, the path $P$ is included in the union of $\wt\eta^n([\wt u,\wt u'])$ with the set $\mathcal T:=\eta^n([u+1/n,\infty))\cap\wt\eta^n([\wt u'+1/n,\infty))$. Again, both portions of $P$ are non-empty, and the first one consists of at most $n^\alpha\Delta_{n,R}(\varepsilon)+1$ edges. Let $e$ denote the first edge of $P$ that belongs to $\mathcal T$. Then, thanks to Lemma~\ref{lem:reachable-edges}, there exists a directed path from $\eta^n(u')=\wt{\eta}^n(\wt u')$ to $e$. Indeed, the primal and reflected times of $e$ are strictly larger than $u'$ and $\wt u'$, respectively. As in the first case, these observations imply that
\begin{equation*}
    D^n(\mathbf u',\mathbf v)\geq D^n(\mathbf u,\mathbf v)-\Delta_{n,R}(\varepsilon).
\end{equation*}

Consider now an LDP geodesic $P'$ from $\eta^n(u')=\wt{\eta}^n(\wt u')$ to $ \eta^n(v)=\wt\eta^n(\wt v)$. An argument symmetric to the one above shows that 
\begin{equation}\label{eq:wefbweibfuoewbfoew}
    D^n(\mathbf u,\mathbf v)\geq D^n(\mathbf u',\mathbf v)-\Delta_{n,R}(\varepsilon).
\end{equation}
This completes the proof of \eqref{eq:partial-goal} in this second case.

\begin{figure}[t]
\begin{center}
\includegraphics[width=.45\textwidth]{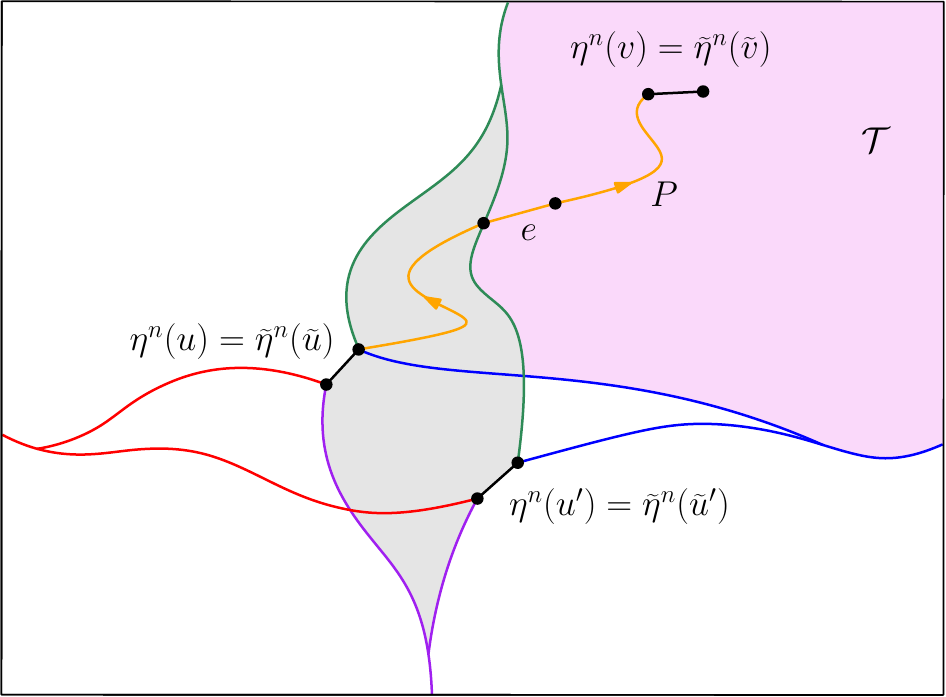}  
\caption{\label{fig-Step2.2}  
As in Figure~\ref{fig-Step2.1}, the green, blue, purple and red paths from the vertices of $\eta^n(u)$ and $\eta^n(u')$, as defined in Section~\ref{sect-discr-flow}, are shown. The region corresponding to $\mathcal T$ is shown in violet. The region $\wt\eta^n([\wt u,\wt u'])$ is highlighted in gray. The geodesic path $P$ (orange) is contained in the union of $\wt\eta^n([\wt u,\wt u'])$ and $\mathcal T$. We denote by $e$ the first edge of $P$ which lies within $\mathcal T$. Since the primal and reflected times of $e$ are larger than those of $\eta^n(u')$, there exists a directed path from $\eta^n(u')$ to $\eta^n(v)$ of length at least the number of edges in $P\cap \mathcal T$.} 
\end{center}
\end{figure}

\medskip

An identical argument, but with both time coordinates reversed, shows that
\begin{equation}\label{eq:partial-goal*}
    \left|D^n(\mathbf u',\mathbf v) - D^n(\mathbf u',\mathbf v') \right|\leq \Delta_{n,R}(\varepsilon).
\end{equation} Using \eqref{eq:partial-goal}, \eqref{eq:partial-goal*} and the triangle-inequality, 
\[
\begin{aligned}|D^n(\mathbf{u}, \mathbf{v}) - D^n(\mathbf{u'},\mathbf{v'})|&\leq |D^n(\mathbf{u},\mathbf{v}) - D^n(\mathbf{u'},\mathbf{v})| + |D^n(\mathbf{u'},\mathbf{v}) - D^n(\mathbf{u'},\mathbf{v'})|\\&\leq 2 \Delta_{n,R}(\varepsilon). 
\end{aligned}
\] 
This proves \eqref{eq:endpoint-comparison}.

\medskip

Lastly, by \eqref{eq:endpoint-comparison} and
\eqref{eq:small-cell-goes-to-zero}, for every $\zeta>0$,
\[
\lim_{\varepsilon\to0}\limsup_{n\to\infty}\mathbb P\left[\omega_{n,R}(\varepsilon)>\zeta\right]=0,
\] as promised.
\end{proof}

\subsection{Proofs of tightness and continuity}

The tightness in Proposition~\ref{prop:tight-for-fixed-R} and Lemma~\ref{lem:equicontinuity_estimate}, together with Propositions~\ref{prop:concentration_around_median} and~\ref{prop:Wn-convergence}, will be the key ingredients required to complete the proof of \eqref{eq:tightness-statement} and \eqref{eq:subsequential-lim-all-R} in Theorem~\ref{thm:main-res}. 

\begin{proof}[Proof of \eqref{eq:tightness-statement} and \eqref{eq:subsequential-lim-all-R} in Theorem~\ref{thm:main-res}]

Most of the argument is dedicated to the proof of the claim in \eqref{eq:subsequential-lim-all-R}. Then, at the very end, we will use it to prove the claim in \eqref{eq:tightness-statement}.

\medskip

\noindent{\textbf{\emph{Step 1: Extracting convergent subsequences.}}}
In Proposition~\ref{prop:tight-for-fixed-R}, we proved that the sequence 
\begin{equation*}
            \Gamma_n^R := \op{Graph} \left( \mathcal W^n\cap[-R,R]^4,D^n \right)
\end{equation*}
is tight in the space of nonempty compact subsets of $\mathbb R^4\times\mathbb R$, equipped with the Hausdorff topology. Therefore, by Prokhorov's theorem, there exists a random nonempty compact set $\Gamma^R\subset\mathbb R^4\times\mathbb R$ and a subsequence, still denoted by $n$, such that
\begin{equation*}
    \Gamma_n^R\to\Gamma^R
\end{equation*}
in law with respect to the Hausdorff topology.

We now pass to a further subsequence in order to include both the convergence of the domains in Proposition~\ref{prop:Wn-convergence} and the stochastic equicontinuity estimate \eqref{eq:stochastic-equicontinuity}. For $q\in\mathbb N$, let
\[
J_n(q)
:=
\min\left\{
j\in\mathbb N:
\omega_{n,R}(2^{-j})\leq 2^{-q}
\right\}.
\]
Since $\varepsilon\mapsto\omega_{n,R}(\varepsilon)$ is nondecreasing, \eqref{eq:stochastic-equicontinuity} implies that, for each fixed $q\in\mathbb N$, the sequence $\{J_n(q)\}_{n\in\mathbb N}$ is tight. Moreover, Proposition~\ref{prop:Wn-convergence} implies that
\[
\left\{
\mathcal W^n\cap[-R,R]^4
\right\}_{n\in\mathbb N}
\]
is tight for the Hausdorff topology. Hence the joint sequence
\[
\left(
\Gamma_n^R,\,
\mathcal W^n\cap[-R,R]^4,\,
(J_n(q))_{q\in\mathbb N}
\right)
\]
is tight. After passing to a further subsequence, its joint law converges. The first two marginal limits are respectively
\[
\Gamma^R
\qquad\text{and}\qquad
\mathcal W\cap[-R,R]^4.
\]
Applying the Skorokhod representation theorem to this joint convergence, we may therefore assume that all these random variables are defined on a common probability space and that, almost surely,
\begin{equation}\label{eq:sub-lim-as}
\Gamma_n^R\to\Gamma^R,
\qquad \mathcal W^n\cap[-R,R]^4\to\mathcal W\cap[-R,R]^4
\end{equation}
with respect to the Hausdorff topology, while, for every
$q\in\mathbb N$,
\[
J_n(q)\to J(q)
\]
for some finite integer-valued random variable $J(q)$.
Since integer-valued convergence implies eventual equality, almost surely, for every $q\in\mathbb N$ and all sufficiently large $n$,
\[
\omega_{n,R}(2^{-J(q)})\leq 2^{-q}.
\]
By monotonicity of $\omega_{n,R}$, it follows that, almost surely,
\begin{equation}\label{eq:stochastic-equicontinuity-as}
    \lim_{j\to\infty}\limsup_{n\to\infty}\omega_{n,R}(2^{-j})=0.
\end{equation}

\medskip

\noindent{\textbf{\emph{Step 2: The limit $\Gamma^R$ is the graph of a function $D_R$.}}}
We claim that a.s.\ every vertical fiber of $\Gamma^R$ contains exactly one point. In this and the next steps, we work on a set of probability one where the joint a.s.\ convergence of Step 1 holds. 

Suppose that $(\mathbf x,r),(\mathbf x,s)\in\Gamma^R\subset\mathbb R^4\times\mathbb R$. 
By the  Hausdorff convergence on the left-hand side of~\eqref{eq:sub-lim-as}, there exist two (random) sequences
\[ 
(\mathbf x_n,r_n),(\mathbf y_n,s_n)\in\Gamma_n^R, 
\]
with $r_n=D^n(\mathbf x_n)$ and $s_n=D^n(\mathbf y_n)$, such that 
\[ 
(\mathbf x_n,r_n)\rightarrow(\mathbf x,r), \qquad (\mathbf y_n,s_n)\rightarrow(\mathbf x,s), 
\]
with respect to the $L^\infty$ norm. In particular, $\|\mathbf x_n-\mathbf y_n\|_\infty\rightarrow 0$. The equicontinuity estimate \eqref{eq:stochastic-equicontinuity-as}, therefore, gives
$ |r_n-s_n|\rightarrow0, $ so $r=s$. This proves that every vertical fiber of $\Gamma^R$ contains at most one point.

By the Hausdorff convergence of $\mathcal W^n\cap[-R,R]^4$ to $\mathcal W\cap[-R,R]^4$ in \eqref{eq:sub-lim-as}, the projection of $\Gamma^R$ onto its first four coordinates is exactly $\mathcal W\cap[-R,R]^4.$ Hence, every vertical fiber of $\Gamma^R$ contains exactly one point, and so there exists a function 
\[ 
D_R: \mathcal W\cap[-R,R]^4 \rightarrow[0,\infty) 
\]
such that 
\begin{equation}\label{eq:GammaRisgraph}
    \Gamma^R = \op{Graph} \left( \mathcal W\cap[-R,R]^4,D_R \right).
\end{equation}

\medskip

\noindent{\textbf{\emph{Step 3: The function $D_R$ is continuous.}}} We now prove that the function $D_R$ is continuous.
Let $\mathbf x_j\to\mathbf x$ in $\mathcal W\cap[-R,R]^4$. Thanks to the Hausdorff convergence of $\mathcal W^n\cap[-R,R]^4$ to $\mathcal W\cap[-R,R]^4$ in \eqref{eq:sub-lim-as}, we can  choose (random) 
 \[ 
 \mathbf x_j^n,\mathbf x^n\in\mathcal W^n\cap[-R,R]^4 
 \] 
 which converge to $\mathbf x_j$ and $\mathbf x$, respectively.
Then, the equicontinuity estimate in~\eqref{eq:stochastic-equicontinuity-as} implies that
\[
\lim_{j\to\infty}\limsup_{n\to\infty}\left|D^n(\mathbf x_j^n)-D^n(\mathbf x^n)\right|=0.
\]
On the other hand, the Hausdorff convergence $\Gamma_n^R\to\Gamma^R\stackrel{\eqref{eq:GammaRisgraph}}{=}\operatorname{Graph}(\mathcal W\cap[-R,R]^4,D_R)$ in \eqref{eq:sub-lim-as} implies, for each fixed $j$, that
\[
D^n(\mathbf x_j^n)\to D_R(\mathbf x_j)
\qquad\text{and}\qquad 
D^n(\mathbf x^n)\to D_R(\mathbf x).
\]
Passing to the limit therefore yields $D_R(\mathbf x_j)\to D_R(\mathbf x)$, so $D_R$ is continuous.

\medskip

\noindent{\textbf{\emph{Step 4: Construction and continuity of $D$.}}} 
For $m,q\in\mathbb N$, let $J_{n,m}(q)$ denote the random variable $J_n(q)$ introduced in Step~1 with $R=m$. By propositions~\ref{prop:tight-for-fixed-R}~and~\ref{prop:Wn-convergence} and the tightness of the variables $J_{n,m}(q)$, the sequence
\begin{equation}\label{eq:coupling-step-6}
    \left\{
    \left(
\Gamma_n^m,\,
\mathcal W^n\cap[-m,m]^4,\,
\bigl(J_{n,m}(q)\bigr)_{q\in\mathbb N}
\right)_{m\in\mathbb N}
\right\}_{n\in\mathbb N}
\end{equation}
is tight in the corresponding countable product of Polish spaces. Starting from any sequence of positive integers tending to infinity, we may therefore pass to a subsequence along which the joint law of this sequence converges. Note that we use Proposition~\ref{prop:Wn-convergence} in its joint form, so that the limiting domain truncations (for different values of $m$) are the truncations of a \emph{single} random set $\mathcal W$.

Applying the Skorokhod representation theorem to this joint convergence, and relabeling the subsequence by $n$, we may assume that all the random variables are defined on a common probability space and that, almost surely, for every $m\in\mathbb N$,
\[
\Gamma_n^m\to\Gamma^m,
\qquad
\mathcal W^n\cap[-m,m]^4
\to
\mathcal W\cap[-m,m]^4
\]
with respect to the Hausdorff distance. Moreover, for every $m,q\in\mathbb N$,
\[
J_{n,m}(q)\to J_m(q)
\]
almost surely, where $J_m(q)$ is a finite integer-valued random variable. Exactly as in Step~1, it follows that, almost surely, for every $m\in\mathbb N$,
\[
\lim_{j\to\infty}
\limsup_{n\to\infty}
\omega_{n,m}(2^{-j})
=
0.
\]

Steps~2-3 now show that
\[
\Gamma^m
=
\operatorname{Graph}\left(
\mathcal W\cap[-m,m]^4,D_m
\right),
\]
where $D_m:\mathcal W\cap[-m,m]^4\to [0,\infty)$ is continuous.
If $m<\ell$, then $\Gamma_n^m\subset\Gamma_n^\ell$ for every $n$. Passing to the Hausdorff limits gives
\[
\Gamma^m\subset\Gamma^\ell.
\]
Since both limiting sets are graphs, it follows that
\[
D_m(\mathbf x)=D_\ell(\mathbf x)
\qquad
\text{for every }
\mathbf x\in\mathcal W\cap[-m,m]^4.
\]
The functions $D_m$ therefore define a function
\[
D:\mathcal W\to[0,\infty)
\]
by setting $D(\mathbf x):=D_m(\mathbf x)$ for any $m\in\mathbb N$ such that $\|\mathbf x\|_\infty<m$; and this definition does not depend on the choice of $m$. Moreover, $D$ is continuous. Indeed, for every $\mathbf x\in\mathcal W$, one can choose $m>\|\mathbf x\|_\infty$, in which case $D$ agrees with the continuous function $D_m$ in a neighborhood of $\mathbf x$ in $\mathcal W$.

\medskip

\noindent{\textbf{\emph{Step 5: The convergence holds for every $R$.}}} We next prove that, for every $R\in\mathbb{R}_{>0}$, 
\begin{equation}\label{eq:graph-convergence-all-R}
\Gamma_n^R:=\operatorname{Graph}\left(
\mathcal W^n\cap[-R,R]^4,D^n
\right)
\to
\operatorname{Graph}\left(
\mathcal W\cap[-R,R]^4,D
\right)
\end{equation}
in law with respect to the Hausdorff distance on
$\mathbb R^4\times\mathbb R$. (Recall that here $n$ denotes the subsequence that we extracted at the beginning of~Step 4).

Fix $R>0$ and consider an arbitrary subsequence of the subsequence chosen above. By Proposition~\ref{prop:tight-for-fixed-R}, after passing to a further subsequence, we may assume that
\[
\Gamma_n^R\to\Gamma^R
\]
in law for the Hausdorff topology, for some random nonempty compact set $\Gamma^R\subset\mathbb R^4\times\mathbb R$.

Choose $m\in\mathbb N$ with $m>R$, and let $J_{n,R}(q)$ denote the random variable introduced in Step~1 for the present value of $R$. The joint sequence
\[
\left\{
\left(
\Gamma_n^R,\,
\Gamma_n^m,\,
\mathcal W^n\cap[-R,R]^4,\,
\mathcal W^n\cap[-m,m]^4,\,
\bigl(J_{n,R}(q)\bigr)_{q\in\mathbb N}
\right)
\right\}_{n\in\mathbb N}
\]
is tight. Passing to a further subsequence, we may assume that its joint law converges.
By the convergence obtained in Step 4,
\[
\left(
\Gamma_n^m,\,
\mathcal W^n\cap[-m,m]^4
\right)
\to
\left(
\operatorname{Graph}\left(
\mathcal W\cap[-m,m]^4,D
\right),\,
\mathcal W\cap[-m,m]^4
\right)
\]
in law. Moreover, by Proposition~\ref{prop:Wn-convergence}, we have the convergence in law
\[
\left(
\mathcal W^n\cap[-R,R]^4,\,
\mathcal W^n\cap[-m,m]^4
\right)
\to
\left(
\mathcal W\cap[-R,R]^4,\,
\mathcal W\cap[-m,m]^4
\right).
\]

Applying the Skorokhod representation theorem to the joint convergence, we may assume that all of these convergences hold almost surely on a common probability space. Furthermore, exactly as in Step~1,
\[
\lim_{j\to\infty}
\limsup_{n\to\infty}
\omega_{n,R}(2^{-j})
=
0
\qquad\text{a.s.}
\]
The argument of Step~4 now shows that $\Gamma^R$ is almost surely the graph of a continuous function on
\[
\mathcal W\cap[-R,R]^4.
\]
On the other hand, $\Gamma_n^R\subset\Gamma_n^m$
for every $n$, so passing to the Hausdorff limits gives
\[
\Gamma^R
\subset
\operatorname{Graph}\left(
\mathcal W\cap[-m,m]^4,D
\right).
\]
Since the projection of $\Gamma^R$ onto its first four coordinates is $\mathcal W\cap[-R,R]^4$,
and the set on the right-hand side is the graph of a function, it follows that
\[
\Gamma^R
=
\operatorname{Graph}\left(
\mathcal W\cap[-R,R]^4,D
\right).
\]
This proves~\eqref{eq:graph-convergence-all-R}, and hence the claim in~\eqref{eq:subsequential-lim-all-R}, for every $R>0$.

\medskip

\noindent{\textbf{\emph{Step 6: The convergence holds for the local graph topology.}}}
Finally, returning to the Skorokhod coupling constructed in Step 4, we deduce the convergence in the local graph topology. Recall that almost surely, for every $m\in\mathbb N$,
\[
\operatorname{Graph}\left(
\mathcal W^n\cap[-m,m]^4,D^n
\right)
\to
\operatorname{Graph}\left(
\mathcal W\cap[-m,m]^4,D
\right)
\]
with respect to the Hausdorff distance.
By Lemma~\ref{lem:regular-radii} (see in particular the claim in~\eqref{eq:ass-needed-sect4}), applied with $E=\mathbb R^4\times\mathbb R$, $\mathfrak{r}(\mathbf x,s)=\|\mathbf x\|_\infty$, $\Gamma_n=\operatorname{Graph}(\mathcal W^n,D^n)$, $\Gamma=\operatorname{Graph}(\mathcal W,D)$, and $R_m=m$, the same Hausdorff convergence holds almost surely for all but countably many $R>0$.

Hence, by the dominated convergence theorem and the definition of $d_{\mathrm{LG}}$ in \eqref{eq:local-graph-distance},
\begin{equation*}
d_{\mathrm{LG}}\left((\mathcal W^n,D^n),(\mathcal W,D)\right)\to 0
\end{equation*}
almost surely. Therefore, along the chosen subsequence, $(\mathcal W^n,D^n) \to (\mathcal W,D)$ in law with respect to the local graph topology. This completes the proof.
\end{proof}

\section{Properties and measurability of the subsequential limit}\label{sect:prop-sub-lim}

In this section, we prove the four key properties of the subsequential limit $(\mcl W, D)$ stated in Theorem~\ref{thm:main-res}.

\medskip
{We first specify the coupling used throughout this section. By the tightness part of Theorem~\ref{thm:main-res}, established in Section~\ref{sec:tightness}, we may pass to a subsequence along which $(\mathcal W^n,D^n)$ converges in law in the local graph topology to $(\mathcal W,D)$, where $D:\mathcal W\to[0,\infty)$ is continuous. We will pass to a further subsequence to obtain a coupling that also includes the encoding walks, the domain truncations, and the small-cell quantities defined in \eqref{eq:defn-Delta}.}

{
For every $m\in\mathbb Z_{>0}$, \eqref{eq:small-cell-goes-to-zero} from Lemma~\ref{lem:equicontinuity_estimate} gives
\begin{equation}\label{eq:efjbiwebfvojew}
\lim_{\varepsilon\to0}\limsup_{n\to\infty}\mathbb P\left[\Delta_{n,m}(\varepsilon)>C_0\varepsilon^\alpha\log\varepsilon^{-1}\right]=0.
\end{equation}
When $\varepsilon=2^{-j}$, we take the partition of $[-m,m]$ used to define $\Delta_{n,m}(\varepsilon)$ to be the standard dyadic partition into intervals of length $2^{-j}$. Each enlarged interval of the form $I^+$ at scale $2^{-(j+1)}$ is then contained in an enlarged interval of the same form at scale $2^{-j}$. By inclusion of the corresponding KMSW submaps and monotonicity of their LDP-diameters, we have that \begin{equation}\label{eq:monotonicity_Delta}
\Delta_{n,m}(2^{-(j+1)})\leq\Delta_{n,m}(2^{-j}).\end{equation}
Moreover, for each fixed $m,j\in\mathbb Z_{>0}$, the sequence $\{\Delta_{n,m}(2^{-j})\}_{n\geq1}$ is tight by \eqref{eq:small-cell-goes-to-zero} in Lemma~\ref{lem:equicontinuity_estimate}.}

{We consider $(\mathcal W^n,D^n)$ jointly with all the variables appearing in Theorem~\ref{thm-peano-conv-bip-joint}, including the rescaled, linearly interpolated primal and reflected KMSW bijection walks
\[\mathcal Z^n=(\mathcal L^n,\mathcal R^n)\qquad\text{and}\qquad\wt{\mathcal Z}^n=(\wt{\mathcal L}^n,\wt{\mathcal R}^n),\]
as well as the domain truncations $\mathcal U^n\cap[-m,m]^2$ and $\mathcal W^n\cap[-m,m]^4$, and the quantities $\Delta_{n,m}(2^{-j})$, for every $m,j\in\mathbb Z_{>0}$. By joint tightness and the fact that the local graph space is Polish (see Proposition~\ref{prop:top-is-polish}), we may pass to a further subsequence and apply the Skorokhod representation theorem to this joint collection. Relabeling the resulting subsequence by $n$, we obtain a coupling on which all these variables converge almost surely in their respective topologies.}

{By Proposition~\ref{prop:Wn-convergence}, the limiting walks and domain truncations have the joint law specified in that proposition. This gives their joint law for the entire countable family of integer radii, since the proposition gives joint convergence for every finite collection of radii. Local graph convergence implies that the domain of the limiting function $D$ is this same random set $\mathcal W$.}

{On this coupling, we have 
\begin{equation}\label{eq:H-conv-graphs}
\left(\op{Graph}\left(\mathcal W^n\cap[-m,m]^4,D^n\right)\right)_{m\in\mathbb Z_{>0}}\xlongrightarrow[n\to\infty]{a.s.}\left(\op{Graph}\left(\mathcal W\cap[-m,m]^4,D\right)\right)_{m\in\mathbb Z_{>0}},
\end{equation}
in the product of the Hausdorff topologies. Indeed, fix $m\in\mathbb Z_{>0}$ and choose a larger radius at which local graph convergence gives Hausdorff convergence of the truncated graphs. This convergence implies that, whenever $\mathbf x_n\in\mathcal W^n\cap[-m,m]^4$ converges to $\mathbf x$, the values $D^n(\mathbf x_n)$ converge to $D(\mathbf x)$. Together with Hausdorff convergence of $\mathcal W^n\cap[-m,m]^4$ to $\mathcal W\cap[-m,m]^4$, this yields convergence of the truncated graphs at radius $m$, as claimed.}

{Write $\delta_{m,j}$ for the almost-sure limit of $\Delta_{n,m}(2^{-j})$. In the limit, the monotonicity in \eqref{eq:monotonicity_Delta} tells us that the function which sends $j$ to $\delta_{m,j}$ is nonincreasing and nonnegative. Moreover, for every $\zeta>0$, \eqref{eq:efjbiwebfvojew} implies
\[\mathbb P[\delta_{m,j}>\zeta]\leq\liminf_{n\to\infty}\mathbb P[\Delta_{n,m}(2^{-j})>\zeta]\xrightarrow[j\to\infty]{}0.\]
Thus, $\delta_{m,j}\to0$ in probability as $j\to\infty$, and monotonicity implies that this convergence also holds almost surely. Hence, almost surely, simultaneously for every $m\in\mathbb Z_{>0}$,
\begin{equation}\label{eq:Delta-as-conv}
\lim_{j\to\infty}\limsup_{n\to\infty}\Delta_{n,m}(2^{-j})=0.
\end{equation}}

{On the same coupling,
\begin{equation}\label{eq:conv-walks-coupl}
\mathcal Z^n\to\cntZ=(\cntL,\cntR)\qquad\text{and}\qquad\wt{\mathcal Z}^n\to\wt{\cntZ}=(\wt{\cntL},\wt{\cntR})
\end{equation}
almost surely, locally uniformly on $\mathbb R$, where $(\cntZ,\wt{\cntZ})$ has the joint law specified in Theorem~\ref{thm-peano-conv-bip-joint}. In this coupling, the quantum cone and SLE curves used to define the sets $\mathcal U$ and $\mathcal W$ are those encoded by the limiting Brownian motion $\cntZ$ in \eqref{eq:conv-walks-coupl}.}

\medskip

Throughout this section, we work with the coupling described above, and $n$ ranges along the corresponding subsequence.

\subsection{Reverse triangle-inequality}\label{sect:rev-triangle-inequality}

\medskip

\noindent

We prove here that, almost surely, $D$ satisfies the reverse triangle-inequality in Item~\ref{item:reverse-triangle-ineq} of Theorem~\ref{thm:main-res}. 

\medskip

We start by recording two consequences of \eqref{eq:H-conv-graphs} and \eqref{eq:Delta-as-conv} that will be used later for the proof of the reverse triangle-inequality.

\begin{lem}\label{eq:conv-impl-conv}
If $(\mathbf a_n,\mathbf b_n)\in\mathcal W^n$ converges to $(\mathbf a,\mathbf b)\in\mathcal W$,
then
\[
D^n(\mathbf a_n,\mathbf b_n)
\to
D(\mathbf a,\mathbf b).
\]
\end{lem}

\begin{proof}
Choose $m>0$ large enough that
$(\mathbf a_n,\mathbf b_n)\in(-m,m)^4$  for all sufficiently large $n$. By Hausdorff convergence of the graphs in \eqref{eq:H-conv-graphs}, every subsequential limit of $\bigl((\mathbf a_n,\mathbf b_n), D^n(\mathbf a_n,\mathbf b_n)\bigr)$
belongs to $\operatorname{Graph}\left(\mathcal W\cap[-m,m]^4,D\right)$. Since the first coordinates converge to $(\mathbf a,\mathbf b)$, any such subsequential limit must be
$
\bigl((\mathbf a,\mathbf b),D(\mathbf a,\mathbf b)\bigr).
$
Hence every subsequential limit of $D^n(\mathbf a_n,\mathbf b_n)$ equals $D(\mathbf a,\mathbf b)$, which proves the claim.
\end{proof}

\begin{lem}\label{lem:tied-coordinate-zero-distance}
    Suppose that $\mathbf a=(a,\wt a)\preceq\mathbf b=(b,\wt b)$ and that either $a=b$ or $\wt a=\wt b$. Then
    \begin{equation}
    D(\mathbf a,\mathbf b)=0.
    \label{eq:tied-coordinate-zero-distance}
    \end{equation}
\end{lem}

\begin{proof} 
We work on the probability-one event on which \eqref{eq:H-conv-graphs} and \eqref{eq:Delta-as-conv} hold simultaneously for every $m\in\mathbb Z_{>0}$. Choose $m\in\mathbb Z_{>0}$ sufficiently large that $(\mathbf a,\mathbf b)\in(-m,m)^4$. By \eqref{eq:H-conv-graphs}, there exists 
\[ 
(\mathbf a_n,\mathbf b_n) = \bigl((a_n,\wt a_n),(b_n,\wt b_n)\bigr) \in \mathcal W^n\cap[-m,m]^4 
\] 
such that $\bigl((\mathbf a_n,\mathbf b_n), D^n(\mathbf a_n,\mathbf b_n)\bigr) \to \bigl((\mathbf a,\mathbf b),D(\mathbf a,\mathbf b)\bigr)$. In particular, 
\begin{equation}\label{eq:approx-tied-points} 
(\mathbf a_n,\mathbf b_n)\to(\mathbf a,\mathbf b) \qquad\text{and}\qquad D^n(\mathbf a_n,\mathbf b_n)\to D(\mathbf a,\mathbf b). 
\end{equation} 
Suppose first that $a=b$. Fix $j\in\mathbb Z_{>0}$. By \eqref{eq:approx-tied-points}, for all sufficiently large $n$, the interval $[a_n,b_n]$ has length at most $2^{-j}$. Hence the interval $[a_n,b_n]$ is contained in one of the enlarged
intervals $I^+$ appearing in the definition of
$\Delta_{n,m}(2^{-j})$ in \eqref{eq:defn-Delta}.
Let $P_n$ be an LDP geodesic from the edge corresponding to
$\mathbf a_n$ to the edge corresponding to $\mathbf b_n$.
Its first and last edges have primal KMSW times $a_n$ and $b_n$,
respectively. By Lemma~\ref{lem:directed-path-KMSW}, the KMSW times
of the edges of a directed path are increasing. Consequently, every
edge of $P_n$ has primal KMSW time in $[a_n,b_n]$, and hence $P_n$
is entirely contained in the KMSW submap corresponding to $I^+$.
By the definition of $\Delta_{n,m}(2^{-j})$, it follows that
\[
D^n(\mathbf a_n,\mathbf b_n)
\le \Delta_{n,m}(2^{-j}).
\]
Letting $n\to\infty$ and using \eqref{eq:approx-tied-points} gives 
\[ 
D(\mathbf a,\mathbf b) \le \limsup_{n\to\infty}\Delta_{n,m}(2^{-j}). 
\] 
Since this holds for every $j$, \eqref{eq:Delta-as-conv} yields $D(\mathbf a,\mathbf b)=0$. 
If instead $\wt a=\wt b$, the same argument applies using the reflected KMSW times $\wt a_n,\wt b_n$ and the reflected-map term in the definition of $\Delta_{n,m}$. This again gives $D(\mathbf a,\mathbf b)=0$. 
\end{proof}

We can now prove the reverse triangular inequality in Item~\eqref{item:reverse-triangle-ineq} of Theorem~\ref{thm:main-res}.

\begin{proof}[Proof of Item~\eqref{item:reverse-triangle-ineq} in Theorem~\ref{thm:main-res}]
Fix $\mathbf u,\mathbf v,\mathbf w\in\mathcal U$ with $\mathbf u=(u,\wt u)\preceq\mathbf v=(v,\wt v)\preceq\mathbf w=(w,\wt w).$
We divide the proof into two cases.

\medskip

\noindent\emph{\underline{Case 1:} no pair of consecutive coordinates coincide.} 
We first note that \eqref{eq:H-conv-graphs} implies that, for every $m\in\mathbb Z_{>0}$,
\begin{equation}\label{eq:conv-Un}
    \mathcal U^n\cap[-m,m]^2
\to
\mathcal U\cap[-m,m]^2
\end{equation}
almost surely with respect to the Hausdorff distance. Indeed, the projection of
\[
\operatorname{Graph}\left(
\mathcal W^n\cap[-m,m]^4,D^n
\right)
\]
onto its first two coordinates is precisely $\mathcal U^n\cap[-m,m]^2$ (and the same holds in the limit), and projections are $1$-Lipschitz.

Now choose $m$ large enough that $\mathbf u,\mathbf v,\mathbf w\in(-m,m)^2$. By the Hausdorff convergence in \eqref{eq:conv-Un}, we may choose $\mathbf u_n,\mathbf v_n,\mathbf w_n\in\mathcal U^n$ converging respectively to $\mathbf u,\mathbf v,\mathbf w$. Since $u<v<w$ and $\wt u<\wt v<\wt w$, these strict inequalities persist for all sufficiently large $n$. Hence $\mathbf u_n\prec\mathbf v_n\prec\mathbf w_n$ for all sufficiently large $n$.

Let $P_1^n$ be an LDP geodesic from the edge corresponding to $\mathbf u_n$ to the edge corresponding to $\mathbf v_n$, and let $P_2^n$ be an LDP geodesic from the edge corresponding to $\mathbf v_n$ to the edge corresponding to $\mathbf w_n$. Concatenating $P_1^n$ and $P_2^n$ at their common middle edge $\eta^n(v_n)$ gives a directed path from $\mathbf u_n$ to $\mathbf w_n$.
By Definition~\ref{def-ldp-edges}, the length of a path is the number of its edges other than the first one. Consequently, the length of the concatenated path is exactly the sum of the lengths of $P_1^n$ and $P_2^n$. Recalling the definition of $D^n$ in \eqref{eqn-discrete-dist}, we obtain
\begin{equation}
D^n(\mathbf u_n,\mathbf w_n)\geq D^n(\mathbf u_n,\mathbf v_n)+D^n(\mathbf v_n,\mathbf w_n).
\label{eq:discrete-reverse-triangle}
\end{equation}
By Lemma~\ref{eq:conv-impl-conv},
\[D^n(\mathbf u_n,\mathbf v_n)\to D(\mathbf u,\mathbf v),\quad D^n(\mathbf v_n,\mathbf w_n)\to D(\mathbf v,\mathbf w),\quad D^n(\mathbf u_n,\mathbf w_n)\to D(\mathbf u,\mathbf w).\]
Letting $n\to\infty$ in \eqref{eq:discrete-reverse-triangle} gives
$D(\mathbf u,\mathbf w)\geq D(\mathbf u,\mathbf v)+D(\mathbf v,\mathbf w).$

\medskip

\noindent\emph{\underline{Case 2:} some pair of consecutive coordinates coincide.} Call $(\mathbf u,\mathbf v)$ degenerate if
$u=v$ or $\wt u=\wt v,$ and define degeneracy of $(\mathbf v,\mathbf w)$ analogously. 

If both pairs are degenerate, the desired inequality follows immediately from Lemma~\ref{lem:tied-coordinate-zero-distance} and the nonnegativity of $D$.

Suppose now that $(\mathbf u,\mathbf v)$ is degenerate but $(\mathbf v,\mathbf w)$ is not. Then $v<w$ and $\wt v<\wt w$.
Again, thanks to \eqref{eq:H-conv-graphs} , we may choose $(\mathbf u_n,\mathbf v_n)\in\mathcal W^n$ converging to $(\mathbf u,\mathbf v)\in\mathcal W$ and $\mathbf w_n\in\mathcal U^n$ converging to $\mathbf w\in\mathcal U$. The two strict inequalities above imply that, for all sufficiently large $n$, $\mathbf u_n\preceq\mathbf v_n\prec\mathbf w_n.$
The same concatenation argument as in \eqref{eq:discrete-reverse-triangle}, together with Lemma~\ref{eq:conv-impl-conv}, gives
\[\begin{aligned}D(\mathbf u,\mathbf w)&\geq D(\mathbf u,\mathbf v)+D(\mathbf v,\mathbf w)\\&=D(\mathbf v,\mathbf w),\end{aligned}\]
where the equality follows from Lemma~\ref{lem:tied-coordinate-zero-distance} since $(\mathbf u,\mathbf v)$ is degenerate.

Finally, the case where $(\mathbf u,\mathbf v)$ is nondegenerate and $(\mathbf v,\mathbf w)$ is degenerate can be treated in a similar way.
\end{proof}

\subsection{Positive-definiteness}\label{subsec:positive-definite}

We now prove the positive definiteness stated in Item~\ref{item:positive-definite} of Theorem~\ref{thm:main-res}. 

\medskip

\begin{figure}[t]
	\begin{center}
		\includegraphics[width=.45\textwidth]{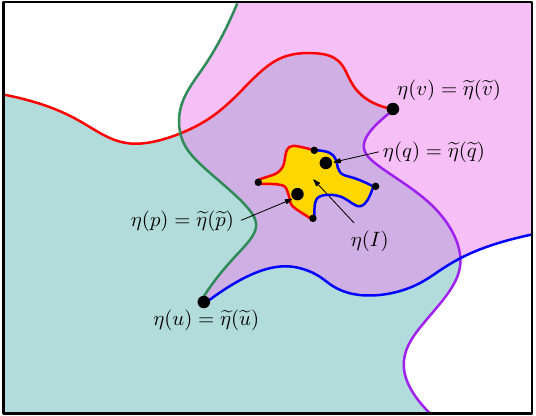}  
		\caption{\label{fig-pos-defn} The two points corresponding to the two pairs of times $\mathbf u,\mathbf v\in\mathcal U$ with $\mathbf u\preceq\mathbf v$ are shown (here $\eta(u)\neq\eta(v)$). The violet region is equal to $\operatorname{Fut}(\mathbf u):=\operatorname{int}\left(\eta((u,\infty))\cap\wt\eta((\wt u,\infty))\right)$, while the cyan region is equal to $\operatorname{Past}(\mathbf v):=\operatorname{int}\left(\eta((-\infty,v))\cap\wt\eta((-\infty,\wt v))\right)$.
		The golden region is the cell $\eta(I)$, where $I$ is chosen so that $I\subseteq(u,v)$. The interval $I$ has also the property that all the times corresponding to the visits of the second SLE $\wt \eta$ to the golden cell $\eta(I)$ must be between $\wt u$ and $\wt v$. In other words, the cell $\eta(I)$ is contained in the intersection of $\operatorname{Fut}(\mathbf u)$ and $\operatorname{Past}(\mathbf v)$.
        Inside the golden cell $\eta(I)$, we can find two points with corresponding pairs of times $\mathbf p$ and $\mathbf q$ such that $D(\mathbf p,\mathbf q)>0$.}
	\end{center}
\end{figure}

The general idea (implemented at the very end of this section, after developing the necessary preliminary lemmas) for the proof of the positive definiteness of Item~\ref{item:positive-definite} in Theorem~\ref{thm:main-res} is as follows. If two pairs of times $\mathbf u,\mathbf v\in\mathcal U$ satisfy $\mathbf u=\mathbf v$, then the reverse triangular inequality immediately implies that $D(\mathbf u,\mathbf v)=0$. To prove the second implication in \eqref{eq:non-deg-impl}, we proceed via contraposition: assuming that $(\mathbf u,\mathbf v)\in\mathcal W$ and $\eta(u)\neq\eta(v)$, Lemma~\ref{lem:ordered-cell} (building on two elementary facts stated in Lemmas~\ref{lem:common-vertex-walks}~and~\ref{lem:incident-edge-limits}) gives a rational interval $I$ of primal times such that every $(t,\wt t)\in\mathcal U$ with $t\in I$ lies strictly between $\mathbf u$ and $\mathbf v$ in both coordinates. That is, $I\subseteq(u,v)$ and  $\wt{\eta}^{-1}(\eta(I))\subseteq(\wt u, \wt v)$; see Figure~\ref{fig-pos-defn}. Lemma~\ref{lem:discrete-interval-localization} ensures that, in the discrete approximations, reflected KMSW times corresponding to primal KMSW times in $I$ remain uniformly bounded. This compactness allows us to pass the lower bound for the discrete LDP-diameter of the KMSW submap associated with $I$ (coming from Proposition~\ref{prop-cell-ldp}) to the limit. Lemma~\ref{lem:positive-length-in-cell} then gives $\mathbf p,\mathbf q\in\mathcal U$, with primal times in $I$, such that $D(\mathbf p,\mathbf q)>0$. The reverse triangle-inequality established in the previous section then yields $D(\mathbf u,\mathbf v)\geq D(\mathbf p,\mathbf q)>0$. The two additional claims in the statement of Item~\ref{item:positive-definite} for $\gamma\in(0,\sqrt{4/3}]$ and $\gamma\in(\sqrt{4/3},\sqrt{2})$ are proved at the end of the section using the two different behaviors illustrated in Figures~\ref{fig-SLEs-intersections-k12}~and~\ref{fig-SLEs-intersections-ksmall}.

\medskip

We will now start to develop the necessary preliminary lemmas. 
To prove Lemma~\ref{lem:ordered-cell} later, we will need the next two elementary facts about the KMSW bijection. 

\begin{lem}[{\cite[Lemma 2.8]{bgw-bipolar-universality-prelim}}]\label{lem:common-vertex-walks}
    If $s\leq t$ are in $n^{-1}\mathbb Z$ and the edges $\eta^n(s)$ and $\eta^n(t)$ have the same initial endpoint, then
    \begin{equation}
    	\mathcal L^n(s)=\mathcal L^n(t)=\min_{r\in[s,t]}\mathcal L^n(r).
    	\label{eq:common-initial-minimum}
    \end{equation}
    If instead they have the same terminal endpoint, then
    \begin{equation}
    	\mathcal R^n(s)=\mathcal R^n(t)=\min_{r\in[s,t]}\mathcal R^n(r).
    	\label{eq:common-terminal-minimum}
    \end{equation}
    For the reflected encoding, the same statements hold with $(\eta^n,\mathcal L^n,\mathcal R^n)$ replaced by $(\wt\eta^n,\wt{\mathcal R}^n,\wt{\mathcal L}^n)$. 
\end{lem}

\begin{proof}
It is enough to apply \cite[Lemma~2.8]{bgw-bipolar-universality-prelim} to a finite KMSW submap
containing the two edges, and then rescale time and space.
\end{proof}

\begin{lem}\label{lem:incident-edge-limits}
	Suppose that $s_n,t_n\in n^{-1}\mathbb Z$ satisfy $s_n\to s$ and $t_n\to t$. If the edges $\eta^n(s_n)$ and $\eta^n(t_n)$ share a vertex for every $n$, then
	\begin{equation}
		\eta(s)=\eta(t).
		\label{eq:incident-edge-limits}
	\end{equation}
\end{lem}

\begin{proof}
	We work on the probability-one event on which the rescaled primal KMSW bijection walks converge locally uniformly to their continuum counterparts; as explained at the beginning of this section.
	
	Suppose first that $\eta^n(s_n)$ and $\eta^n(t_n)$ have the same initial endpoint or the same terminal endpoint. In either case, their primal KMSW times satisfy one of the running-minimum relations
	\eqref{eq:common-initial-minimum}--\eqref{eq:common-terminal-minimum}. Local uniform convergence of the encoding walks preserves this relation in the limit. By the continuum mating-of-trees~\cite[Lemmas~8.8-8.9]{wedges}, the corresponding limiting times $s$ and $t$ therefore satisfy
	\[
	\eta(s)=\eta(t).
	\]
	
	It remains to consider the case in which one of the two edges is incoming to their common vertex and the other is outgoing. Since the two edges can be concatenated to form a directed path, the incoming edge occurs no later than the outgoing edge in primal KMSW time. Let $k_n$ be the primal KMSW time of the last incoming edge at their common vertex. By the definition of the KMSW bijection (Definition~\ref{def-kmsw}), the first outgoing edge at this vertex is $\lambda_{k_n+1}$, and the walk increment from time $k_n$ to time $k_n+1$ is $(1,-1)$. Moreover, the incoming edge shares its terminal endpoint with $\lambda_{k_n}$, while the outgoing edge shares its initial endpoint with $\lambda_{k_n+1}$. Hence the corresponding KMSW times are connected by two running-minimum relations of the form
	\eqref{eq:common-initial-minimum}--\eqref{eq:common-terminal-minimum}, with a single intervening step of the walk.
	
	In particular, $s_n\leq \frac{k_n}{n}<\frac{k_n+1}{n}\leq t_n$. After passing to a subsequence, we may therefore assume that
	\[
	\frac{k_n}{n}\to r
	\qquad\text{and}\qquad
	\frac{k_n+1}{n}\to r
	\]
	for some $r\in[s,t]$. Applying the first part of the proof to the incoming edge and $\lambda_{k_n}$ gives $\eta(s)=\eta(r)$, while applying it to $\lambda_{k_n+1}$ and the outgoing edge gives $\eta(r)=\eta(t)$.
	Thus $\eta(s)=\eta(t)$, which proves \eqref{eq:incident-edge-limits}.
\end{proof}

\medskip

For $\mathbf t=(t,\wt t)\in\mathcal U$, define its common-future and common-past sets by (see also Figure~\ref{fig-pos-defn})
\[
\operatorname{Fut}(\mathbf t):=\operatorname{int}\left(\eta((t,\infty))\cap\wt\eta((\wt t,\infty))\right)
\]
and
\[
\operatorname{Past}(\mathbf t):=\operatorname{int}\left(\eta((-\infty,t))\cap\wt\eta((-\infty,\wt t))\right).
\]
The next lemma identifies a  certain ``regular'' cell (the golden cell in Figure~\ref{fig-pos-defn}) inside $\operatorname{Fut}(\mathbf u)\cap\operatorname{Past}(\mathbf v)$.

\begin{lem}
	\label{lem:ordered-cell}
	Almost surely, the following holds simultaneously for all $\mathbf u=(u,\wt u),\mathbf v=(v,\wt v)\in\mathcal U$ satisfying $\mathbf u\preceq\mathbf v$ and $\eta(u)\neq\eta(v)$. The set $\operatorname{Fut}(\mathbf u)\cap\operatorname{Past}(\mathbf v)$ has a connected component $O_{\mathbf u,\mathbf v}$ with nonempty interior. Moreover, there are rational numbers $a<b$ such that
	\begin{equation}
		u<a<b<v\qquad\text{and}\qquad\eta([a,b])\Subset O_{\mathbf u,\mathbf v},
		\label{eq:cell-in-ordered-pocket}
	\end{equation}
	and
	\begin{equation}
		\mathcal U\cap([a,b]\times\mathbb R)\Subset(u,v)\times(\wt u,\wt v).
		\label{eq:ordered-interval-label-buffer}
	\end{equation}
	Here, $A\Subset B$ means that $\overline A$ is a compact subset of the interior of $B$.
\end{lem}

\begin{proof}
	Set $x:=\eta(u)$ and $y:=\eta(v)$. Since $x\neq y$, we have $u<v$ and $\wt u<\wt v$. We first show that
	\begin{equation}
		\mathcal U\cap\bigl((u,v)\times(\wt u,\wt v)\bigr)\neq\emptyset.
		\label{eq:strict-ordered-label-exists}
	\end{equation}
	Suppose otherwise, and set
	\[
	K:=\mathcal U\cap\bigl([u,v]\times[\wt u,\wt v]\bigr).
	\]
	Every label $\mathbf t=(t,\wt t)\in K$ lies on the boundary of the displayed rectangle. By the definition of $\mathcal U$, it follows that $\eta(t)\in\{x,y\}$. Hence $K$ is the disjoint union of the nonempty compact sets
	\[
	K_x:=\{\mathbf t\in K:\eta(t)=x\}
	\qquad\text{and}\qquad
	K_y:=\{\mathbf t\in K:\eta(t)=y\}.
	\]
	
	By \eqref{eq:H-conv-graphs}, choose $(\mathbf u_n,\mathbf v_n)\in\mathcal W^n$ converging to $(\mathbf u,\mathbf v)$, and let $P_n$ be a directed path between their corresponding edges. Lemma~\ref{lem:directed-path-KMSW}, applied to both KMSW orderings, shows that every KMSW pair of times of an edge of $P_n$ lies coordinatewise between $\mathbf u_n$ and $\mathbf v_n$. In particular, all of these pairs of times are contained in a fixed compact subset of $\BB R^2$. Hence, by the local Hausdorff convergence of $\mcl U^n$ to $\mcl U$ (recall \eqref{eq:H-conv-graphs}), their distance to $K$ tends to zero uniformly as $n\to\infty$.
	
	Since $K_x$ and $K_y$ are disjoint compact sets, we can choose neighborhoods $V_x$ and $V_y$ of $K_x$ and $K_y$, respectively, whose closures are disjoint. For $n$ large enough, each edge of $P_n$ corresponds to a pair of times in $V_x\cup V_y$. Moreover, the first (resp.\ last) edge of $P_n$ corresponds to a pair of times in $V_x$ (resp.\ $V_y$). Consequently, there exist two consecutive edges of $P_n$ whose corresponding pairs of times $\bd s_n$ and $\bd t_n$ belong to $V_x$ and $V_y$, respectively. By possibly passing to a further subsequence, we can assume that $\bd s_n\to\bd s\in K_x$ and $\bd t_n\to\bd t\in K_y$. These edges share a vertex, so Lemma~\ref{lem:incident-edge-limits} gives $x=\eta(s)=\eta(t)=y$, a contradiction. This proves \eqref{eq:strict-ordered-label-exists}.

	Choose $\mathbf t=(t,\wt t)$ in the intersection in \eqref{eq:strict-ordered-label-exists}. For sufficiently small $\varepsilon>0$, the two intervals $[t-\varepsilon,t+\varepsilon]$ and $[\wt t-\varepsilon,\wt t+\varepsilon]$ lie in $(u,v)$ and $(\wt u,\wt v)$, respectively. By the definition of $\mathcal U$ in \eqref{eqn-cont-supp}, the set
	\[
	\eta([t-\varepsilon,t+\varepsilon])\cap
	\wt\eta([\wt t-\varepsilon,\wt t+\varepsilon])
	\]
	has nonempty interior. This interior is contained in $\operatorname{Fut}(\mathbf u)\cap\operatorname{Past}(\mathbf v)$, so the latter set has a nonempty connected component $O_{\mathbf u,\mathbf v}$.
	
	Since $\mu_\Phi$ assigns positive mass to every nonempty open set (Section~\ref{sec-intro-lqg-area}), we have that $\mu_\Phi(O_{\mathbf u,\mathbf v})>0$. The union of the sets of multiple points of $\eta$ and $\wt\eta$ has zero $\mu_\Phi$-measure (Section~\ref{sec-intro-lqg-area}). We may therefore choose $z_0\in O_{\mathbf u,\mathbf v}$ which is hit exactly once by each curve. Write $z_0=\eta(t_0)=\wt\eta(\wt t_0)$. The definitions of $\operatorname{Fut}(\mathbf u)$ and $\operatorname{Past}(\mathbf v)$ give $u<t_0<v$ and $\wt u<\wt t_0<\wt v$. Since $O_{\mathbf u,\mathbf v}$ is open and $\eta$ is continuous, there is an $\varepsilon>0$ such that $[t_0-\varepsilon,t_0+\varepsilon]\subset(u,v)$ and
	\[
	\eta([t_0-\varepsilon,t_0+\varepsilon])\Subset O_{\mathbf u,\mathbf v}.
	\]
	Choose rational numbers $a,b$ such that $t_0-\varepsilon<a<t_0<b<t_0+\varepsilon$. This proves \eqref{eq:cell-in-ordered-pocket}.
	
	After shrinking $[a,b]$ around $t_0$, and choosing its endpoints to be rational again, we may also arrange \eqref{eq:ordered-interval-label-buffer}. Indeed, for any fixed compact interval $J$ containing $t_0$ in its interior, properness of $\wt\eta$ (Section~\ref{sect:SLES}) implies that $\wt\eta^{-1}(\eta(J))$ is compact. Therefore, the reflected times $\wt t$ associated with labels $(t,\wt t)\in\mathcal U$ with $t\in J$ are uniformly bounded. Let $(t_k,\wt t_k)$ be a sequence in $\mathcal U$ with $t_k\to t_0$. By continuity of the two curves, any subsequential limit $\wt t$ of $\wt t_k$ satisfies $\wt\eta(\wt t)=\eta(t_0)=z_0$. Since $\wt\eta$ visits $z_0$ only at time $\wt t_0$, it follows that $\wt t_k\to\wt t_0$. We can therefore choose $[a,b]$ so that the strict containment in~\eqref{eq:ordered-interval-label-buffer} holds. Moreover, $\mathcal U\cap([a,b]\times\mathbb R)$ is a closed subset of the compact set $[a,b]\times\wt\eta^{-1}(\eta([a,b]))$ and hence is compact.
\end{proof}

We next establish a ``localization property'' for KMSW times needed to pass lower bounds for discrete cell diameters to the limit.

\begin{lem}\label{lem:discrete-interval-localization}
	Almost surely, for every $m\in\mathbb N$, there exist $R_m<\infty$ and $N_m\in\mathbb N$ such that
	{\begin{equation}
		(u,\wt u)\in\mathcal U^n,\quad |u|\leq m,\quad n\geq N_m
		\quad\Longrightarrow\quad |\wt u|\leq R_m.
		\label{eq:discrete-interval-localization}
	\end{equation}}
\end{lem}

\begin{proof}
	We work on the probability-one event where the coupled convergences of the KMSW walks hold, as explained at the beginning of the section.
	
	For $a,b\in n^{-1}\mathbb Z$ with $a\leq b$, we write
		\[
		M^n_{a,b}:=M_{na,nb},
		\]
		so that $M^n_{a,b}$ is the KMSW submap explored over the rescaled primal time interval $[a,b]$.
	
	\medskip
	
	\noindent\emph{Step 1: Localization of edges incident to a common vertex.}
	We first claim that, for each $k\in\mathbb N$, there exists $B_k>k$ such that, for all sufficiently large $n$, every edge sharing a vertex with an edge whose reflected KMSW time belongs to $[-k,k]$ has reflected KMSW time in $[-B_k,B_k]$.
	
	We first record a simple consequence of the running-minimum relations (recall Lemma~\ref{lem:common-vertex-walks}). Fix $K\in\mathbb N$ and let $\wt{\cntX}$ be either coordinate of $\wt{\cntZ}$. Choose $a^-<-K$ and $a^+>K$ such that
	\[
	\wt{\cntX}(a^-),\wt{\cntX}(a^+)
	<
	\min_{[-K,K]}\wt{\cntX}-1.
	\]
	By local uniform convergence, the analogous inequalities hold for $\wt{\mcl X}^n$ for all sufficiently large $n$. Hence, if $|s|\leq K$ and
	\[
	\wt{\mcl X}^n(s)=\wt{\mcl X}^n(t)
	=\min_{[s\wedge t,s\vee t]}\wt{\mcl X}^n,
	\]
	then $t$ cannot lie beyond either $a^-$ or $a^+$. Indeed, if $t$ were to the right of the lattice time approximating $a^+$, then this lattice time would lie between $s$ and $t$ and the walk there would be strictly below its value at $s$, contradicting the fact that $s$ is a running-minimum time on the interval between $s$ and $t$. The argument on the left is identical. Thus, for each $K\in\mathbb N$, there exists $C_K<\infty$ such that, for all sufficiently large $n$, if $s,u\in n^{-1}\mathbb Z$ satisfy
	\[
	|s|\le K \qquad\text{and}\qquad \wt{\mathcal X}^n(s) =\wt{\mathcal X}^n(u) =\min_{[s\wedge u,s\vee u]}\wt{\mathcal X}^n,
	\]
	then $|u|\le C_K$. We choose $C_K$ large enough that this holds for both coordinates of $\wt{\mathcal Z}^n$.
	
	Now let two edges share a vertex, with one of their reflected KMSW times in $[-k,k]$. If they have the same initial or the same terminal endpoint, the claim follows directly from the reflected versions of
	\eqref{eq:common-initial-minimum}--\eqref{eq:common-terminal-minimum} in Lemma~\ref{lem:common-vertex-walks}. Otherwise, one edge is incoming and the other is outgoing. In this case, as in the proof of Lemma~\ref{lem:incident-edge-limits}, let $r$ be the rescaled reflected KMSW time of the last incoming edge at the common vertex, so that the first outgoing edge has time $r+1/n$. The time of the given incoming edge and $r$ satisfy the reflected running-minimum relation~\eqref{eq:common-terminal-minimum}, while $r+1/n$ and the time of the given outgoing edge satisfy the reflected running-minimum relation~\eqref{eq:common-initial-minimum}. The two relations are therefore separated by a single walk step from $r$ to $r+1/n$. Applying the preceding bound to the first relation, and then once more to the second, gives the desired finite bound $B_k$.
	
	\medskip
	
	\noindent\emph{Step 2: A connected submap containing the primal-time interval.}
	Fix $m\in\mathbb N$. Since $\cntL$ has arbitrarily low values as time tends to $-\infty$, we can choose an integer $A>m$ such that
	\[
	\min_{[-A,-m]}\cntL<\min_{[-m,m]}\cntL.
	\]
	For each $n$, let $\tau_n\in[-A,m]\cap n^{-1}\mathbb Z$ be a time at which $\mathcal L^n$ attains its minimum over $[-A,m]\cap n^{-1}\mathbb Z$. Local uniform convergence gives $\tau_n<-m$ for all sufficiently large $n$. Moreover, $\mathcal L^n$ never falls below its value at $\tau_n$ during $[\tau_n,m]$.
	
	By the definition of the KMSW bijection (see also~\cite[Lemma 2.7 (1)]{bgw-bipolar-universality-prelim}), the construction of $M^n_{\tau_n,m}$ therefore never creates a missing lower-left boundary edge. Consequently, and by the choice of $\tau_n$, the following hold:
	\begin{enumerate}
		\item\label{item:one-prop} The graph formed by the non-missing edges of $M^n_{\tau_n,m}$ is connected (note that this is not true for a general map $M^n_{a,b}$, see for instance the map $\frk m_2$ in \cref{fig-kmsw}; our claim is a consequence of the fact that $M^n_{\tau_n,m}$ has no missing lower-left boundary edge).
		\item\label{item:two-prop} The map $M^n_{\tau_n,m}$ contains $\lambda_0$ and every edge whose rescaled primal KMSW time belongs to $[-m,m]$.
		\item\label{item:three-prop} Every edge of $M^n_{\tau_n,m}$ has rescaled primal KMSW time in $[\tau_n,m]\subset[-A,A]$.
	\end{enumerate}
	
	\medskip
	
	\noindent\emph{Step 3: Excluding an escape in reflected time.}
	Properness of $\wt\eta$ (Section~\ref{sect:SLES}) implies that the preimage $\wt\eta^{-1}(\eta([-A,A]))$ is compact. We can therefore choose an integer $R>0$ such that
	\begin{equation}\label{eq:wefbiiujewbf}
		\mathcal U\cap\bigl([-A,A]\times\{u:|u|\geq R\}\bigr)=\emptyset.
	\end{equation}
	Let $B_R$ be as in Step~1. By the local Hausdorff convergence of $\mathcal U^n$, for all sufficiently large $n$,
	\begin{equation}
		\mathcal U^n\cap\bigl([-A,A]\times([-B_R,-R]\cup[R,B_R])\bigr)
		=\emptyset.
		\label{eq:empty-localization-strip}
	\end{equation}
	Indeed, the set in parentheses is compact and disjoint from $\mathcal U$ thanks to \eqref{eq:wefbiiujewbf}. The convergence holds simultaneously on all integer boxes, so this argument applies even when $A$, $R$, and $B_R$ are random.
	
	Suppose that an edge of $M^n_{\tau_n,m}$ has reflected KMSW time outside $(-R,R)$. Since the graph of its non-missing edges is connected (Item~\ref{item:one-prop}), there is an undirected edge path in $M^n_{\tau_n,m}$ from $\lambda_0$ to this edge. The reflected time of $\lambda_0$ is zero. Let $e$ be the first edge of the path whose reflected time is outside $(-R,R)$. Its predecessor has reflected time in $(-R,R)$ and shares a vertex with $e$, so Step~1 bounds the absolute reflected KMSW time of $e$ by $B_R$. Its primal time belongs to $[-A,A]$ thanks to Item~\ref{item:three-prop}, contradicting \eqref{eq:empty-localization-strip}. Thus every edge of $M^n_{\tau_n,m}$ has reflected KMSW time in $(-R,R)$ for all sufficiently large $n$.
	
	Finally, if $(u,\wt u)\in\mathcal U^n$ with $|u|\leq m$, then the corresponding edge has rescaled primal KMSW time in $[-m,m]$, so it belongs to $M^n_{\tau_n,m}$ by Item~\ref{item:two-prop}. Hence $|\wt u|<R$. Taking $R_m:=R$ proves \eqref{eq:discrete-interval-localization}. The argument holds on the same probability-one event for every $m\in\mathbb N$.
\end{proof}

With Lemma~\ref{lem:discrete-interval-localization} in our hands, we can prove the next result, which is the main final ingredient to prove the positive definiteness of Item~\ref{item:positive-definite} in Theorem~\ref{thm:main-res}.

\begin{lem}
	\label{lem:positive-length-in-cell}
	Almost surely, for every nondegenerate compact interval $I=[r,s]$ with rational endpoints, there exist $\mathbf p=(p,\wt p),\mathbf q=(q,\wt q)\in\mathcal U$ such that
	\begin{equation}
		p,q\in I,\qquad (\mathbf p,\mathbf q)\in\mathcal W,\qquad D(\mathbf p,\mathbf q)>0.
		\label{eq:positive-pair-in-cell}
	\end{equation}
\end{lem}

\begin{proof}
	We work in the coupling fixed at the beginning of this subsection, on the probability-one event where \eqref{eq:H-conv-graphs}, \eqref{eq:Delta-as-conv}, and Lemma~\ref{lem:discrete-interval-localization} hold simultaneously for every positive integer $m$.

	Fix a nondegenerate compact interval $I=[r,s]$ with rational endpoints.
	By Proposition~\ref{prop-cell-ldp}, specifically \eqref{eqn-cell-ldp}, and the stationarity in Lemma~\ref{lem:indep-equid-maps}, for every $\delta\in(0,1)$ there exists $A_\delta>1$ such that, for all sufficiently large $n$,
	\begin{equation}
		\mathbb P\left[\LDPM(M_{\lceil nr\rceil,\lfloor ns\rfloor})\geq A_\delta^{-1}(\lfloor ns\rfloor-\lceil nr\rceil)^\alpha\right]\geq1-\delta.
		\label{eq:cell-lower-tail}
	\end{equation}
	Let $G_n^\delta$ denote the event inside the probability in \eqref{eq:cell-lower-tail}.
	
	For each sufficiently large $n$, choose a longest directed path in $M_{\lceil nr\rceil,\lfloor ns\rfloor}$ (using a deterministic tie-breaking rule) and let $\mathbf p_n=(p_n,\wt p_n)$ and $\mathbf q_n=(q_n,\wt q_n)$ be the labels of its first and last edges. Then
	\[p_n,q_n\in\left[\frac{\lceil nr\rceil}{n},\frac{\lfloor ns\rfloor}{n}\right]\subset I.\]
	Lemma~\ref{lem:directed-path-KMSW}, applied to the primal and reflected KMSW bijections, gives $(\mathbf p_n,\mathbf q_n)\in\mathcal W^n$. Since the chosen path is also a directed path in $M_{-\infty,\infty}$, on $G_n^\delta$ we have
	\begin{equation}
		D^n(\mathbf p_n,\mathbf q_n)\geq n^{-\alpha}\LDPM(M_{\lceil nr\rceil,\lfloor ns\rfloor})\geq A_\delta^{-1}\left(\frac{(\lfloor ns\rfloor-\lceil nr\rceil)}{n}\right)^\alpha.
		\label{eq:discrete-cell-positive-length}
	\end{equation}
	Choose an integer $m$ such that $I\subset[-m,m]$. By Lemma~\ref{lem:discrete-interval-localization}, for all sufficiently large $n$,
	\[\mathbf p_n,\mathbf q_n\in I\times[-R_m,R_m].\] 
	Thus the endpoint pairs of times lie in a compact subset of $\mathbb R^4$. {Here, without loss of generality, we may assume that $R_m\in\mathbb Z$ and $R_m>m$.}
    
    Suppose that $G_n^\delta$ occurs for infinitely many $n$. Restricting to those indices and passing to a further subsequence, we obtain $(\mathbf p_n,\mathbf q_n)\to(\mathbf p,\mathbf q)$. {The convergence $\mathcal W^n\cap[-R_m,R_m]^4\xlongrightarrow[n\to \infty]{a.s.}\mathcal W\cap[-R_m,R_m]^4$}
	implied by \eqref{eq:H-conv-graphs} gives $(\mathbf p,\mathbf q)\in\mathcal W$, and compactness of $I$ gives $p,q\in I$. The convergence statements hold simultaneously on all compact boxes, so they apply to this subsequence even when $R_m$ is random. Using Lemma~\ref{eq:conv-impl-conv}, \eqref{eq:discrete-cell-positive-length}, and $(\lfloor ns\rfloor-\lceil nr\rceil)/n\to s-r$, we obtain
	\begin{equation}
		D(\mathbf p,\mathbf q)=\lim_{n\to\infty}D^n(\mathbf p_n,\mathbf q_n)\geq A_\delta^{-1}(s-r)^\alpha>0.
		\label{eq:continuum-cell-positive-length}
	\end{equation}
	
	Let $E_I$ denote the event that a pair $(\mathbf p,\mathbf q)$ with the properties in \eqref{eq:positive-pair-in-cell} exists. The preceding argument shows that, on the probability-one event we fixed at the beginning of this proof, 
	\[
	\limsup_{n\to\infty}G_n^\delta\subset E_I.
	\] 
	Hence, thanks to \eqref{eq:cell-lower-tail}, we get that
	\begin{equation}
		\mathbb P(E_I^c)\leq\mathbb P\left(\liminf_{n\to\infty}(G_n^\delta)^c\right)\leq\liminf_{n\to\infty}\mathbb P\left((G_n^\delta)^c\right)\leq\delta.
		\label{eq:random-cell-probability}
	\end{equation}
	Since $E_I$ does not depend on $\delta$, letting $\delta\downarrow0$ gives $\mathbb P(E_I)=1$. Intersecting over the countable collection of nondegenerate compact intervals with rational endpoints proves the simultaneous claim in the lemma statement. 
\end{proof}

We can now complete the proof of the positive definiteness of Item~\ref{item:positive-definite} in Theorem~\ref{thm:main-res}.

\begin{proof}[Proof of Item~\ref{item:positive-definite} in Theorem~\ref{thm:main-res}]
    We divide the proof into three main steps.

    \medskip

    \noindent\emph{\textbf{Step 1: Proof of \eqref{eq:non-deg-impl}.}}
    Suppose first that $(\bd u ,\bd v) \in \mcl W$ and $\bd u=\bd v$. Applying the reverse triangular inequality to $\bd u\leq \bd u\leq \bd u$ gives 
    \[ 
    D(\bd u,\bd u) \geq D(\bd u,\bd u)+D(\bd u,\bd u)=2 D(\bd u,\bd u). 
    \] 
    Since $D(\bd u,\bd u)$ is finite and nonnegative, it follows that $D(\bd u,\bd v)=D(\bd u,\bd u)=0$.
	
	Conversely, suppose that $(\bd u ,\bd v) \in \mcl W$ and $\eta(u)\neq\eta(v)$. By Lemma~\ref{lem:ordered-cell}, there is a nondegenerate compact interval $I=[a,b]$ with rational endpoints such that
	\[\mathcal U\cap(I\times\mathbb R)\Subset(u,v)\times(\wt u,\wt v).\]
	Lemma~\ref{lem:positive-length-in-cell}, which holds simultaneously for all such rational intervals, gives a pair $(\mathbf p,\mathbf q)\in\mathcal W$ with $p,q\in I$ and $D(\mathbf p,\mathbf q)>0$. Both $\mathbf p$ and $\mathbf q$ belong to $\mathcal U\cap(I\times\mathbb R)$, so
	\begin{equation}
		\mathbf u\prec\mathbf p\preceq\mathbf q\prec\mathbf v.
		\label{eq:internal-cell-order}
	\end{equation}
	Applying the reverse triangle-inequality in Item~\ref{item:reverse-triangle-ineq} twice and using nonnegativity of $D$, we obtain
	\[
    D(\mathbf u,\mathbf v)\geq D(\mathbf u,\mathbf p)+D(\mathbf p,\mathbf v)\geq D(\mathbf u,\mathbf p)+D(\mathbf p,\mathbf q)+D(\mathbf q,\mathbf v)\geq D(\mathbf p,\mathbf q)>0.
    \]
	This proves the converse implication. The equivalent formulation involving $\wt\eta$ follows from the definition of $\mathcal U$.

    \medskip

    \noindent\emph{\textbf{Step 2: Proof of the additional claim for $\gamma\in(0,\sqrt{4/3}]$.}}
    We now assume that $\gamma\in(0,\sqrt{4/3}]$. We prove that almost surely, simultaneously for every $(\bd u,\bd v)\in\mcl W$, 
    \[ 
    \eta(u)=\eta(v) \quad\Longrightarrow\quad D(\bd u,\bd v)=0. 
    \] 
    For each fixed $x\in\mathbb C$, almost surely $x$ is visited exactly once by both curves $\eta$ and $\wt \eta$; denote the respective hitting times by $\tau_x$ and $\wt\tau_x$. {As explained in Item~\ref{item7_SLE} of Section~\ref{sect:SLES}} (recall also Figure~\ref{fig-SLEs-intersections-k12}), in this regime, almost surely, 
    \begin{equation} 
    \partial\eta((-\infty,\tau_x])\cap\partial\wt\eta((-\infty,\wt\tau_x])=\{x\}. \label{eq:small-gamma-boundary-nonintersection} 
    \end{equation} 
    Let $\mathcal Q:=\mathbb Q+i\mathbb Q$. Then, uniqueness of the two hitting times and \eqref{eq:small-gamma-boundary-nonintersection} hold almost surely simultaneously for every $x\in\mathcal Q$. Fix	$(\bd u,\bd v)\in\mcl W$, such that $\eta(u)=\eta(v)=z$. Suppose, for a contradiction, that 
    \[ 
    d:=D(\bd u,\bd v)>0. 
    \] 
    
    We first show that there exists $\bd w=(w,\wt w)\in\mcl U$ such that \begin{equation} u<w<v, \qquad \wt u<\wt w<\wt v. \label{eq:small-gamma-intermediate-label} \end{equation} By \eqref{eq:H-conv-graphs}, we can choose $(\bd u_n,\bd v_n)\in\mcl W^n$ such that $(\bd u_n,\bd v_n)\to(\bd u,\bd v)$ and $D^n(\bd u_n,\bd v_n)\to d$. 
    Let $P_n=(e_{n,0},e_{n,1},\ldots,e_{n,\ell_n})$ be an LDP geodesic in $M_{-\infty,\infty}$ whose first and last edges correspond to $\bd u_n$ and $\bd v_n$, respectively. Then $\ell_n=n^\alpha D^n(\bd u_n,\bd v_n)$ and $n^{-\alpha}\ell_n\to d$. Set $k_n:=\lfloor\ell_n/2\rfloor$, and let $\bd w_n\in\mcl U^n$ be the pair of KMSW times corresponding to the edge $e_{n,k_n}$. Applying Lemma~\ref{lem:directed-path-KMSW} to the primal and reflected KMSW orderings gives 
    \[ 
    \bd u_n\leq\bd w_n\leq\bd v_n. 
    \] 
    Thus, the sequence $(\bd w_n)$ is bounded. Passing to a subsequence and using the local Hausdorff convergence in \eqref{eq:H-conv-graphs} again, we obtain that $\bd w_n\to\bd w\in\mcl U$ and $\bd u\leq\bd w\leq\bd v$. The two portions of $P_n$ separated by $e_{n,k_n}$ give $D^n(\bd u_n,\bd w_n)\geq n^{-\alpha}k_n$ and $D^n(\bd w_n,\bd v_n) \geq n^{-\alpha}(\ell_n-k_n)$. Using Lemma~\ref{eq:conv-impl-conv}, we get that 
    \[ 
    D(\bd u,\bd w)\geq\frac d2>0 \qquad \text{and} \qquad D(\bd w,\bd v)\geq\frac d2>0. 
    \] 
    Lemma~\ref{lem:tied-coordinate-zero-distance} therefore excludes the possibility of having equality of either coordinate in either of these two ordered pairs. This proves \eqref{eq:small-gamma-intermediate-label}. 
    
    Now, fix $\varepsilon>0$ small enough so that 
    \[ 
    [w-\varepsilon,w+\varepsilon]\subset(u,v), \qquad [\wt w-\varepsilon,\wt w+\varepsilon] \subset(\wt u,\wt v).
    \] 
    Since $\bd w\in\mcl U$, by definition of $\mcl U$ in \eqref{eqn-cont-supp}, 
    \[ 
    O:= \operatorname{int}\left( \eta([w-\varepsilon,w+\varepsilon]) \cap \wt\eta([\wt w-\varepsilon,\wt w+\varepsilon]) \right) 
    \] 
    is nonempty. Choose $x\in(O\cap\mathcal Q)\setminus\{z\}$. The uniqueness of the visits to $x$ implies that
    \[ 
    u<\tau_x<v, \qquad \wt u<\wt\tau_x<\wt v. 
    \]
    We claim that 
    \begin{equation}\label{eq:contrad}
        z\in \partial\eta((-\infty,\tau_x])\cap\partial\wt\eta((-\infty,\wt\tau_x]).
    \end{equation}
    Note that this would contradict~\eqref{eq:small-gamma-boundary-nonintersection}, since $z\neq x$. 
    
    Hence we are left with the proof of \eqref{eq:contrad}.
    The set $\eta((-\infty,\tau_x])$ is closed by properness of $\eta$, and it contains $z=\eta(u)$ because $u<\tau_x$. Let $\mathcal M_\eta$ be the set of points visited more than once by $\eta$. By Section~\ref{sec-intro-lqg-area}, $\mu_\Phi(\mathcal M_\eta)=0$. For each positive integer $j$, the parametrization by $\mu_\Phi$-mass gives $\mu_\Phi\bigl(\eta([v,v+1/j])\bigr)=\frac1j>0$. Hence we can choose 
    \[ 
    z_j\in\eta([v,v+1/j])\setminus\mathcal M_\eta. 
    \] 
    Since $z_j$ is visited exactly once, at a time that must be greater than $v>\tau_x$, it does not belong to $\eta((-\infty,\tau_x])$. Continuity of $\eta$ at $v$ gives $z_j\to\eta(v)=z$. Consequently, $z\in \partial\eta((-\infty,\tau_x])$. The same argument applied to $\wt\eta$ shows that $z\in \partial\wt\eta((-\infty,\wt\tau_x])$. Hence \eqref{eq:contrad} holds.

    \medskip

    \noindent\emph{\textbf{Step 3: Proof of the additional claim for $\gamma\in(\sqrt{4/3},\sqrt{2})$.}}
    Assume now $\gamma\in(\sqrt{4/3},\sqrt{2})$. We show the existence of $(\mathbf u,\mathbf v)\in\mathcal W$ with 
    \[ 
    \eta(u)=\eta(v) \qquad\text{but}\qquad D(\mathbf u,\mathbf v)>0. 
    \] 
    Fix a deterministic point $x\in\mathbb C$. Almost surely, $x$ is visited exactly once by each curve; write 
    \[ 
    \eta(\tau_x)=\wt\eta(\wt \tau_x)=x. 
    \] 
    As explained in Item~\ref{item7_SLE} in Section~\ref{sect:SLES} and Figure~\ref{fig-SLEs-intersections-ksmall}, the left outer boundaries of $\eta((-\infty,\tau_x])$ and $\wt\eta((-\infty,\wt \tau_x])$ are in the ``bouncing regime''. Choose a point $z\ne x$ that is a double point of both $\eta$ and $\wt\eta$ and lies on both boundaries; that is, choose $z\in\big(\partial\eta((-\infty,\tau_x])\cap\partial\wt\eta((-\infty,\wt \tau_x])\big)\setminus \{x\}$. Write the two hitting times of $z$ for each curve as 
    \[ 
    \eta(u_-)=\eta(u_+)=z, \qquad \wt\eta(\wt u_-) = \wt\eta(\wt u_+)=z. 
    \] 
    Since $z$ belongs to the two outer boundaries at times $\tau_x$ and $\wt \tau_x$, respectively, and $z\ne x$, 
    \[ 
    u_-<\tau_x<u_+, \qquad \wt u_-<\wt \tau_x<\wt u_+. 
    \] 
    Thanks to the second subcase of Case~1 in the proof of \cite[Proposition~4.9(ii), p.33]{bg-permuton-msrble}:
    \[ 
    \mathbf u:=(u_-,\wt u_-)\in\mathcal U, \qquad \mathbf v:=(u_+,\wt u_+)\in\mathcal U. 
    \] 
    Thus $(\mathbf u,\mathbf v)\in\mathcal W$. We now claim that there is a nondegenerate compact interval $I=[a,b]$ with rational endpoints such that \begin{equation}\label{eq:cont-U} \mathcal U\cap(I\times\mathbb R) \subset (u_-,u_+)\times(\wt u_-,\wt u_+). \end{equation} To prove this, we consider the region
    \[ 
    R := \wt\eta\left( (-\infty,\wt u_-] \cup [\wt u_+,\infty) \right). 
    \] 
    The set $R$ is closed because $\wt\eta$ is proper. Since $x$ is visited by $\wt\eta$ only at $\wt \tau_x\in(\wt u_-,\wt u_+)$, we have $x\notin R$. Hence $O:=\mathbb C\setminus R$ is an open neighbourhood of $x$, and $\wt\eta^{-1}(O)\subset(\wt u_-,\wt u_+)$. By continuity of $\eta$, we can choose rational numbers $a<\tau_x<b$ sufficiently close to $\tau_x$ that 
    \[ 
    I=[a,b]\subset(u_-,u_+), \qquad \eta(I)\subset O. 
    \] 
    It follows that $\wt\eta^{-1}(\eta(I)) \subset (\wt u_-,\wt u_+)$. Every $(s,\wt s)\in\mathcal U$ with $s\in I$ satisfies $\wt\eta(\wt s)=\eta(s)\in\eta(I)$, which proves the claim. 
    
    Apply now Lemma~\ref{lem:positive-length-in-cell} to $I$. This gives $\mathbf p=(p,\wt p)$ and $\mathbf q=(q,\wt q)$ in $\mathcal U$ with 
    \[ 
    p,q\in I, \qquad \mathbf p\preceq\mathbf q, \qquad D(\mathbf p,\mathbf q)>0. 
    \] 
    By the containment in \eqref{eq:cont-U}, 
    \[ 
    \mathbf u\preceq\mathbf p\preceq\mathbf q\preceq\mathbf v. 
    \] 
    Applying the reverse triangle-inequality and using nonnegativity yields 
    \[ 
    D(\mathbf u,\mathbf v) \ge D(\mathbf u,\mathbf p) + D(\mathbf p,\mathbf q) + D(\mathbf q,\mathbf v) \ge D(\mathbf p,\mathbf q)>0. 
    \]
    This concludes the proof of Item~\ref{item:positive-definite} in Theorem~\ref{thm:main-res}.
    
\end{proof}

\subsection{Measurability}\label{sect:measr}

Our third goal is to show that $D$ is a measurable function of the mating of trees Brownian motion $\cntZ$ in \eqref{eq:moft-bm-1} (equivalently, of $\tilde \cntZ$ in \eqref{eq:moft-bm-2}), as stated in Item~\ref{item:measurability} of Theorem~\ref{thm:main-res}. Then, thanks to the mating-of-trees theorem~\cite[Theorem 1.11]{wedges}, we will immediately deduce that $D$ is a measurable function of the $\mathrm{LQG}$ cone field $\Phi$ and the space-filling $\mathrm{SLE}$ $\eta$ (equivalently, of $\tilde\eta$).

\medskip

Let 
\[
    \mathcal F:=\sigma(\cntZ),
\]
where all sigma-algebras in this section are understood to be completed. By~\cite[Theorem~1.11]{wedges} and \cite[Theorem~1.16]{ig4}, the parametrized pair $(\eta,\widetilde\eta)$ is determined measurably by $\cntZ$ up to a common rotation about the origin.

Fix $R\in\mathbb N$ and set 
\[
\mathcal W_R:=\mathcal W\cap[-R,R]^4.
\]
Thanks to \eqref{eqn-cont-supp} and \eqref{eqn-cont-pairs}, the set $\mathcal W_R$ is $\mathcal F$-measurable (note that its definition is invariant under any common rotation of $(\eta,\widetilde\eta)$), and Proposition~\ref{prop:Wn-convergence} ensures that it is almost surely compact.  

\medskip

We first outline the organization of the proof of Item~\ref{item:measurability} in Theorem~\ref{thm:main-res} given in this section. We partition $[-R,R]$ into $m$ primal-time intervals and consider the corresponding local distance functions $D_1,\ldots,D_m$. Proposition~\ref{prop:conditionally_independent_cells} establishes their conditional independence given $\mathcal F$. We then prove in Lemma~\ref{lem:lem-mead-doist-G}  that the distance $D|_{\mathcal W_R}$ can be reconstructed in terms of the local distance functions $D_1,\ldots,D_m$. Two preliminary estimates (Lemma~\ref{lem:MR-second-mom} and Lemma~\ref{lem:small-primal-span-distance}) give a finite second moment for the supremum of $D$ on $\mathcal W_R$ and show that the local terms in the reconstruction become uniformly small as $m\to\infty$. 

To conclude, we resample the $D_j$s one at a time, conditionally on $\mathcal F$, and apply the conditional Efron--Stein inequality to distances at an $\mathcal F$-measurable countable dense family of pairs in $\mathcal W_R$, fixed as $m$ varies; see \eqref{eq:conditional-efron-stein-one-sided}. The preliminary estimates and dominated convergence then give zero conditional variance, hence $\mathcal F$-measurability for $D$ on the countable dense family of pairs in $\mathcal W_R$. Continuity and letting $R\to\infty$ yield $\mathcal F$-measurability of $D$ on $\mathcal W$. Since either curve determines the other~\cite[Theorem 1.16]{ig4}, this gives the stated measurability with respect to $(\Phi,\eta)$ or $(\Phi,\wt\eta)$.

\medskip

Fix $m\in\mathbb N$,  and let
\begin{equation}\label{eq:wejbfoweb}
    t_j:=-R+\frac{2jR}{m},\qquad j=0,\ldots,m,
\end{equation}
and partition $[-R,R]$ into the disjoint primal KMSW-time intervals
\begin{equation}\label{eq:time-intervals-defn}
    I_j:=[t_{j-1},t_j),\quad j=1,\ldots,m-1,\qquad\text{and}\qquad I_m:=[t_{m-1},t_m].
\end{equation}
We emphasize that all these (and the following) quantities depend on $m$ and $R$, but we omit these indices to simplify the notation.
Define $D_{j}$ to be the restriction of the distance function $D$ to the set $\mathcal U_{j}\times \mathcal U_{j}$, where 
\begin{equation}\label{eq:defn-UjmR}
    \mathcal U_{j}:=\{(u,\wt u)\in\mathcal U : u\in I_j\}.
\end{equation}
That is, 
\[
D_{j}:\mathcal U_{j}\times \mathcal U_{j}\to\BB [0,\infty)\cup\{-\infty\},
\]
where we use the convention that $D_{j}(\bf u,\bf v)=-\infty$ if $(\bf u,\bf v)\notin \mathcal W$. We note that the domains of these functions are $\mathcal F$-measurable (since their definitions are invariant under any common rotation of $(\eta,\widetilde\eta)$).

\begin{prop}\label{prop:conditionally_independent_cells} 
Fix $R\in\mathbb N$ and $m\in\mathbb N$.
Conditionally on $\mathcal F=\sigma(\cntZ)$, the random functions
\[ D_1,\ldots, D_m\] 
defined above are jointly independent. 
\end{prop}

\begin{proof}
{Recall \eqref{eq:wejbfoweb}. Set $a_{j,n}:=\lceil nt_j\rceil/n$ for $j=0,\ldots,m$, and let $\mathcal Z^{n}_{j}$ be the re-centered restriction of $\mathcal Z^n$ to the interval $[a_{j-1,n},a_{j,n}]$, linearly reparametrized to have domain $[0,1]$. Explicitly,
\[
\mathcal Z^{n}_{j}(s):=\mathcal Z^n\left((1-s)a_{j-1,n}+sa_{j,n}\right)-\mathcal Z^n(a_{j-1,n}),\qquad 0\leq s\leq1.
\]
Its limit is $\cntZ_j(s):=\cntZ((1-s)t_{j-1}+st_j)-\cntZ(t_{j-1})$. We retain the outside increments as well. Set
\[
\mathcal Z^{n,\mathrm{out}}:=\Bigg(\Big(\mcl Z^n(-R-s)-\mcl Z^n(-R)\Big)_{s\geq0}\,\,,\,\,\Big(\mcl Z^n(R+s)-\mcl Z^n(R)\Big)_{s\geq0}\Bigg),
\]
and define $\cntZ^{\mathrm{out}}$ analogously, starting from $\cntZ$. Note that
\[\mathcal F=\sigma(\cntZ^{\mathrm{out}},\cntZ_1,\ldots,\cntZ_m).\]}

{Let us now give an outline of the proof. For each interval $I_j$, we write $I_{j,n}:=I_j\cap n^{-1}\mathbb Z$ and define 
\begin{equation}\label{eq:defn_Djn}
D^{n}_{j}(s,t):=n^{-\alpha}\operatorname{LDP}_{M_{n\cdot a_{j-1,n},n\cdot a_{j,n}}}\bigl(\eta^n(s),\eta^n(t)\bigr),\qquad s,t\in I_{j,n},
\end{equation} 
with value $-\infty$ when no directed path exists. This discrete local distance function $D_j^n$ is fully determined by the increments of the re-centered encoding walk $\mathcal Z_j^n$. Consequently, the pairs $(\mathcal Z_j^n,D_j^n)$, $j=1,\ldots,m$, (together with the outside increments $\mathcal Z^{n,\mathrm{out}}$) are mutually independent.}

To pass this independence to the limit, we first look at the local distances at discrete approximations of rational primal times in $(t_{j-1},t_j)$ and denote the resulting array of distances by $\vec X^n_{j}$. We first establish convergence of the corresponding pairs of primal and reflected times. The convergence of distances then gives entrywise convergence of $\vec X^n_{j}$ to an array $\vec X_j$ of limiting distances. Passing to the joint limit preserves independence, so
\begin{equation}\label{eq:indep-goal}
    (\cntZ_1,\vec X_1),\ldots, (\cntZ_m,\vec X_m)
\end{equation}
 (and $\cntZ^{\mathrm{out}}$) are mutually independent.

The re-centered Brownian restrictions $\cntZ_1,\ldots,\cntZ_m$ (together with $\cntZ^{\mathrm{out}}$) determine the full Brownian motion $\cntZ$, and hence generate $\mathcal F$. Disintegrating the product law in \eqref{eq:indep-goal} over these Brownian paths shows that $\vec X_1,\ldots,\vec X_m$ are conditionally independent given $\mathcal F$. Finally, we show that the pairs of times with rational primal coordinate in $(t_{j-1},t_j)$ are dense in $\mathcal U_j$. Continuity of $D$ then allows us to recover $D_j$ from $\mathcal F$ and $\vec X_j$. The conditional independence of the arrays therefore implies the conditional independence of $D_1,\ldots,D_m$.

\medskip

We now provide the complete rigorous proof.
Recall that we write $\mathcal Z^n$ and $\wt{\mathcal Z}^n$ for the rescaled, linearly interpolated primal and reflected KMSW bijection walks, and $\cntZ,\wt{\cntZ}$ for their limits (centered so that $\cntZ(0)=\wt{\cntZ}(0)=0$), as in \eqref{eq:conv-walks-coupl}.

\medskip

\noindent{\emph{\textbf{Step 1: Convergence at rational primal times.}}} 
We first establish a preliminary result that will be useful in the next steps of the proof.
For $t\in n^{-1}\mathbb Z$, let $\phi^n(t)\in n^{-1}\mathbb Z$ be the unique time such that
\[
\eta^n(t)=\wt\eta^n(\phi^n(t)).
\]
This time is well defined since each of the two KMSW orderings visits every edge exactly once. Recall from Section~\ref{sect:SLES} that the set of primal times whose images are visited more than once by $\wt\eta$ has zero Lebesgue measure almost surely. By the re-rooting invariance, the probability that a fixed deterministic time belongs to this set is independent of the time, and hence is zero. Taking a countable union, almost surely $\eta(q)$ is visited exactly once by $\wt\eta$ for every $q\in\mathbb Q$. In other words, {there is a unique $\phi(q)\in\mathbb R$ such that}
\[
\eta(q)=\wt\eta(\phi(q)).
\]

Writing $[q]_n:=\lceil nq\rceil/n$, we claim that, almost surely, simultaneously for every $q\in\mathbb Q$,
\begin{equation}\label{eqn:reflected_time_convergence}
\mathbf q_n:=([q]_n,\phi^n([q]_n))
\to
\mathbf q:=(q,\phi(q)).
\end{equation}
Fix $q\in\mathbb Q$ and choose an integer $N>|q|+1$. Since $\mathbf q_n\in\mathcal U^n$ and $|[q]_n|\leq N$, Lemma~\ref{lem:discrete-interval-localization} gives $|\phi^n([q]_n)|\leq R_N$
for all sufficiently large $n$. Thus $(\mathbf q_n)$ is bounded. By \eqref{eq:H-conv-graphs}, every subsequential limit belongs to $\mathcal U$ and has the form $(q,r)$. The definition of $\mathcal U$ gives $\wt\eta(r)=\eta(q)$, so uniqueness of the reflected visit implies $r=\phi(q)$. Hence, the entire sequence converges to $(q,\phi(q))$. This proves \eqref{eqn:reflected_time_convergence}.

\medskip

\noindent{\emph{\textbf{Step 2: Independent discrete cells according to their primal times.}}}

{Recall the definition of $D_j^n$ in \eqref{eq:defn_Djn}.} Since $I_{j,n}\subseteq[a_{j-1,n},a_{j,n}]$, Lemma~\ref{lem:directed-path-KMSW} shows that every directed path in $M_{-\infty,\infty}$ between these edges is contained in $M_{n\cdot a_{j-1,n},n\cdot a_{j,n}}$. Hence
\begin{equation}\label{eq:local-global}
    D^{n}_{j}(s,t)= n^{-\alpha}\operatorname{LDP}_{M_{-\infty,\infty}} \bigl(\eta^n(s),\eta^n(t)\bigr).
\end{equation}
By the KMSW construction, $D^{n}_{j}$ is measurable with respect to $\sigma\left(\mathcal Z^{n}_{j}\right)$. 
For each fixed $n$, these sigma-algebras are mutually independent since the corresponding index sets are disjoint and the encoding walk has independent increments. Consequently, the pairs $(\mathcal Z^{n}_{j},D^{n}_{j})$, $j=1,\ldots,m$, are mutually independent.

\medskip

\noindent{\emph{\textbf{Step 3: Distances between pairs with rational primal times.}}}
We now consider distances between pairs with rational primal times. {
For every $p,q\in\mathbb Q$, define\footnote{These arrays are auxiliary nonnegative encodings of the local distances: note that we replace the value $-\infty$ at non-ordered pairs with $0$. This convention is useful for the claimed convergence in~\eqref{eqn:Xjab_convergence}, since an ordered limiting pair, whose discrete approximations are not eventually ordered, must have a tied coordinate and hence has distance zero by Lemma~\ref{lem:tied-coordinate-zero-distance}.}
\[
X^{n}_{j,p,q}:=
\begin{cases}
\max\{D^{n}_{j}([p]_n,[q]_n),0\},
& [p]_n,[q]_n\in I_{j,n},\\
0,&\text{otherwise},
\end{cases}
\]
and
\[
X_{j,p,q}:=
\begin{cases}
D(\mathbf p,\mathbf q),
& p,q\in I_j\text{ and }(\mathbf p,\mathbf q)\in\mathcal W,\\
0,&\text{otherwise},
\end{cases}
\] where $\mathbf{p}:= (p, \phi(p))$ and $\mathbf{q}:= (q, \phi(q))$. 
Write $\vec X^n_{j}:=(X^{n}_{j,p,q})_{p,q\in\mathbb Q}$ and $\vec X_j:=(X_{j,p,q})_{p,q\in\mathbb Q}$. We claim that almost surely, simultaneously for all $j,p,q$,
\begin{equation}\label{eqn:Xjab_convergence}
X^{n}_{j,p,q}\to X_{j,p,q}.
\end{equation}}

Fix $j$ and $p,q$ with $p,q\in(t_{j-1},t_j)$. We have that $[p]_n,[q]_n\in I_{j,n}$ for all sufficiently large $n$. Moreover, \eqref{eqn:reflected_time_convergence} gives, almost surely, $\mathbf p_n:=([p]_n,\phi^n([p]_n))\to\mathbf p$ and $\mathbf q_n:=([q]_n,\phi^n([q]_n))\to\mathbf q$.

{
If $\mathbf p\npreceq\mathbf q$, then $\mathbf p_n\npreceq\mathbf q_n$ for all sufficiently large $n$, so $X^n_{j,p,q}=0=X_{j,p,q}$ eventually.
Suppose now that $\mathbf p\preceq\mathbf q$. Along any subsequence for which $\mathbf p_n\preceq\mathbf q_n$, the equality of local and global distances in \eqref{eq:local-global} and Lemma~\ref{eq:conv-impl-conv} give
\[
X^n_{j,p,q}
=D^n(\mathbf p_n,\mathbf q_n)\to D(\mathbf p,\mathbf q) =
X_{j,p,q}.
\]
This proves the desired convergence if the discrete pairs are eventually ordered. Otherwise, at least one coordinate of $\mathbf p$ equals the corresponding coordinate of $\mathbf q$. Lemma~\ref{lem:tied-coordinate-zero-distance} therefore gives $X_{j,p,q}=0$. Along the indices for which the discrete pairs are ordered, the displayed convergence gives $X^n_{j,p,q}\to0$; for every index for which they are not ordered, $X^n_{j,p,q}=0$. This completes the proof of \eqref{eqn:Xjab_convergence}.}

Together with the convergence of the walks, \eqref{eqn:Xjab_convergence} gives
\[
\left(\mcl Z^{n,\mathrm{out}},(\mcl Z^{n}_{j},\vec X^n_{j})_{j=1}^m\right)\xrightarrow[n\to\infty]{a.s.}\left(\cntZ^{\mathrm{out}},(\cntZ_j,\vec X_j)_{j=1}^m\right),
\]
with uniform convergence on compact time intervals for the walks and the product topology for the arrays. For each $n$, the array of distances $\vec X^n_{j}$ is $\sigma(\mcl Z^{n}_{j})$-measurable. {Indeed, by Lemma~\ref{lem:directed-path-KMSW}, this array of distances is completely determined by the map $M_{n\cdot a_{j-1,n},n\cdot a_{j,n}}$, which is in turn determined by the centered walk $\mathcal Z_j^n$ via the KMSW bijection.} Consequently, $\mcl Z^{n,\mathrm{out}}$ and the pairs $(\mcl Z^{n}_{j}, \vec X^n_{j})$, for $j=1,\ldots,m$, are mutually independent. Passing to the limit in the factorization of expectations of products of bounded continuous functions shows that
\[
\cntZ^{\mathrm{out}},(\cntZ_1,\vec X_1),\ldots,(\cntZ_m,\vec X_m)
\]
are mutually independent.

\medskip

\noindent{\emph{\textbf{Step 4: Conditional independence for distances between pairs with rational primal times.}}}
Let $Q_j(z,\cdot)$ be a regular conditional law of $\vec X_j$ given $\cntZ_j=z$. The preceding independence gives the joint-law factorization
\[
\operatorname{Law}(\cntZ^{\mathrm{out}},\cntZ_1,\vec X_1,\ldots,\cntZ_m,\vec X_m)=\operatorname{Law}(\cntZ^{\mathrm{out}})\otimes\bigotimes_{j=1}^m\left[\operatorname{Law}(\cntZ_j)(dz_j)\,Q_j(z_j,d \vec x_j)\right].
\]
Since $\cntZ_j$ is $\mathcal F$-measurable for all $j=1,\dots,m$, disintegrating this identity over  $(\cntZ^{\mathrm{out}},\cntZ_1,\ldots,\cntZ_m)$  yields
\begin{equation}\label{eq:cond-indep-arrays}
    \operatorname{Law}(\vec  X_1,\ldots,\vec  X_m\mid\mathcal F)=\bigotimes_{j=1}^m Q_j(\cntZ_j,\cdot).
\end{equation}
In particular, the arrays of distances (between rational points) $\vec X_1,\ldots,\vec X_m$ are conditionally independent given $\mathcal F$.

\medskip

\noindent{\emph{\textbf{Step 5: Conditional independence for general distances.}}}
It remains to recover each local function from its rational array and $\mathcal F$. 

\smallskip

We first show that $\{\mathbf q_{j,a}:a\geq1\}$ is dense in $\mathcal U_j$. We work on the probability-one event where, for every $q\in\mathbb Q$, the point $\eta(q)$ is visited exactly once by $\wt\eta$, as established at the beginning of this proof.

We first record a consequence of continuity and properness. For any $t\in\mathbb R$ such that $\eta(t)$ is visited exactly once by $\wt\eta$, denote the corresponding reflected time by $\phi(t)$. Suppose that $(s_k,r_k)\in\mathcal U$ and $s_k\to t$. For all sufficiently large $k$, we have $s_k\in[t-1,t+1]$ and $\wt\eta(r_k)=\eta(s_k)$, so $r_k\in\wt\eta^{-1}\bigl(\eta([t-1,t+1])\bigr)$.
This set is compact by continuity of $\eta$ and properness of $\wt\eta$ (Section~\ref{sect:SLES}). If a subsequence $r_{k}$ converges to $r$, continuity gives $\wt\eta(r)=\lim_{k\to\infty}\wt\eta(r_{k})=\lim_{k\to\infty}\eta(s_{k})=\eta(t)$.
Uniqueness of the reflected visit therefore implies $r=\phi(t)$. Since $(r_k)$ is eventually contained in a compact set and every convergent subsequence has limit $\phi(t)$, we obtain $r_k\to\phi(t)$.

Fix $\mathbf u=(u,\wt u)\in\mathcal U_j$ with $u\in(t_{j-1},t_j)$. For $\varepsilon>0$, the set 
\[ 
\eta([u-\varepsilon,u+\varepsilon]) \cap \wt\eta([\wt u-\varepsilon,\wt u+\varepsilon]) 
\] 
has nonempty interior, by the definition of $\mathcal U$. Recall from Section~\ref{sec-intro-lqg-area} that $\mu_\Phi$ assigns positive mass to every nonempty open set and zero mass to the multiple points of either curve. We can therefore choose a point $z=\eta(s)=\wt\eta(r)$ in this intersection that each curve visits exactly once. Taking $\varepsilon>0$ sufficiently small, we may assume that $s\in(t_{j-1},t_j)$. We also have $|s-u|\leq\varepsilon$ and $|r-\wt u|\leq\varepsilon$. Choose indices $a_k$ such that $q_{j,a_k}\to s$. The preceding observation gives $\mathbf q_{j,a_k}\to(s,r)$. Since $\varepsilon$ is arbitrary, $\mathbf u$ belongs to the closure of $\{\mathbf q_{j,a}:a\geq1\}$. If instead $u$ is an endpoint belonging to $I_j$, then $u\in\mathbb Q$ and $\wt u=\phi(u)$. Choosing $q_{j,a_k}\in(t_{j-1},t_j)$ tending to $u$ and applying the same observation gives $\mathbf q_{j,a_k}\to\mathbf u$. Thus $\{\mathbf q_{j,a}:a\geq1\}$ is dense in $\mathcal U_j$.

\smallskip

Consider now a pair $(\mathbf u,\mathbf v)\in\mathcal U_j\times\mathcal U_j$ which belongs to $\mathcal W$. If both coordinate inequalities are strict, choose rational labels $\mathbf q_{j,a_k}\to\mathbf u$ and $\mathbf q_{j,b_k}\to\mathbf v$ that preserve these inequalities. Continuity of $D$ gives
\[
    D(\mathbf u,\mathbf v)=\lim_{k\to\infty}X_{j,q_{j,a_k},q_{j,b_k}}.
\]
If a coordinate is tied, the value is zero by Lemma~\ref{lem:tied-coordinate-zero-distance}. Hence,
\[\sigma(D_j)\subseteq\mathcal F\vee\sigma(\vec X_j).\]
Since $\vec X_1,\ldots,\vec X_m$ are conditionally independent given $\mathcal F$ thanks to \eqref{eq:cond-indep-arrays}, these inclusions imply that $D_1,\ldots,D_m$ are also conditionally independent given $\mathcal F$, as claimed.
\end{proof}

Our next lemma explains how $D|_{\mathcal W_R}$ is determined by $\mathcal F$ and the local distances $ D_1,\ldots, D_m$. 
Recall the definition of the set $\mathcal U_{j}$ from \eqref{eq:defn-UjmR} and set 
\[
\overline{\mathcal U}_j:=\{(u,\wt u)\in\mathcal U:u\in[t_{j-1},t_j]\}=\mathcal U_{j}\cup\{(u,\wt u)\in\mathcal U:u=t_j\}.
\] 
Define $\overline D_j$ on $\overline{\mathcal U}_j\times\overline{\mathcal U}_j$ by
\[
\overline D_j(\mathbf u,\mathbf v):=
\begin{cases}
D(\mathbf u,\mathbf v), & \mathbf u\leq\mathbf v,\\
-\infty, & \mathbf u\nleq\mathbf v.
\end{cases}
\]
This extends $D_j$. Its boundary values can be recovered from $\mathcal F$ and $D_j$ as follows. If both coordinate inequalities are strict, Step~5 of the proof of Proposition~\ref{prop:conditionally_independent_cells} gives approximating labels in $\mathcal U_j$ with rational primal times in $(t_{j-1},t_j)$. The strict inequalities persist for all sufficiently close approximations, so continuity of $D$ on $\mathcal W$ gives the boundary value as the limit of the corresponding values of $D_j$. For an ordered pair with a tied coordinate, the value is zero by Lemma~\ref{lem:tied-coordinate-zero-distance}. For an unordered pair, the value is $-\infty$ by definition.

\begin{lem}\label{lem:lem-mead-doist-G}
For every $(\mathbf u,\mathbf v)\in\mathcal W_R$, 
\begin{equation}\label{eq:cell-metric-reconstruction}
D(\mathbf u,\mathbf v)=\sup\sum_{\ell=1}^{k}\overline{D}_{j_\ell}(\mathbf a_\ell,\mathbf b_\ell),
\end{equation}
where the supremum ranges over $0\leq k\leq m$, indices $1\leq j_1<\cdots<j_k\leq m$, and pairs of times $\mathbf a_\ell,\mathbf b_\ell\in\overline{\mathcal U}_{j_\ell}$ satisfying
\[\mathbf u\preceq\mathbf a_1\preceq\mathbf b_1\preceq\cdots\preceq\mathbf a_k\preceq\mathbf b_k\preceq\mathbf v.\]
The empty sum evaluates to $0$. 
\end{lem}

\begin{proof}
Every sum on the right-hand side of \eqref{eq:cell-metric-reconstruction} is bounded above by $D(\mathbf u,\mathbf v)$, by repeated application of the reverse triangle-inequality (Item~\ref{item:reverse-triangle-ineq} of Theorem~\ref{thm:main-res}) and nonnegativity.

For the reverse inequality, use Proposition~\ref{prop:Wn-convergence} to choose admissible discrete pairs $(\mathbf u_n,\mathbf v_n)$ converging to $(\mathbf u,\mathbf v)$, and let $P_n$ be a discrete longest path between them.

Assign each pair of times along $P_n$ the index $j\in[1,m]\cap\BB Z$ of the interval $I_j$ (introduced in \eqref{eq:time-intervals-defn}) containing its first coordinate, with coordinates below $-R$ assigned to $j=1$ and coordinates above $R$ assigned to $j=m$. By Lemma~\ref{lem:directed-path-KMSW}, both coordinates are nondecreasing along $P_n$. Consequently, the pairs assigned to each index form a single (possibly empty) consecutive portion of $P_n$ and the indices of these portions are strictly increasing. After passing to a subsequence, we may assume that the number $k\leq m$ of nonempty portions and their indices $j_1<\cdots<j_k$ do not depend on $n$. Let $\mathbf a_{\ell,n}$ and $\mathbf b_{\ell,n}$ be the first and last pairs of times in the $\ell$th portion of $P_n$.

The rescaled length of each portion is at most $D^n(\mathbf a_{\ell,n},\mathbf b_{\ell,n})$, and successive portions are separated by a single discrete step. Hence
\begin{equation}\label{eq:discrete-distance-bound}
    D^n(\mathbf u_n,\mathbf v_n)\leq\sum_{\ell=1}^kD^n(\mathbf a_{\ell,n},\mathbf b_{\ell,n})+(k-1)n^{-\alpha}.
\end{equation}
Moreover, all coordinates of these endpoints lie between the corresponding coordinates of $\mathbf u_n$ and $\mathbf v_n$. After passing to a further subsequence, we may therefore assume that every $\mathbf a_{\ell,n}$ and $\mathbf b_{\ell,n}$ converges, with limits denoted by $\mathbf a_\ell$ and $\mathbf b_\ell$. Proposition~\ref{prop:Wn-convergence} gives $(\mathbf a_\ell,\mathbf b_\ell)\in\mathcal W$, and the construction implies that $\mathbf a_\ell,\mathbf b_\ell\in \overline{\mathcal U}_{j_\ell}$ and
\[
\mathbf u\preceq\mathbf a_1\preceq\mathbf b_1\preceq\cdots\preceq\mathbf a_k\preceq\mathbf b_k\preceq\mathbf v.
\]
Applying Lemma~\ref{eq:conv-impl-conv} to \eqref{eq:discrete-distance-bound} and sending $n\to\infty$, we obtain that
\[
D(\mathbf u,\mathbf v)\leq\sum_{\ell=1}^k D(\mathbf a_\ell,\mathbf b_\ell)=
\sum_{\ell=1}^k\overline D_{j_\ell}(\mathbf a_\ell,\mathbf b_\ell),
\]
where the equality follows from the definition of the boundary extensions. This is an admissible sum in \eqref{eq:cell-metric-reconstruction}, and so it proves the reverse inequality.
\end{proof}

Define
\[ 
\mathcal G:=\mathcal F\vee \sigma(D_1,\ldots,D_m). 
\] 
The boundary extensions $\overline D_j$ are also $\mathcal G$-measurable. Indeed, fix an enumeration of pairs of rational primal times in $(t_{j-1},t_j)$. For each strictly ordered boundary pair and each $k\geq1$, choose the first enumerated pair whose labels are strictly ordered and within $1/k$ of the boundary pair in the sup norm. These choices are $\mathcal F$-measurable, and the corresponding $D_j$-values converge to the desired value. On the remaining boundary pairs, the order and tie conditions are $\mathcal F$-measurable and determine the value directly.

Fix an $\mathcal F$-measurable pair $(\mathbf u,\mathbf v)\in\mathcal W_R$. For each fixed choice $1\leq j_1<\cdots<j_k\leq m$, consider the set of tuples $(\mathbf a_1,\mathbf b_1,\ldots,\mathbf a_k,\mathbf b_k)$ such that
$\mathbf a_\ell,\mathbf b_\ell\in\overline{\mathcal U}_{j_\ell}$ and $(\mathbf a_\ell,\mathbf b_\ell)\in\mathcal W_R$ for every $\ell$ and
\begin{equation}\label{eq:defn-endpoints}
    \mathbf u\preceq\mathbf a_1\preceq\mathbf b_1 \preceq\cdots\preceq\mathbf a_k\preceq\mathbf b_k\preceq\mathbf v.
\end{equation}
This is an $\mathcal F$-measurable random compact set. Hence, thanks to Lemma~\ref{lem:lem-mead-doist-G}, $D(\mathbf u,\mathbf v)$ is $\mathcal G$-measurable and so
\[
\sigma(D|_{\mathcal W_R}) \subseteq \mathcal F\vee\sigma(D_1,\ldots,D_m).
\]

Now, sample $D_1^{\prime},\ldots,D_m^{\prime}$ so that, conditionally on $\mathcal F$, they are mutually independent and independent of all the original metric data, with
\[
\mathcal L(D_j^{\prime}\mid\mathcal F) = \mathcal L(D_j\mid\mathcal F), \qquad j=1,\ldots,m.
\]
For each $j$, let $D^{(j)}$ be the function on $\mathcal W_R$ defined by \eqref{eq:cell-metric-reconstruction}, with $\overline D_j$ replaced by the boundary extension of $D_j^{\prime}$ and all other local distance functions left unchanged. The domain $\mathcal W_R$ and the admissible tuples of endpoints (recall \eqref{eq:defn-endpoints}) are $\mathcal F$-measurable and hence remain unchanged. By Proposition~\ref{prop:conditionally_independent_cells} and the measurability of the reconstruction,
\begin{equation}\label{eq:resempling-constr}
    \mathcal L(D^{(j)}\mid\mathcal F) = \mathcal L(D|_{\mathcal W_R}\mid\mathcal F).
\end{equation}
Finally, set
\[
M_R:= \sup_{(\mathbf u,\mathbf v)\in\mathcal W_R} D(\mathbf u,\mathbf v), \qquad M_R^n:= \sup_{(\mathbf u,\mathbf v)\in\mathcal W^n\cap[-R,R]^4} D^n(\mathbf u,\mathbf v)
\]
and note that these are well defined, since $((0,0),(0,0))$ belongs to both $\mathcal W_R$ and $\mathcal W^n\cap[-R,R]^4$.

\medskip

Before completing the proof of Item~\ref{item:measurability} from Theorem~\ref{thm:main-res}, we state and prove two additional preliminary estimates.

\begin{lem}\label{lem:MR-second-mom} 
The following holds
\[
    \mathbb E[M_R^2]<\infty.
\]
\end{lem}

\begin{proof}
    Integrating the upper-tail estimate \eqref{eq:cell-upper-tail} gives $\mathbb E[\LDPM(M_{-\lceil Rn\rceil,\lfloor Rn \rfloor})^2]\leq C(2Rn)^{2\alpha}$, with $C$ independent of $n$ and $R$. Combining this with \eqref{eq:local-D-bound} yields
    \[\mathbb E[(M_R^n)^2]\leq 2n^{-2\alpha}\mathbb E[\LDPM(M_{-\lceil Rn\rceil,\lfloor Rn \rfloor})^2]+8n^{-2\alpha}\leq 2C(2R)^{2\alpha}+8=:C_R.
    \]
    Moreover, \eqref{eq:H-conv-graphs} implies that $M_R^n\to M_R$ almost surely along the chosen subsequence. Fatou's lemma, therefore, gives
    \begin{equation*}
        \mathbb E[M_R^2]\leq\liminf_{n\to\infty}\mathbb E[(M_R^n)^2]\leq C_R<\infty.
    \end{equation*}
    This concludes the proof.
\end{proof}

Recall that we write $\mathbf u=(u,\wt u)$ and $\mathbf v=(v,\wt v)$. 

\begin{lem}\label{lem:small-primal-span-distance}
    For $\delta\geq0$, set{
    \[\Theta_R(\delta):=\sup\left\{D(\mathbf u,\mathbf v):(\mathbf u,\mathbf v)\in\mathcal W_R,\ v-u\leq \delta\right\},\]}
    (We use the convention that the supremum over the empty set is zero.) 
    Then,
    \begin{equation}
        \Theta_R(\delta)\to0\quad\text{almost surely as }\delta\to0.
    \label{eq:small-primal-span-distance}
    \end{equation}
\end{lem}

\begin{proof}
    Recall from Section~\ref{sec:tightness} that $D$ is continuous on $\mathcal W$. Consequently, since $\mathcal W_R$ is compact, the modulus
    \[
    \omega_R(\varepsilon):=\sup\left\{\left|D(\mathbf u,\mathbf v)-D(\mathbf u',\mathbf v')\right|:(\mathbf u,\mathbf v),(\mathbf u',\mathbf v')\in\mathcal W_R,\ \left\|(\mathbf u,\mathbf v)-(\mathbf u',\mathbf v')\right\|_\infty\leq\varepsilon\right\}
    \]
    satisfies
    \begin{equation}
        \omega_R(\varepsilon)\to0 \quad\text{almost surely as }\varepsilon\to0.
        \label{eq:continuum-modulus}
    \end{equation}

    Assume that \eqref{eq:small-primal-span-distance} does not hold. Then there exists $\varepsilon>0$, a sequence $\delta_\ell\downarrow0$, and pairs {$(\mathbf u_\ell,\mathbf v_\ell)\in\mathcal W_R$ such that $v_\ell-u_\ell\leq\delta_\ell$ and $D(\mathbf u_\ell,\mathbf v_\ell)\geq\varepsilon.$}
    By compactness, after passing to a subsequence,
    $(\mathbf u_\ell,\mathbf v_\ell)$ converges to some $(\mathbf u,\mathbf v)\in\mathcal W_R.$
    Writing $\mathbf u_\ell=(u_\ell,\wt u_\ell)$ and $\mathbf v_\ell=(v_\ell,\wt v_\ell)$, we have $0\leq v_\ell-u_\ell\leq\delta_\ell.$
    Consequently, the first coordinates of $\mathbf u$ and $\mathbf v$ coincide. Lemma~\ref{lem:tied-coordinate-zero-distance} therefore gives $D(\mathbf u,\mathbf v)=0.$
    On the other hand, \eqref{eq:continuum-modulus} gives
    \[\left|D(\mathbf u_\ell,\mathbf v_\ell)-D(\mathbf u,\mathbf v)\right|
    \leq \omega_R\left(\left\|(\mathbf u_\ell,\mathbf v_\ell)-(\mathbf u,\mathbf v)\right\|_\infty\right) \to 0,\]
    which is a contradiction. This proves \eqref{eq:small-primal-span-distance}.
\end{proof}

We are finally in a position to prove Item~\ref{item:measurability} from Theorem~\ref{thm:main-res}.

\begin{proof}[Proof of Item~\ref{item:measurability} in Theorem~\ref{thm:main-res}]
Since $\mathcal W_R$ is an $\mathcal F$-measurable random compact set, the Castaing representation theorem~\cite[Theorem~III.9]{CastaingValadier1977} gives $\mathcal F$-measurable pairs
$(\mathbf u_k^R,\mathbf v_k^R)\in\mathcal W_R$ (for $k\in\mathbb N$)
which are almost surely dense in $\mathcal W_R$ (this selection is done once for each $R$, independently of $m$). Fix $k\in\mathbb N$ and write
\[Y_k^R:=D(\mathbf u_k^R,\mathbf v_k^R),
\quad Y_k^{R,j}:=D^{(j)}(\mathbf u_k^R,\mathbf v_k^R).
\]
By Lemma~\ref{lem:MR-second-mom}, $Y_k^R$ is square-integrable.
By Proposition~\ref{prop:conditionally_independent_cells} and the resampling construction above \eqref{eq:resempling-constr}, conditionally on $\mathcal F$, the pair $(Y_k^R,Y_k^{R,j})$ is exchangeable. Consequently,
\[
\frac12\mathbb E\left[\left(Y_k^R-Y_k^{R,j}\right)^2\middle|\mathcal F\right]=\mathbb E\left[\left(Y_k^R-Y_k^{R,j}\right)_+^2\middle|\mathcal F\right],
\]
where $(Y_k^R-Y_k^{R,j})_+:=\max\{Y_k^R-Y_k^{R,j},0\}$.
{Now, applying the Efron--Stein inequality under the conditional law given $\mathcal F$ yields}
\begin{equation}\label{eq:conditional-efron-stein-one-sided}
\operatorname{Var}\left[Y_k^R\mid\mathcal F\right]\leq\sum_{j=1}^m\mathbb E\left[\left(Y_k^R-Y_k^{R,j}\right)_+^2\middle|\mathcal F\right].
\end{equation}

We now bound the effect of resampling one cell. By compactness of the sets of endpoints and continuity of the summands, the supremum in \eqref{eq:cell-metric-reconstruction} is attained. Choose a maximizer for $Y_k^R$, and let $L_j$ be its summand from the $j$th cell, with $L_j:=0$ if that cell does not occur. That is, 
\[Y_k^R=\sum_{j=1}^mL_j.\] 
Every selected endpoint pair belongs to $\mathcal W_R$ and by construction has a difference of primal times at most $2R/m$. Consequently,
\[0\leq L_j\leq\Theta_R\left(\frac{2R}{m}\right) ,\]
where $\Theta_R\left(\cdot\right)$ is as in Lemma~\ref{lem:small-primal-span-distance}. Moreover, {by the reverse triangle-inequality,} $Y_k^{R,j}\geq\sum_{i\neq j}L_i=Y_k^R-L_j$, so
\[(Y_k^R-Y_k^{R,j})_+\leq L_j.\]
The last three displayed equations give
\begin{equation}\label{eq:self-bounding-cell-influences}
\sum_{j=1}^m(Y_k^R-Y_k^{R,j})_+^2\leq\sum_{j=1}^mL_j^2\leq\Theta_R\left(\frac{2R}{m}\right)\sum_{j=1}^mL_j=\Theta_R\left(\frac{2R}{m}\right)Y_k^R.
\end{equation}

Combining \eqref{eq:conditional-efron-stein-one-sided} and \eqref{eq:self-bounding-cell-influences}, and then taking expectations, yields
\begin{equation}\label{eq:efvbiwebfoqweifh}
    \mathbb E\left[\operatorname{Var}\left[D(\mathbf u_k^R,\mathbf v_k^R)\mid\mathcal F\right]\right]\leq\mathbb E\left[\Theta_R\left(\frac{2R}{m}\right)D(\mathbf u_k^R,\mathbf v_k^R)\right].
\end{equation}
By Lemma~\ref{lem:small-primal-span-distance}, the integrand on the right converges almost surely to zero as $m\to \infty$ (recall that $(\mathbf u_k^R,\mathbf v_k^R)\in\mathcal W_R$ do not depend on $m$). Moreover,
\[0\leq\Theta_R\left(\frac{2R}{m}\right)D(\mathbf u_k^R,\mathbf v_k^R)\leq M_R^2,
\]
and $M_R^2$ is integrable by Lemma~\ref{lem:MR-second-mom}. Dominated convergence gives\[
\lim_{m\to\infty}\mathbb E\left[\Theta_R\left(\frac{2R}{m}\right)D(\mathbf u_k^R,\mathbf v_k^R)\right]=0.\]
The conditional variance on the left-hand side of \eqref{eq:efvbiwebfoqweifh} does not depend on $m$. Hence
\[
\operatorname{Var}\left[D(\mathbf u_k^R,\mathbf v_k^R)\mid\mathcal F\right]=0
\]
almost surely.
It follows that $D(\mathbf u_k^R,\mathbf v_k^R)$ is $\mathcal F$-measurable.
This holds simultaneously for every $k$. Since $D$ is continuous on $\mathcal W_R$,
\[
\operatorname{Graph}(\mathcal W_R,D)=\overline{\left\{\left((\mathbf u_k^R,\mathbf v_k^R),D(\mathbf u_k^R,\mathbf v_k^R)\right):k\in\mathbb N\right\}}.
\]
The right-hand side is an $\mathcal F$-measurable random compact set. It follows that the restriction of $D$ to $\mathcal W_R$ is $\mathcal F$-measurable in the graph topology. Letting $R$ range over the positive integers proves that
\[
D:\mathcal W\to[0,\infty)
\]
is $\mathcal F$-measurable in the local graph topology.

Thanks to the mating-of-trees theorem~\cite[Theorem 1.11]{wedges}~and~\cite[Theorem 1.16]{ig4}, 
\begin{equation*}
    \mathcal F\subseteq\sigma(\Phi,\eta) \qquad\text{and}\qquad 
    \mathcal F\subseteq\sigma(\Phi,\wt\eta).
\end{equation*}
Consequently, it follows that $D$ is measurable with respect to $(\Phi,\eta)$ (resp.\ with respect to $(\Phi,\wt\eta)$), as claimed.
\end{proof}

\subsection{Translation invariance}\label{sect:trans-inv}

Our final goal is to prove the translation invariance of the law of $(\mcl W,D)$, as stated in Item~\ref{item:translation-invariance} of Theorem~\ref{thm:main-res}.

\begin{proof}[Proof of Item~\ref{item:translation-invariance}
in Theorem~\ref{thm:main-res}]
Fix a deterministic $u\in\BB R$. We work with the coupling specified at the beginning of Section~\ref{sect:prop-sub-lim}, with $n$ ranging along the corresponding subsequence. As explained in Step~1 of the proof of Proposition~\ref{prop:conditionally_independent_cells}, almost surely, there is a unique $\wt u\in\BB R$ such that $\eta(u)=\wt\eta(\wt u)$. Set $\bd u=(u,\wt u)$.

For each $n$, let $u_n:=\frac{\lceil nu\rceil}{n}$, and let $\wt u_n\in n^{-1}\BB Z$ be the unique time such that
\[
    \eta^n(u_n)=\wt\eta^n(\wt u_n).
\]
Set $\bd u_n:=(u_n,\wt u_n)\in\mcl U^n$.
The same argument used for~\eqref{eqn:reflected_time_convergence} gives
\begin{equation}\label{eq:translation-root-convergence}
    \bd u_n\to\bd u\qquad\text{almost surely},
\end{equation}
and $\bd u\in \mcl{U}$.
Define the translated discrete domain and distance function by
\[
    \mcl W^{n,u}:=\mcl W^n-(\bd u_n,\bd u_n)\quad\text{and}\quad D^{n,u}(\bd v,\bd w) :=D^n(\bd v+\bd u_n,\bd w+\bd u_n),
    \quad(\bd v,\bd w)\in\mcl W^{n,u}.
\]
We claim that, for every $n$,
\begin{equation}\label{eq:translation-invariance-discrete}
    (\mcl W^{n,u},D^{n,u})\eqd(\mcl W^n,D^n).
\end{equation}
To see this, note that re-rooting the discrete map at $\lambda_{\lceil nu\rceil}$ amounts to replacing the encoding walk $\mcl Z$ by the walk $j\mapsto\mcl Z(j+\lceil nu\rceil)-\mcl Z(\lceil nu\rceil)$ (recall Remark~\ref{remark-kmsw-infinite}). Since $\lceil nu\rceil$ is deterministic and $\mcl Z$ has i.i.d.\ increments, this operation preserves the law of the rooted map. Moreover, by the description of the two KMSW orderings in Section~\ref{sect-discr-flow}, re-rooting the map in this way corresponds to shifting the primal and reflected KMSW time indices by $\lceil nu\rceil$ and $n\wt u_n$, respectively. Hence, each pair of re-scaled KMSW times is translated by $-\bd u_n$, while the directed distances between the corresponding edges remain unchanged. This gives \eqref{eq:translation-invariance-discrete}.

It remains to pass this identity to the limit. Set
\[
    \mcl W^u:=\mcl W-(\bd u,\bd u)\quad\text{and}\quad D^u(\bd v,\bd w):=D(\bd v+\bd u,\bd w+\bd u),\quad(\bd v,\bd w)\in\mcl W^u.
\]
We show that
\begin{equation}\label{eq:translation-invariance-convergence}
    (\mcl W^{n,u},D^{n,u}) \longrightarrow (\mcl W^u,D^u)
\end{equation}
almost surely in the local graph topology. For this purpose, recall that $\Gamma_n:=\op{Graph}(\mcl W^n,D^n)$ and $\Gamma:=\op{Graph}(\mcl W,D)$, and observe that the translated graphs are
\[
    \Gamma^{n,u} :=\op{Graph}(\mcl W^{n,u},D^{n,u}) =\Gamma_n-(\bd u_n,\bd u_n,0), \quad\text{and}\quad
    \Gamma^u :=\op{Graph}(\mcl W^u,D^u) =\Gamma-(\bd u,\bd u,0).
\]
Work on the probability-one event where \eqref{eq:H-conv-graphs} and \eqref{eq:translation-root-convergence} hold. Since the translation vectors converge, they are bounded. Consequently, for each $R>0$, the inverse translations send the portions of $\Gamma^{n,u}$ and $\Gamma^u$ over $[-R,R]^4$ into $[-m,m]^4\times\BB R$ for some integer $m$ independent of $n$. Applying \eqref{eq:H-conv-graphs} in that box, together with \eqref{eq:translation-root-convergence}, shows that, for every $\varepsilon>0$ and all sufficiently large $n$,
\[
\begin{aligned}
    \Gamma^{n,u}\cap([-R,R]^4\times\BB R)
    &\subseteq(\Gamma^u)^\varepsilon\quad\text{and}\quad
    \Gamma^u\cap([-R,R]^4\times\BB R)
    &\subseteq(\Gamma^{n,u})^\varepsilon,
\end{aligned}
\]
where the superscript $\varepsilon$ denotes the open $\varepsilon$-neighborhood in $\BB R^5$.

We have thus verified the local approximation hypotheses of Lemma~\ref{lem:regular-radii} with $\mathfrak r(\bd v,\bd w,\ell)=\max\{\|\bd v\|_\infty,\|\bd w\|_\infty\}$. It follows from the lemma that the translated truncated graphs converge in the Hausdorff distance for all but countably many radii. The characterization in Proposition~\ref{prop:top-is-polish} therefore gives \eqref{eq:translation-invariance-convergence}.

Finally, the right-hand side of \eqref{eq:translation-invariance-discrete} converges in law to $(\mcl W,D)$, and its left-hand side converges in law to $(\mcl W^u,D^u)$ by \eqref{eq:translation-invariance-convergence}. Hence $\left( \mcl W-(\bd u,\bd u), D(\cdot+\bd u,\cdot+\bd u)\right)\eqd(\mcl W,D)$, as required.
\end{proof}

\section{Proof of the applications}\label{sect:applications}

The purpose of this section is to prove the results stated in Section~\ref{sect-applications-examples} regarding finite bipolar-oriented maps and permutations, namely Theorems~\ref{thm:Baxter},~\ref{thm:strong_Baxter},~\ref{thm:plane_permutations},~\ref{thm:plane_permutations_LIS}~and~\ref{thm:Schnyder}. We first derive a conditioning estimate for walks of a fixed length. In Section~\ref{sect:applications-finite}, we establish the necessary combinatorial correspondences and prove the applications where the number of edges is fixed. We then treat plane bipolar posets with a fixed number of vertices by conditioning on the number of $(1,-1)$ increments, allowing the total walk length to vary.

\subsection{The technical input}

As in the rest of the paper, we consider a step distribution $\nu$ corresponding to some choice of weights $\Omega=(\omega_{a,b})_{a,b\geq1}$ via \eqref{eq:nu-distrib}; we still assume that \eqref{eq:ass-weights-1}, \eqref{eq:ass-weights-2} and \eqref{eq:ass-weights-3} hold.

For each positive integer $k$, let $\mathcal Z_k:[0,k]\to\mathbb R^2$ be the linearly interpolated random walk starting at $0$ with $k$ i.i.d.\ increments of law $\nu$, whose values at integer times lie in $\mathbb Z^2$. Given $\mathbf z=(z_1,z_2)\in\mathbb Z^2$ with $z_1\geq0$ and $z_2\leq0$, define
\begin{equation}\label{eq:A_n(p)}
    \mathcal A_k(\mathbf z):=\left\{\mathcal Z_k(k)=\mathbf z,\ \mathcal Z_k(t)\in[0,\infty)\times[z_2,\infty)\text{ for all }t\in[0,k]\right\}.
\end{equation}
Since the region in this definition is convex, it is equivalent to impose the containment only at integer times.

As explained in Section~\ref{sect:KMSW}, applying the KMSW bijection to an unconditioned finite walk may produce a directed map with missing boundary edges, rather than a finite bipolar-oriented map. Lemma~\ref{lem:KMSW_details} identifies the appropriate conditioning: on $\mathcal A_k(\mathbf z)$, the map has $k+1$ edges, left boundary length $z_1+1$, and right boundary length $1-z_2$. We first show that this conditioning has only a polynomial cost when the endpoint is in the increment lattice and suitable accessibility assumptions hold.

Let $X=(L,R)\sim\nu$ be a random variable that has the same law as the steps of $\mathcal Z_k$, and recall the definition of $\rho$ in \eqref{eq:defn-corr}. We say that $\nu$ satisfies the assumption $(\ast)$ if $X$ fulfills the following two properties:

\begin{enumerate}
\item \emph{Moment assumption:} With
\[
    s:=\frac{\pi}{\arccos(-\rho)},
\]
we have that $\mathbb E[\|X\|^s]<\infty$. Since $\rho\in(-1,0)$, we have $s>2$.
\item \emph{Strong aperiodicity assumption:} Let $\Lambda$ be the additive subgroup of $\mathbb Z^2$ generated by $\operatorname{supp}\nu$. We require that $\Lambda$ have rank two and that the subgroup generated by
\[
    \{u-v:u,v\in\operatorname{supp}\nu\}
\]
be $\Lambda$. Equivalently, no translate of $\operatorname{supp}\nu$ is contained in a proper subgroup of $\Lambda$.
\end{enumerate}

These are the moment and lattice assumptions needed to apply~\cite[Theorem~5]{DenisovWachtel2015}. The increment law is centered by \eqref{eq:exp-var-coord}, and its covariance matrix is positive definite since $\rho\in(-1,0)$. An invertible linear transformation makes the covariance matrix the identity and sends the positive quadrant to a wedge of opening angle $\arccos(-\rho)$; see~\cite[Example~2]{DenisovWachtel2015}. The corresponding cone exponent is therefore $s$.

Given $\mathbf z=(z_1,z_2)\in\mathbb Z^2$ with $z_1\geq0$ and $z_2\leq0$, write
\[
    K_{\mathbf z}:=[0,\infty)\times[z_2,\infty),
    \qquad v_{\mathbf z}:=(0,z_2),
\]
and, for $\Delta,\delta>0$, set
\[
    D_{\mathbf z}(\Delta,\delta):=\left\{x\in K_{\mathbf z}:\|x-v_{\mathbf z}\|\geq\Delta,\quad\operatorname{dist}(x,\partial K_{\mathbf z})\geq\delta\|x-v_{\mathbf z}\|\right\}.
\]
Let $K_{\mathbf z}^+$ be the set of points $x\in K_{\mathbf z}\cap\mathbb Z^2$ for which there exists $\delta>0$ such that, for every $\Delta>0$, a random walk started at $x$ with i.i.d.\ increments of law $\nu$ has positive probability of staying in $K_{\mathbf z}$ and reaching $D_{\mathbf z}(\Delta,\delta)$ at some deterministic positive integer time. Define $\widehat K_{\mathbf z}^+$ in the same way, but with increment distributed as $-X$ instead of $X$.

\begin{lem}\label{lem:cone_estimate}
Suppose that $\nu$ satisfies $(\ast)$. Fix $\mathbf z=(z_1,z_2)\in\Lambda$ with $z_1\geq0$ and $z_2\leq0$, and assume that $(0,0)\in K_{\mathbf z}^+$ and $\mathbf z\in\widehat K_{\mathbf z}^+$.
There exist $c>0$ and $k_0\in\mathbb N$, depending on $\nu$ and $\mathbf z$, such that, for every integer $k\geq k_0$,
\[
    \mathbb P[\mathcal A_k(\mathbf z)]\geq c\,k^{-1-\pi/\arccos(-\rho)}.
\] Here, $\mathcal A_k(\mathbf z)$ is as defined in \eqref{eq:A_n(p)}.
\end{lem}

\begin{proof}
Set $m=\lceil k/2\rceil$ and $B_k=\Lambda\cap[\sqrt{k},2\sqrt{k}]^2$. Write $E_{a,b}$ for the event that $\mathcal Z_k(j)\in K_{\mathbf z}$ for all $a\le j\le b$. Reversing a path from $x$ to $\mathbf z$ gives a path of the same weight from $\mathbf z$ to $x$ for the walk with increments of law $-X$. Since $\mathbf z\in\Lambda$, the two walks give rise to the same lattice.

For $y\in\mathbb Z^2$, we have that $y\in K_{\mathbf z}$ if and only if $y+(1,1-z_2)\in(0,\infty)^2$. After this translation and a linear change of coordinates normalizing the covariance, the accessibility assumptions and~\cite[Theorems~1~and~5]{DenisovWachtel2015}\footnote{Theorem 1 in that paper yields positivity
of a certain harmonic function at the starting point of each walk. Then, the uniform local limit
control provided by Theorem 5 there gives the claimed estimates.} imply the existence of a constant
$c>0$ such that, for all sufficiently large $k$ and all $x\in B_k$,
\begin{align}
    \mathbb P[\mathcal Z_k(m)=x,\ E_{0,m}]
    &\ge c k^{-1-s/2}, \label{eq:pointwise_control_1}\\
    \mathbb P[\mathcal Z_k(k)=\mathbf z,\ E_{m,k}
      \mid \mathcal Z_k(m)=x]
    &\ge c k^{-1-s/2}. \label{eq:pointwise_control_2}
\end{align}
By the Markov property, multiplying these bounds and summing over $x\in B_k$ gives
\[
    \mathbb P[\mathcal A_k(\mathbf z)]\ge c^2 |B_k| k^{-2-s}.
\]
Since $\Lambda$ has rank two, $|B_k|\ge c'k$ for all sufficiently large $k$, which proves the lemma.
\end{proof}

Proposition~\ref{prop:concentration_around_median} and Lemma~\ref{lem:cone_estimate}, together with Corollary~\ref{cor:scaling_m}, have the following consequence.

\begin{cor}\label{cor:conditioned_diameter_growth}
Assume all the hypotheses of Lemma~\ref{lem:cone_estimate}, including $\mathbf z\in\Lambda$ and the two accessibility conditions. Let $M_{0,k}$ be the directed map, possibly with missing boundary edges, obtained by applying the KMSW bijection to $\mathcal Z_k$. There exist constants $c_0,C_0>0$ such that
\begin{equation}\label{eq:estimate_ldp_Ak}
    \mathbb P\left[c_0 k^\alpha(\log k)^{-2\alpha}\leq\LDPM(M_{0,k})\leq C_0 k^\alpha(\log k)^2\,\middle|\,\mathcal A_k(\mathbf z)\right]\longrightarrow1.
\end{equation}
In particular, for every $\varepsilon>0$,
\begin{equation}\label{eq:finite_LDP_growth}
    \mathbb P\left[k^{\alpha-\varepsilon}\leq\LDPM(M_{0,k}) \leq k^{\alpha+\varepsilon} \,\middle|\,\mathcal A_k(\mathbf z) \right]\longrightarrow1 \qquad\text{as }k\to\infty,
\end{equation}
where $\alpha$ is defined in \eqref{eq:defn-alpha}.
\end{cor}

\begin{proof}
By Proposition~\ref{prop:concentration_around_median} and Lemma~\ref{lem:cone_estimate}, there exist $c,C>0$ such that, for all sufficiently large $k$, all $\varepsilon\in(0,1)$ with $\lfloor\varepsilon k\rfloor\geq1$, and all $A>0$,
\begin{equation}\label{eq:concentration_LDP_cone1}
    \mathbb P\left[\LDPM(M_{0,k})<m(\lfloor\varepsilon k\rfloor)\,\middle|\,\mathcal A_k(\mathbf z)\right]\leq C k^{1+\pi/\arccos(-\rho)}e^{-c/\varepsilon}
\end{equation}
and
\begin{equation}\label{eq:concentration_LDP_cone2}
    \mathbb P\left[\LDPM(M_{0,k})\geq A m(k) \,\middle|\,\mathcal A_k(\mathbf z)\right] \leq C k^{1+\pi/\arccos(-\rho)}e^{-cA}.
\end{equation}
Here $c$ and $C$ may depend on $\nu$ and $\mathbf z$, but are independent of $k$, $\varepsilon$, and $A$.

Take $\varepsilon=(\log k)^{-2}$ and $A=(\log k)^2$. Using Corollary~\ref{cor:scaling_m} and the fact that
\[
    \left\lfloor\frac{k}{(\log k)^2}\right\rfloor\geq\frac{k}{2(\log k)^2}
\]
for all sufficiently large $k$, we obtain constants $c_0,C_0>0$ such that the probability of the complement of the event displayed in \eqref{eq:estimate_ldp_Ak} is at most
\[
    C k^{1+\pi/\arccos(-\rho)}e^{-c(\log k)^2}=o(1).
\]
Since fixed powers of $\log k$ are of order $k^{o(1)}$, this also proves \eqref{eq:finite_LDP_growth}.
\end{proof}

\subsection{Finite maps and permutations}\label{sect:applications-finite}

We now prove Theorems~\ref{thm:Baxter},~\ref{thm:strong_Baxter},~\ref{thm:plane_permutations},~\ref{thm:plane_permutations_LIS}~and~\ref{thm:Schnyder}.

\medskip

\noindent\textbf{\emph{Baxter permutations and uniform maps.}}
We first prove Theorem~\ref{thm:Baxter}. 

\begin{proof}[Proof of Theorem~\ref{thm:Baxter}]

Let $M_n$ be uniform among bipolar-oriented maps with $n$ edges, and obtain $M_n'$ by adding two source-to-sink edges, one on each side of the map. This operation is a bijection onto bipolar-oriented maps with $n+2$ edges and both boundary lengths equal to one, with inverse given by deleting the two boundary edges. Consequently, $M_n'$ is uniform among these maps, and
\[
    \LDPM(M_n')=\LDPM(M_n).
\]

The uniform measure on bipolar-oriented maps with a fixed number of edges and fixed left and right boundary lengths corresponds to the choice of weights
\[
    \omega_{a,b}=2^{-(a+b)},\qquad a,b\geq1.
\]
Indeed, for any bipolar-oriented map $\mathfrak m$ with $m$ edges and boundary lengths $\ell,r$, we have that
\begin{equation}\label{eq:applications-face-weight-product}
    \sum_{f\text{ internal}}(a_f+b_f)=2m-\ell-r.
\end{equation}
Therefore, $\prod_f2^{-(a_f+b_f)}=2^{-2m+\ell+r}$ is constant when $m$, $\ell$, and $r$ are fixed. In this case
\begin{equation}\label{eq:steps_Baxter}
    \nu(1,-1)=\frac12,\qquad
    \nu(-x,y)=2^{-x-y-3},\qquad x,y\geq0.
\end{equation}
In particular, $\rho=-1/2$ and $\gamma=\sqrt{4/3}$.
This is the increment distribution appearing in~\cite[Remark~3]{kmsw-bipolar}.

We now verify the hypotheses of Lemma~\ref{lem:cone_estimate} with $\mathbf z=0$. First, the increment law has exponential moments. Moreover, its support contains $(0,0)$, $(-1,0)$, and $(0,1)$, so the differences of points in the support generate $\mathbb Z^2$. It follows that $\Lambda=\mathbb Z^2$ and that the walk is strongly aperiodic. To check forward accessibility, consider the path started at $0$ obtained by repeating the pair of steps $(0,2)$, $(1,-1)$. This path stays in $[0,\infty)^2$, and its position increases by $(1,1)$ after each pair of steps. For the reversed walk, we can use the same construction with the pair of steps $(2,0)$, $(-1,1)$. We therefore obtain that $0\in K_0^+\cap\widehat K_0^+$.

With $k=n+1$, Lemma~\ref{lem:KMSW_details} identifies the law of $M_n'$ with the law of $M_{0,k}$ conditional on $\mathcal A_k(0)$. Corollary~\ref{cor:conditioned_diameter_growth} therefore gives
\[
    \LDPM(M_n')=n^{3/4+o(1)}
\]
in probability, because $k=n+O(1)$ and $\alpha=2/(4-\gamma^2)=3/4$. Since $\LDPM(M_n')=\LDPM(M_n)$, the assertion for $M_n$ is now proved. The assertion for $\sigma_n$ follows from the Baxter bijection and \eqref{eq:applications-Baxter-LIS} in Lemma~\ref{lem:applications-LIS-LDP}.
\end{proof}

\medskip

\noindent\textbf{\emph{Strong Baxter permutations.}}
We now prove Theorem~\ref{thm:strong_Baxter}.

\begin{proof}[Proof of Theorem~\ref{thm:strong_Baxter}]
Recall the statement of Lemma~\ref{lem:applications-strong-Baxter}. Adding two outer source-to-sink edges, one on each side of the map, preserves both the LDP-diameter and the restriction that every internal face has a boundary path of length one, since each new face has an added edge as one of its boundary paths. This operation is a bijection, whose inverse corresponds to deleting the two boundary edges. Thus, it suffices to study uniform maps in this class with $n+2$ edges and both boundary lengths equal to one.

For $q\in(0,1)$, take
\[
    \omega_{a,b}=q^{a+b}\mathbf 1_{\{a=1\}\cup\{b=1\}}.
\]
By \eqref{eq:applications-face-weight-product}, the product of the nonzero face weights on a map with $m$ edges and boundary lengths $\ell,r$ is $q^{2m-\ell-r}$. Thus, these weights give the uniform law for fixed size and boundary lengths. The centering conditions in \eqref{eq:ass-weights-2} become
\[
    \sum_{a,b\geq1}(a-1)\omega_{a,b}=\sum_{a,b\geq1}(b-1)\omega_{a,b} =\sum_{a\geq2}(a-1)q^{a+1}=\frac{q^3}{(1-q)^2}=1.
\]
The function $q\mapsto q^3/(1-q)^2$ is strictly increasing from $0$ to $\infty$ on $(0,1)$, and so it determines a unique $q$. The corresponding increment distribution is given by
\begin{align}\label{eq:strong_baxter_steps}
    \nu(1,-1)&=c,& \nu(0,0)&=cq^2,\\
    \nu(-x,0)&=cq^{x+2},\quad x\geq1,& \nu(0,y)&=cq^{y+2},\quad y\geq1,\notag
\end{align}
where $c=\left(1+\frac{q^2(1+q)}{1-q}\right)^{-1}=\frac{1-q}{1-q+q^2+q^3}$.
Using the relation $q^3=(1-q)^2$, we get
\[
    \mathbb E[L^2]=\mathbb E[R^2]=\frac{2c}{1-q}\quad\text{ and }\quad \mathbb E[LR]=-c,
\]
and so
\[
    \rho=-\frac{1-q}{2} \quad\text{ and }\quad  \gamma^2=\frac4\pi\arccos\left(\frac{1-q}{2}\right).
\]
We note that this law has exponential moments and its support contains the same steps used above to verify strong aperiodicity. Hence, the assumptions in Lemma~\ref{lem:cone_estimate} hold for $\mathbf z=0$.

With $k=n+1$, the augmented uniform map is the KMSW image of a walk of length $k$ with law \eqref{eq:strong_baxter_steps}, conditional on $\mathcal A_k(0)$. Corollary~\ref{cor:conditioned_diameter_growth} now gives its LDP exponent
\[
    \alpha=\frac{2}{4-\gamma^2}=\frac{1}{2-\frac2\pi\arccos\left(\frac{1-q}{2}\right)}\approx0.879.
\]
Removing the two added edges preserves the diameter. Finally, \eqref{eq:applications-Baxter-LIS} and Lemma~\ref{lem:applications-strong-Baxter} transfer the result to uniform strong Baxter permutations.
\end{proof}

\medskip

\noindent\textbf{\emph{Plane bipolar posets counted by edges.}}
In order to study this model and prove Theorem~\ref{thm:plane_permutations}, we will add a two-edge source-to-sink path on each side of the map, with a new intermediate vertex on each path, so that both boundary lengths become two.

\begin{proof}[Proof of Theorem~\ref{thm:plane_permutations}]
For $n\geq2$, adding a two-edge source-to-sink path on each side sends a uniform plane bipolar poset $P_n$ with $n$ edges to a uniform plane bipolar poset $P_n'$ with $n+4$ edges and boundary lengths two. It preserves the LDP-diameter.

Let $q=q_{\mathrm e}\in(0,1)$ satisfy $q^4=(1-q)^3$, and take
\[
    \omega_{a,b}=q^{a+b}\mathbf1_{\{a\geq2,\ b\geq2\}}.
\]
By \eqref{eq:applications-face-weight-product}, these weights give the uniform law on plane bipolar posets with fixed edge count and boundary lengths. Moreover,
\[
    \sum_{a,b\geq2}(a-1)q^{a+b}=\sum_{a,b\geq2}(b-1)q^{a+b}=\frac{q^4}{(1-q)^3}=1.
\]
The left-hand side of the above display is strictly increasing from $0$ to $\infty$ as a function of $q\in(0,1)$, so the solution is unique. The increment distribution is given by
\begin{equation}\label{eq:plane_poset_edge_steps}
    \nu_{\mathrm e}(1,-1)=c_{\mathrm e},\qquad \nu_{\mathrm e}(-x,y)=c_{\mathrm e}q^{x+y+2},\quad x,y\geq1, \qquad c_{\mathrm e}=\frac1{2-q}.
\end{equation}
Indeed, the sum of the face weights is $q^4/(1-q)^2=1-q$. A direct computation yields
\[
    \mathbb E[L^2]=\mathbb E[R^2]=\frac{2c_{\mathrm e}}{1-q},\qquad\mathbb E[LR]=-\frac{c_{\mathrm e}(2-q)}{1-q},
\]
so that $\rho_{\mathrm e}=-(2-q)/2$.

One can check (using arguments that closely resemble the ones above) that Lemma~\ref{lem:cone_estimate} holds with $\mathbf z=(1,-1)$ and $K_{\mathbf z}=[0,\infty)\times[-1,\infty)$. Moreover, by Lemma~\ref{lem:KMSW_details}, $P_n'$ is encoded by a walk with $k=n+3$ increments of law \eqref{eq:plane_poset_edge_steps}, conditional on $\mathcal A_k((1,-1))$. Hence, Corollary~\ref{cor:conditioned_diameter_growth} gives the exponent
\[
    \alpha=\frac{1}{2-\frac2\pi\arccos(-\rho_{\mathrm e})}=\frac{1}{2-\frac2\pi\arccos\left(\frac{2-q_{\mathrm e}}2\right)}\approx0.659,
\]
which proves the theorem.
\end{proof}

\medskip

\noindent\textbf{\emph{Plane bipolar posets counted by vertices and plane permutations.}}
We now prove Theorem~\ref{thm:plane_permutations_LIS}. The proof of this result is more intricate than the previous ones, since conditioning on the number of vertices of a map does not fix the length of the generating walk.

\begin{proof}[Proof of Theorem~\ref{thm:plane_permutations_LIS}]
We first prove the diameter statement for a uniform plane bipolar poset with $N$ vertices, where $N\geq3$. At the end we set $N=n+2$ and use the plane-permutation bijection.

\medskip

\noindent\emph{Step 1: The increment law.}
Set
\[
    q=q_{\mathrm v}:=\frac{3-\sqrt5}{2}\] 
and $p:=1-q$, so that $p^2=q$. Take
\[
    \omega_{a,b}=\frac{q^{a+b-2}}p\, \mathbf1_{\{a\geq2,\ b\geq2\}}.
\]
These weights satisfy our moment and non-degeneracy assumptions, and
\[
    \sum_{a,b\geq2}(a-1)\omega_{a,b}=\sum_{a,b\geq2}(b-1)\omega_{a,b}=\frac{q^2}{p^4}=1.
\]
The associated increment law is
\begin{equation}\label{eq:plane_poset_vertex_steps}
    \nu_{\mathrm v}(1,-1)=p,\qquad \nu_{\mathrm v}(-x,y)=q^{x+y},\quad x,y\geq1.
\end{equation}
The total mass is $p+q^2/p^2=p+q=1$, and both coordinates have mean zero because $q^2/p^3=p$. In addition,
\[
    \mathbb E[L^2]=\mathbb E[R^2]=2 \quad\text{and}\quad \mathbb E[LR]=-(2-q).
\]
Therefore we obtain that 
\[
    \rho_{\mathrm v}=-\frac{2-q}{2} =-\frac{1+\sqrt5}{4}=-\cos(\pi/5), \qquad \gamma^2=\frac45, \quad\text{and}\quad \alpha=\frac58.
\]
In particular, Corollary~\ref{cor:scaling_m} and Proposition~\ref{prop:concentration_around_median} apply to unconditioned KMSW cells for this law.

\medskip

\noindent\emph{Step 2: Conditioning on the number of vertices.}
Let $\mathcal Z$ be one infinite random walk started at $0$ with i.i.d.\ increments with law as in~\eqref{eq:plane_poset_vertex_steps}, and construct the maps $M_{0,k}$ from its initial segments. Set
\[
    S_k:=\#\{1\leq j\leq k:
        \mathcal Z(j)-\mathcal Z(j-1)=(1,-1)\}.
\]
Using the initial segment of this walk in the definition of $\mathcal A_k$, define
\[
    E_{N,k}:=\mathcal A_k((1,-1))\cap\{S_k=N\} \quad \text{ and } \quad E_N:=\bigcup_{k\geq1}E_{N,k}.
\]
For a finite bipolar-oriented map without missing edges, the number of non-pole vertices is equal to the number of $(1,-1)$ increments. Indeed, a walk of length $k$ with $S_k$ such increments gives a map with $k+1$ edges and $k-S_k$ internal faces. Then, Euler's formula gives $S_k+2$ vertices. Therefore, the finite walks in $E_N$ encode exactly the plane bipolar posets with $N+2$ vertices and boundary lengths two.

We are going to write the face increments of a walk in $E_{N,k}$ as $(-x_j,y_j)$, $1\leq j\leq F$, where $F=k-N$. The endpoint condition gives
\[
    \sum_{j=1}^F x_j=N-1 \quad \text{ and } \quad \sum_{j=1}^F y_j=N-1.
\]
Since $x_j,y_j\geq1$ and $N\geq3$, it follows that
\begin{equation}\label{eq:plane_vertex_time_bounds}
    1\leq F\leq N-1\quad \text{ and } \quad N+1\leq k\leq2N-1.
\end{equation}
Every such finite walk has the same unconditioned probability,
\[
    p^N\prod_{j=1}^F q^{x_j+y_j} = p^Nq^{2N-2},
\]
independently of its length $k$.

We first note that the events $E_{N,k}$ are pairwise disjoint. Indeed, suppose that $E_{N,k}$ and $E_{N,\ell}$ both occur for some $k<\ell$. Since $S_k=S_\ell=N$, all the increments of the walk between times $k$ and $\ell$ must be face increments. In particular, the first coordinate of the walk would strictly decrease between these two times, contradicting the fact that the walk is at $(1,-1)$ at both times. Hence, on $E_N$, there is a unique time $T_N$ such that $E_{N,T_N}$ occurs. Conditional on $E_N$, the map $M_{0,T_N}$ is a uniform plane bipolar poset with $N+2$ vertices and left and right boundary lengths equal to two.

Recall that adding a directed path of two edges from the source to the sink on each side of a plane bipolar poset gives a bijection between plane bipolar posets with $N$ vertices and those with $N+2$ vertices and left and right boundary lengths equal to two. Moreover, this bijection preserves the LDP-diameter. Hence, by applying the inverse of this bijection to $M_{0,T_N}$ (i.e., by removing the two boundary paths and their intermediate vertices), we obtain a uniform plane bipolar poset with $N$ vertices whose LDP-diameter is the same as that of $M_{0,T_N}$.

\medskip

\noindent\emph{Step 3: The conditioning has polynomial probability.}
Let $b_m$ be the number of plane bipolar posets with $m+2$ vertices. The preceding boundary augmentation shows that there are exactly $b_{N-2}$ admissible finite walks in $E_N$. The asymptotic estimate in~\cite[Proposition~4.2]{fusy2024enumeration} states that, for some constant $c_*>0$,
\[
    b_m\sim c_*\Lambda_*^m m^{-6} \quad \text{and} \quad \Lambda_*:=\frac{11+5\sqrt5}{2}=\frac1{pq^2}.
\]
Using the disjointness proved above and the common probability of each finite walk, we get that
\begin{equation}\label{eq:plane_vertex_event_probability}
    \mathbb P(E_N)=b_{N-2}p^Nq^{2N-2}\sim c_*p^2q^2\,N^{-6}.
\end{equation}
(Note that conditioning the vertex-step count is not the same as fixing the total walk length.)

\medskip

\noindent\emph{Step 4: Transfer the unconditioned diameter bounds.}
The maps $M_{0,k}$ are nested, so their LDP-diameters are nondecreasing in $k$. On $E_N$, the bounds in~\eqref{eq:plane_vertex_time_bounds} give us that
\[
    \LDPM(M_{0,N})\leq\LDPM(M_{0,T_N})\leq\LDPM(M_{0,2N}).
\]
Applying Proposition~\ref{prop:concentration_around_median} and Corollary~\ref{cor:scaling_m} with the two deterministic lengths $N$ and $2N$, we obtain, by the same argument as in the proof of Corollary~\ref{cor:conditioned_diameter_growth} (before dividing by the probability of the conditioning event), that there exist constants $c_0,C_0,c_1,C_1>0$ such that
\begin{equation}\label{eq:plane_vertex_unconditioned_concentration}
    \mathbb P\left(\LDPM(M_{0,N})<c_0N^\alpha(\log N)^{-2\alpha}\text{ or } \LDPM(M_{0,2N})>C_0N^\alpha(\log N)^2\right)\leq C_1e^{-c_1(\log N)^2}
\end{equation}
for all sufficiently large $N$. Dividing by \eqref{eq:plane_vertex_event_probability}, the conditional probability of this exceptional event given $E_N$ is at most
\[
    C N^6e^{-c_1(\log N)^2}=o(1).
\]
It follows that the uniform plane bipolar poset with $N$ vertices has LDP-diameter $N^{5/8+o(1)}$ in probability.

Finally, let us set $N=n+2$. The bijection from~\cite[Proposition~5.3]{fusy2024enumeration} sends a uniform plane permutation $\sigma_n$ of size $n$ to a uniform plane bipolar poset $Q_n$ with $n+2$ vertices, and \eqref{eq:applications-plane-LIS} yields that $\op{LIS}(\sigma_n)=\LDPM(Q_n)$ under this coupling. Since $n+2=n+O(1)$, both assertions of the theorem follow.
\end{proof}

\medskip

\noindent\textbf{\emph{Schnyder wood triangulations and permutations.}} We finally prove Theorem~\ref{thm:Schnyder}.

\begin{proof}[Proof of Theorem~\ref{thm:Schnyder}]
 Schnyder's rule implies that $B_{M_n}$ has $2n+1$ edges, right boundary length one, and left boundary length two for every internal face. Each such left boundary consists of a blue edge followed by a red edge. By~\cite[Proposition~8.5]{ffno-baxter-family}, this construction is a bijection onto the class of bipolar-oriented maps with these properties.

Consider the weights
\[
    \omega_{a,b}=\mathbf1_{\{a=2\}}2^{-b},\qquad a,b\geq1.
\]
They satisfy
\eqref{eq:ass-weights-1}--\eqref{eq:ass-weights-3}, and their associated increment distribution is
\[
    \nu(1,-1)=\frac12,\qquad\nu(-k,1)=2^{-k-2},\quad k\geq0.
\]
A direct computation gives $\rho=-1/\sqrt2$, $\gamma=1$, and $\alpha=2/3$.

Let $s_n$ be the number of Schnyder wood triangulations with $n$ internal vertices. By~\cite[Theorem~8.4]{ffno-baxter-family},
\[
    s_n=\frac{6(2n)!(2n+2)!}{n!(n+1)!(n+2)!(n+3)!}\asymp16^n n^{-5}.
\]
The KMSW walk encoding $B_{M_n}$ has $n$ increments $(1,-1)$ and $n$ face increments. If its left boundary has length $\ell$, then its endpoint is $(\ell-1,0)$. Writing its face increments as $(-k_1,1),\ldots,(-k_n,1)$ and comparing first coordinates, we obtain $\sum_{i=1}^n k_i=n+1-\ell$. Thus, the probability of this encoding under the unconditioned increment law is $2^{-4n-1+\ell}\geq16^{-n}$. It follows that, for any event $E$ determined by the encoding,
\begin{equation}\label{eq:Schnyder-domination}
    \mathbb P[B_{M_n}\in E]\leq \frac{16^n}{s_n}\,\mathbb P[M_{0,2n}\in E]\leq Cn^5\mathbb P[M_{0,2n}\in E].
\end{equation}
Proposition~\ref{prop:concentration_around_median} and
Corollary~\ref{cor:scaling_m} therefore yield that
\begin{equation}\label{eq:fbibfebuifb}
    \LDPM(B_{M_n})=n^{2/3+o(1)}
\end{equation}
in probability.

\smallskip

We now prove the claim for permutations. For a two-colored bipolar map $B$, let $H_{\mathrm b}(B)$ and $H_{\mathrm r}(B)$ be the largest numbers of blue and red edges, respectively, on a directed path (counting the first edge if it has the specified color). For an internal vertex $v$ of $M$, let $e_v$ be the unique outgoing blue edge of $v$ in $M$, with its orientation reversed; see Figure~\ref{fig:sampleschnyder}. Schnyder's rule implies that $e_v$ is the rightmost incoming edge of $v$ in $B_M$, whereas the unique outgoing red edge of $v$ in $M$ is the rightmost outgoing edge of $v$ in $B_M$. By the contour descriptions preceding Lemma~\ref{lem:reachable-edges}, the edges $e_v$ therefore appear in the primal KMSW ordering in the same order as the vertices $v$ in the clockwise red-tree ordering. Similarly, they appear in the reflected KMSW ordering in the same order as the vertices $v$ in the clockwise blue-tree ordering. The finite-map version of that lemma, whose proof is the same, implies that $e_u$ can be followed by $e_v$ on a directed path if and only if $u$ precedes $v$ in both tree orderings. Joining consecutive edges of a chain gives a directed path, since the orientation is acyclic. Consequently,
\begin{equation}\label{eq:Schnyder-LIS-weighted-LDP}
    \op{LIS}(\sigma_M^r)=H_{\mathrm b}(B_M).
\end{equation}

In the KMSW encoding of $B_{M_n}$, the initial edge is the uncolored outer edge, face increments create blue edges, and increments $(1,-1)$ create red edges. We extend this coloring to the cells $M_{a,b}$ using the same rule and leaving the initial edge of each cell uncolored, and define $H_{\mathrm b}(M_{a,b})$ to be the maximal number of blue edges along a directed path in $M_{a,b}$. Analogously to~\eqref{eq:defn-m(n)}, we define the (lower) median
\[
    m_{\mathrm b}(n):=\min\left\{m\in\BB Z_{\geq 0}: \BB P[H_{\mathrm b}(M_{0,n})\leq m]\geq 1/2\right\}.
\]
The same proof of Proposition~\ref{prop:concentration_around_median} gives that, for $k\geq1$, $A>0$, and $0<u\leq1$ with $\lfloor uk\rfloor\geq1$,
\begin{align}
    \mathbb P\left[H_{\mathrm b}(M_{0,k})<m_{\mathrm b}(\lfloor uk\rfloor)\right]
    &\leq Ce^{-c/u},
    \label{eq:Schnyder-weighted-lower}\\
    \mathbb P\left[H_{\mathrm b}(M_{0,k})\geq A(m_{\mathrm b}(k)+1)\right]
    &\leq Ce^{-cA}.
    \label{eq:Schnyder-weighted-upper}
\end{align}

Reflecting the embedded triangulation and then swapping the blue and red colors preserves the uniform law on Schnyder woods. This transformation exchanges the path statistics $H_{\mathrm b}(B_{M_n})$ and $H_{\mathrm r}(B_{M_n})$. Their sum is at least $\LDPM(B_{M_n})+1$, since a longest path does not use the outer source-to-sink edge. The estimate proved in \eqref{eq:fbibfebuifb} therefore implies, for each $\delta>0$, that
\[
    \mathbb P\left[H_{\mathrm b}(B_{M_n})\geq n^{2/3-\delta}\right]
    \geq\frac12-o(1).
\]
Combining this with \eqref{eq:Schnyder-domination} and \eqref{eq:Schnyder-weighted-upper} gives
\[
    m_{\mathrm b}(2n)+1
    \geq c_\delta n^{2/3-\delta}(\log n)^{-1}.
\]
Since $m_{\mathrm b}$ is nondecreasing and $m_{\mathrm b}(k)\leq m(k)+1$, it follows that $m_{\mathrm b}(k)=k^{2/3+o(1)}$. Taking $u=(\log k)^{-2}$ in \eqref{eq:Schnyder-weighted-lower} and using \eqref{eq:Schnyder-domination} once more yields that
\[
    H_{\mathrm b}(B_{M_n})=n^{2/3+o(1)}
\]
in probability, since $n^5e^{-c(\log n)^2}\to0$. Here, the upper bound follows from $H_{\mathrm b}(B_{M_n})\leq\LDPM(B_{M_n})+1$. Therefore, the theorem's statement for $\sigma_n^r$ follows from~\eqref{eq:Schnyder-LIS-weighted-LDP}. The other cases follow by symmetry.
\end{proof}

\appendix

\section{The topology is Polish}

The goal of this section is to prove that the space $\mathcal{C}_{\bullet}[X,\BB R]$ endowed with the local graph topology of Definition~\ref{def-graph-topology} is Polish. We start with the following preliminary lemma, that was also used in Step 6 of the proof of Theorem~\ref{thm:main-res} in Section~\ref{sec:tightness}.

\begin{lem}[Regular radii]\label{lem:regular-radii}
Let $(E,d)$ be a metric space and let $\mathfrak{r}:E\to[0,\infty)$ be a $1$-Lipschitz function. Let $\Gamma\subseteq E$ be closed, and suppose that
\[
\Gamma_r:=\Gamma\cap\{\mathfrak{r}\leq r\}
\]
is nonempty and compact for every $r>0$. We call $r>0$ \textbf{regular} for $(\Gamma,\mathfrak{r})$ if 
$\Gamma_r=\overline{\Gamma\cap\{\mathfrak{r}<r\}},$
where the closure is taken in $E$. Then all but countably many $r>0$ are regular.
Moreover, let $\Gamma_n\subseteq E$ be closed sets such that $\Gamma_{n,r}:=\Gamma_n\cap\{\mathfrak{r}\leq r\}$ is nonempty and compact for every $n\in\mathbb N$ and $r>0$. Suppose that, for every $R,\varepsilon>0$, we have
\begin{equation}\label{eq:regular-radii-local-approximation}
\Gamma_{n,R}\subseteq\Gamma^\varepsilon
\qquad\text{and}\qquad
\Gamma_R\subseteq\Gamma_n^\varepsilon
\end{equation}
for all sufficiently large $n$, where $A^\varepsilon:=\{z\in E:d(z,A)<\varepsilon\}$. Then, as $n\rightarrow\infty$, 
$d_{\mathrm H}(\Gamma_{n,r},\Gamma_r)\to 0$ for every regular radius $r>0$.
In particular, this conclusion holds if there is a sequence $R_m\uparrow\infty$ such that
\begin{equation}\label{eq:ass-needed-sect4}
    d_{\mathrm H}(\Gamma_{n,R_m},\Gamma_{R_m})\to 0\qquad\text{for every }m\in\mathbb N.
\end{equation}
\end{lem}

\begin{proof}
We start with the countability assertion. For each nonregular radius $r$, choose $z_r\in\Gamma$ and $\varepsilon_r>0$ such that
\[
\mathfrak{r}(z_r)=r,\qquad d\bigl(z_r,\Gamma\cap\{\mathfrak{r}<r\}\bigr)\geq\varepsilon_r.
\]
Such a choice is possible by the definition of nonregularity. Fix $R,\varepsilon_0>0$. If $r<s\leq R$ are nonregular and $\varepsilon_r,\varepsilon_s\geq\varepsilon_0$, then $z_r\in\Gamma\cap\{\mathfrak{r}<s\}$, so
\[
d(z_r,z_s)\geq\varepsilon_s\geq\varepsilon_0.
\]
Thus the points $z_r$ with $r\leq R$ and $\varepsilon_r\geq\varepsilon_0$ form an $\varepsilon_0$-separated subset of the compact set $\Gamma_R$. There can therefore be only finitely many such radii. Taking $R\in\mathbb N$ and $\varepsilon_0\in\{1/k: k\in\mathbb N\}$ proves countability.

Now assume \eqref{eq:regular-radii-local-approximation}, and fix a regular radius $r>0$. We first show that
\begin{equation}\label{eq:efnowenfnewp}
    \sup_{z\in\Gamma_{n,r}}d(z,\Gamma_r)\to 0
\end{equation}
as $n\rightarrow\infty$. Otherwise, after passing to a subsequence, there would be $\varepsilon>0$ and $z_n\in\Gamma_{n,r}$ such that $d(z_n,\Gamma_r)\geq\varepsilon$ for every $n$. The first inclusion in \eqref{eq:regular-radii-local-approximation} gives $w_n\in\Gamma$ with $d(z_n,w_n)\to0$. Since $\mathfrak{r}$ is $1$-Lipschitz and $\mathfrak{r}(z_n)\leq r$,
\[
    \mathfrak{r}(w_n)\leq r+d(z_n,w_n),
\]
so $w_n\in\Gamma_{r+1}$ for all sufficiently large $n$. By compactness, after passing to a further subsequence, $w_n\to w$ and $z_n\to w$ for some $w\in\Gamma$. Continuity of $\mathfrak{r}$ gives $\mathfrak{r}(w)\leq r$, so $w\in\Gamma_r$, contradicting $d(z_n,\Gamma_r)\geq\varepsilon$.

For the other Hausdorff bound, fix $\varepsilon>0$. By regularity and compactness of $\Gamma_r$, there are finitely many points $w_1,\ldots,w_N\in\Gamma\cap\{\mathfrak{r}<r\}$ whose open $\varepsilon/2$-neighborhoods cover $\Gamma_r$. The second inclusion in \eqref{eq:regular-radii-local-approximation} gives, for each $i$, points $w_{i,n}\in\Gamma_n$ such that $w_{i,n}\to w_i$. Since $\mathfrak{r}(w_i)<r$, continuity of $\mathfrak{r}$ implies that $w_{i,n}\in\Gamma_{n,r}$ for all sufficiently large $n$. There are only finitely many $i$, so, for all sufficiently large $n$,
\begin{equation}\label{eq:ewifbweuobf}
    \sup_{z\in\Gamma_r}d(z,\Gamma_{n,r})<\varepsilon.
\end{equation}
Combining the two estimates in~\eqref{eq:efnowenfnewp} and~\eqref{eq:ewifbweuobf} proves the asserted Hausdorff convergence.

Finally, suppose that convergence holds at every radius $R_m$, as stated in \eqref{eq:ass-needed-sect4}. Given $R,\varepsilon>0$, choose $m$ with $R_m\geq R$. For all sufficiently large $n$, $d_{\mathrm H}(\Gamma_{n,R_m},\Gamma_{R_m})<\varepsilon$. Since $\Gamma_{n,R}\subseteq\Gamma_{n,R_m}$ and $\Gamma_R\subseteq\Gamma_{R_m}$, this implies both inclusions in \eqref{eq:regular-radii-local-approximation}. Therefore, the last assertion in the lemma statement immediately follows.
\end{proof}

Recall the definition of the local graph topology from Definition~\ref{def-graph-topology}.

\begin{prop}\label{prop:top-is-polish}
On the space $\mathcal{C}_{\bullet}[X,\BB R]$,
\begin{equation}\label{eq:LG-conv}
d_{\mathrm{LG}}\bigl((A_n,f_n),(A,f)\bigr)\to 0,
\end{equation}
if and only if, for all but countably many $r>0$,
\begin{equation}\label{eq:trunc-haus-conv}
    d_{\mathrm H}\left(\op{Graph}(A_n\cap\overline{B_r(0)},f_n),\op{Graph}(A\cap\overline{B_r(0)},f)\right)\to 0.
\end{equation}
Moreover, the space $\mathcal{C}_{\bullet}[X,\BB R]$ endowed with the
local graph topology of Definition~\ref{def-graph-topology} is Polish.
\end{prop}

\begin{proof} The proof is an application of the results in~\cite{Beer2014}, but we provide a proof that is comprehensible for readers who are not familiar with the results in~\cite{Beer2014}.

\medskip

\noindent\emph{\textbf{Step 1: Recalling the notion of $P(\mathcal{K})$-convergence.}} We first recall the notion of $P(\mathcal{K})$-convergence from~\cite{Beer2014}, since it will be used to prove both parts of the proposition statement. 

Let $\mathcal{C}[X,\BB R]$ denote the space of continuous partial maps $(A,f)$, where $A\subset X$ is nonempty and closed and $f:A\to\BB R$ is continuous. Let $\mathcal{K}$ denote the collection of subsets of $X$ with compact closure. Recall that $(A_n,f_n)$ is said to be $P(\mathcal{K})$-convergent to $(A,f)$ if, for every $K\in\mathcal{K}$ and every $\varepsilon>0$, eventually 
\begin{equation}\label{eq:inclus-1}
    \op{Graph}(A_n,f_n)\cap(K\times\BB R) \subset \bigl(\op{Graph}(A,f)\bigr)^\varepsilon
\end{equation}
and 
\begin{equation}\label{eq:inclus-2}
    \op{Graph}(A,f)\cap(K\times\BB R) \subset \bigl(\op{Graph}(A_n,f_n)\bigr)^\varepsilon,
\end{equation} 
where the $\varepsilon$-neighborhoods are taken in $X\times\BB R$. Since $X$ is proper, every $K\in\mathcal{K}$ is contained in $\overline{B_R(0)}$ for some $R>0$, and each $\overline{B_R(0)}$ belongs to $\mathcal{K}$. Hence it is enough to verify the preceding inclusions for $K=\overline{B_R(0)}$, with $R>0$.

We will prove that \eqref{eq:LG-conv} and \eqref{eq:trunc-haus-conv} are equivalent by establishing the chain of implications: \eqref{eq:trunc-haus-conv} implies \eqref{eq:LG-conv}, which implies $P(\mathcal{K})$-convergence, which in turn implies \eqref{eq:trunc-haus-conv}. This triple characterization then will be also used in Step 3 to conclude that the space $\mathcal{C}_{\bullet}[X,\BB R]$ endowed with the
local graph topology of Definition~\ref{def-graph-topology} is Polish.

\medskip

\noindent\emph{\textbf{Step 2: Proof of the claimed characterization of convergence.}}  
If the truncated graphs convergence as in \eqref{eq:trunc-haus-conv} for all but countably many $r>0$, then the dominated convergence theorem, applied to \eqref{eq:local-graph-distance}, gives \eqref{eq:LG-conv}.

Now assume that the convergence in~\eqref{eq:LG-conv} holds.
For every fixed $R>0$, we have \[ \int_R^{R+1} e^{-r} \Bigl( 1\wedge d_{\mathrm H}\left( \op{Graph}(A_n\cap\overline{B_r(0)},f_n), \op{Graph}(A\cap\overline{B_r(0)},f) \right) \Bigr)\,dr \to 0. \] We may therefore choose $r_n\in(R,R+1)$ such that \[ d_{\mathrm H}\left( \op{Graph}(A_n\cap\overline{B_{r_n}(0)},f_n), \op{Graph}(A\cap\overline{B_{r_n}(0)},f) \right) \to 0. \] Since $\overline{B_R(0)}\subset\overline{B_{r_n}(0)}$, this implies the two inclusions in \eqref{eq:inclus-1} and \eqref{eq:inclus-2} defining $P(\mathcal{K})$-convergence on $\overline{B_R(0)}$. Hence $(A_n,f_n)$ is $P(\mathcal{K})$-convergent to $(A,f)$.

For the remaining implication, i.e.\ $P(\mathcal K)$-convergence implies \eqref{eq:trunc-haus-conv}, call $r>0$ regular for $(A,f)$ if
\[
\op{Graph}(A\cap\overline{B_r(0)},f) = \overline{\op{Graph}(A\cap B_r(0),f)}.
\]
We will apply Lemma~\ref{lem:regular-radii}  to first show that the nonregular radii form a countable set and to then obtain Hausdorff convergence at every regular radius, obtaining \eqref{eq:trunc-haus-conv}.

We use the lemma with $E:=X\times\mathbb R$ endowed with the maximum product metric $d_E$, and 
\[
\mathfrak{r}(x,t):=d_X(x,0),\qquad\Gamma_n:=\op{Graph}(A_n,f_n),\qquad\Gamma:=\op{Graph}(A,f).
\]
Note that the function $\mathfrak{r}:E\to[0,\infty)$ is $1$-Lipschitz.
Moreover, $\Gamma_n$ and $\Gamma$ are closed in $E$, because their domains are closed and their defining functions are continuous. Finally, for every $r>0$, 
\[
\begin{aligned}
\Gamma_{n,r}&:=\Gamma_n\cap\{\mathfrak{r}\leq r\}
=\op{Graph}(A_n\cap\overline{B_r(0)},f_n),\\
\Gamma_r&:=\Gamma\cap\{\mathfrak{r}\leq r\}=\op{Graph}(A\cap\overline{B_r(0)},f).
\end{aligned}
\]
These sets are nonempty and compact. Since $\Gamma\cap\{\mathfrak{r}<r\}=\op{Graph}(A\cap B_r(0),f)$, our definition of a regular radius agrees exactly with that in Lemma~\ref{lem:regular-radii}. The first assertion of the lemma therefore shows that the set of nonregular radii is countable.

It remains to verify~\eqref{eq:regular-radii-local-approximation}. Fix $R,\varepsilon>0$ and take $K:=\overline{B_R(0)}$, which belongs to $\mathcal K$ since $X$ is proper. The two inclusions defining $P(\mathcal K)$-convergence give, for all sufficiently large $n$,
\[
\Gamma_{n,R}
=
\Gamma_n\cap(K\times\mathbb R)\subseteq \Gamma^\varepsilon,\qquad\Gamma_R
=
\Gamma\cap(K\times\mathbb R)\subseteq \Gamma_n^\varepsilon.
\]
Here the $\varepsilon$-neighborhoods are taken with respect to $d_E$. These give~\eqref{eq:regular-radii-local-approximation}, and so, applying Lemma~\ref{lem:regular-radii}, we obtain
\[
d_H\left(\op{Graph}(A_n\cap\overline{B_r(0)},f_n),\op{Graph}(A\cap\overline{B_r(0)},f)\right)\to 0
\]
for every regular radius $r>0$. Since all but countably many radii are regular, this proves
\eqref{eq:trunc-haus-conv}.

\medskip

\noindent\emph{\textbf{Step 3: The space is Polish.}} 
The previous argument also shows that convergence with respect to $d_{\mathrm{LG}}$ is equivalent to $P(\mathcal{K})$-convergence on $\mathcal{C}_{\bullet}[X,\BB R]$. We now prove Polishness. Recall from \cite[Definition~4.2]{Beer2014} that the \emph{generalized compact-open topology} $\tau_B$ on $\mathcal{C}[X,\BB R]$ is generated by the sets 
\[ 
[G] := \{(A,f)\in\mathcal{C}[X,\BB R]:A\cap G\neq\emptyset\}, 
\] 
where $G\subset X$ is open, and 
\begin{equation}\label{eq:gen-sets}
    [K:I] := \{(A,f)\in\mathcal{C}[X,\BB R]:f(A\cap K)\subset I\},
\end{equation}
where $K\subset X$ is compact and $I\subset\BB R$ is open, possibly empty. Since $X$ is a proper metric space it is also locally compact, and so~\cite[Theorem~4.4]{Beer2014} gives \[ \tau_B=\tau_{P(\mathcal{K})}. \] Since $X$ is proper, it is hemicompact and metrizable, and $\BB R$ is a separable Fr\'echet space. Hence \cite[Theorem~3.4]{Hola1999} implies that $(\mathcal{C}[X,\BB R],\tau_B)$ is Polish. Moreover, $\mathcal{C}_{\bullet}[X,\BB R]$ is a closed subspace, since 
\[ 
\mathcal{C}[X,\BB R]\setminus\mathcal{C}_{\bullet}[X,\BB R] = [\{0\}:\emptyset]. 
\] 
The latter is open since it is one of the generating sets in \eqref{eq:gen-sets}.
Therefore, $\mathcal{C}_{\bullet}[X,\BB R]$, endowed with the subspace topology inherited from $\tau_B$, is Polish. Finally, the first part of the proof shows that this subspace topology and the topology induced by $d_{\mathrm{LG}}$ have the same convergent sequences. Since both topologies are metrizable, they coincide. Consequently, $\mathcal{C}_{\bullet}[X,\BB R]$ endowed with the local graph topology is Polish. 
\end{proof}

\section{Combinatorial lemmas}

We record here the combinatorial facts needed in Section~\ref{sect:applications-finite} to pass between permutations and maps, and to fix the boundary lengths of the maps. 

For a finite bipolar-oriented map $\mathfrak m$, let $h(\mathfrak m)$ be the largest number of edges in a directed path from its source to its sink. Every directed path can be extended to such a path, since the orientation is finite, acyclic, and has a unique source and sink. Our edge-based convention therefore gives
\[
    \LDPM(\mathfrak m)=h(\mathfrak m)-1.
\]

\begin{lem}[Increasing subsequences and directed paths]
\label{lem:applications-LIS-LDP}
The following identities hold.
\begin{enumerate}
\item If $\sigma$ is a Baxter permutation and $M_\sigma$ is its image under the bijection of~\cite{bbf-baxter}, then
\begin{equation}\label{eq:applications-Baxter-LIS}
    \op{LIS}(\sigma)=\LDPM(M_\sigma)+1.
\end{equation}
\item If $\sigma$ is a plane permutation and $P_\sigma$ is its image under the bijection of~\cite[Section~5.1]{fusy2024enumeration}, then
\begin{equation}\label{eq:applications-plane-LIS}
    \op{LIS}(\sigma)=\LDPM(P_\sigma).
\end{equation}
\end{enumerate}
\end{lem}

\begin{proof}
For the Baxter bijection, we can use the construction from~\cite[Section~3.1 and Proposition~1]{bbf-baxter}. We assume the reader is familiar with that construction. Before suppressing the black vertices, the map is the Hasse diagram of a finite product-order poset consisting of the black permutation points and additional white points. The diagram is bipartite, every black vertex has indegree and outdegree one, and its source and sink are white. Suppressing a black vertex produces one edge of $M_\sigma$.

The black vertices encountered on any directed source-to-sink path form an increasing subsequence of $\sigma$. Conversely, the points of any increasing subsequence form a chain in this poset. Extend that chain to a saturated chain from the minimum to the maximum; the resulting Hasse-diagram path contains all the chosen black vertices. Consequently, the largest number of black vertices on such a path is exactly $\op{LIS}(\sigma)$. After suppression, this number is $h(M_\sigma)$, which proves \eqref{eq:applications-Baxter-LIS}.

For a plane permutation of size $n$, the map $P_\sigma$ is the Hasse diagram of the product order on the permutation points together with $(0,0)$ and $(n+1,n+1)$; see~\cite[Section~5.1 and Proposition~5.3]{fusy2024enumeration}. A longest chain contains $\op{LIS}(\sigma)$ permutation points and the two added poles, so its Hasse-diagram path has $\op{LIS}(\sigma)+1$ edges. Conversely, every directed source-to-sink path gives an increasing subsequence after deleting the two poles. Thus $h(P_\sigma)=\op{LIS}(\sigma)+1$, and \eqref{eq:applications-plane-LIS} follows.
\end{proof}

\begin{lem}[The strong Baxter restriction]
\label{lem:applications-strong-Baxter}
Under the Baxter bijection of~\cite{bbf-baxter}, a permutation is strong Baxter if and only if every internal face of its image has either its left or its right boundary path of length one. Hence, the bijection restricts to a bijection between strong Baxter permutations of size $n$ and bipolar-oriented maps with $n$ edges whose internal faces all have type $(1,b)$ or $(a,1)$, with $a,b\geq1$.
\end{lem}

\begin{proof}
Write $\Phi$ for the Baxter bijection. We first show that, for a Baxter permutation $\tau$, the map $\Phi(\tau)$ has an internal vertex with indegree and outdegree both at least two if and only if $\tau$ contains $2\underline{14}3$.

In the Hasse-diagram construction of~\cite[Section~3.1]{bbf-baxter}, the internal white vertices are indexed by ascents $a$ of $\tau$. Fix one such ascent and set
\[
    A:=\tau(a),\qquad B:=\tau(a+1),\qquad \ell:=\max\{\tau(i):i\leq a,\ \tau(i)<B\}.
\]
The corresponding white point is $w=(a+1/2,\ell+1/2)$. Note also that $A\leq\ell<B$. The black point $(a,\tau(a))$ is an immediate predecessor of $w$, and $(a+1,\tau(a+1))$ is an immediate successor. Indeed, there are no points with abscissa strictly between either of these points and $w$.

We claim that the indegree of $w$ is at least two if and only if there exists $i<a$ such that $A<\tau(i)<B$. Indeed, the black points below $w$ are precisely those whose index is at most $a$ and whose value is less than $B$. Recall also that every immediate predecessor of a white vertex is black, by~\cite[Proposition~1]{bbf-baxter}. Hence, if no such $i$ exists, all these black points lie below $(a,A)$, and therefore $(a,A)$ is the unique immediate predecessor of $w$. If instead such an $i$ exists, then the black point $(i,\tau(i))$ is not below $(a,A)$. Extending this point to a saturated chain ending at $w$, we obtain an immediate predecessor of $w$ which is different from $(a,A)$.

Similarly, the outdegree of $w$ is at least two if and only if there exists $k>a+1$ such that $\ell<\tau(k)<B$. We now check that this is equivalent to the existence of $k>a+1$ such that $A<\tau(k)<B$. Since $A\leq\ell$, one implication is immediate. For the other implication, suppose that $A<\tau(k)<\ell$, and choose $i\leq a$ such that $\tau(i)=\ell$. Then $i<a$, so the indices $i,a,a+1,k$ form an occurrence of $3\underline{14}2$, contradicting the fact that $\tau$ is Baxter.

Combining these observations, we obtain that the indegree and outdegree of $w$ are both at least two if and only if there exist indices $i<a<a+1<k$ such that
\[
    A<\tau(i)<B\quad\text{ and }\quad A<\tau(k)<B.
\]
Since $\tau$ avoids $3\underline{14}2$, we must have $\tau(i)<\tau(k)$, so these indices form an occurrence of $2\underline{14}3$. Conversely, every occurrence of $2\underline{14}3$ gives a corresponding white vertex whose indegree and outdegree are both at least two. Since suppressing the black vertices of degree two does not change these degrees, this proves the claim about $\Phi(\tau)$.

We now let $\sigma$ be a Baxter permutation and let $\tau=\operatorname{rev}(\sigma)$ be its reversal. By~\cite[Proposition~4]{bbf-baxter}, the map $\Phi(\tau)$ is obtained by reflecting the bipolar dual of $\Phi(\sigma)$. Each internal face of $\Phi(\sigma)$ corresponds to a non-pole vertex of this dual, and the left and right boundary lengths of the face are the indegree and outdegree of the corresponding vertex, up to interchange. Therefore, by the claim proved above, $\Phi(\sigma)$ has an internal face whose left and right boundary lengths are both at least two if and only if $\tau$ contains $2\underline{14}3$. Reversing the positions transforms this pattern into $3\underline{41}2$ in $\sigma$. Since $\sigma$ is Baxter, avoiding this additional pattern is precisely the condition that $\sigma$ is strong Baxter.
\end{proof}

\bibliography{cibib,cibib2}

@article {ig1,
    AUTHOR = {Miller, Jason and Sheffield, Scott},
     TITLE = {Imaginary geometry {I}: interacting {SLE}s},
   JOURNAL = {Probab. Theory Related Fields},
  FJOURNAL = {Probability Theory and Related Fields},
    VOLUME = {164},
      YEAR = {2016},
    NUMBER = {3-4},
     PAGES = {553--705},
      ISSN = {0178-8051},
   MRCLASS = {60J67},
  MRNUMBER = {3477777},
       DOI = {10.1007/s00440-016-0698-0},
       URL = {http://dx.doi.org/10.1007/s00440-016-0698-0},
	eprint = {\arxiv{1201.1496}}
}

@article{ig4,
    AUTHOR = {Miller, Jason and Sheffield, Scott},
     TITLE = {Imaginary geometry {IV}: interior rays, whole-plane
              reversibility, and space-filling trees},
   JOURNAL = {Probab. Theory Related Fields},
  FJOURNAL = {Probability Theory and Related Fields},
    VOLUME = {169},
      YEAR = {2017},
    NUMBER = {3-4},
     PAGES = {729--869},
      ISSN = {0178-8051},
   MRCLASS = {60J67},
  MRNUMBER = {3719057},
       URL = {https://doi.org/10.1007/s00440-017-0780-2},
   eprint = {\arxiv{1302.4738}},
}

@article{dubedat-duality,
AUTHOR = {Dub{\'e}dat, Julien},
     TITLE = {Duality of {S}chramm-{L}oewner evolutions},
   JOURNAL = {Ann. Sci. \'Ec. Norm. Sup\'er. (4)},
  FJOURNAL = {Annales Scientifiques de l'\'Ecole Normale Sup\'erieure.
              Quatri\`eme S\'erie},
    VOLUME = {42},
      YEAR = {2009},
    NUMBER = {5},
     PAGES = {697--724},
      ISSN = {0012-9593},
   MRCLASS = {60J67},
  MRNUMBER = {2571956 (2011g:60151)},
MRREVIEWER = {Dmitri B. Beliaev},
       eprint={\arxiv{0711.1884}}
       }

@article {miller-wu-dim,
    AUTHOR = {Miller, Jason and Wu, Hao},
     TITLE = {Intersections of {SLE} {P}aths: the double and cut point
              dimension of {SLE}},
   JOURNAL = {Probab. Theory Related Fields},
  FJOURNAL = {Probability Theory and Related Fields},
    VOLUME = {167},
      YEAR = {2017},
    NUMBER = {1-2},
     PAGES = {45--105},
      ISSN = {0178-8051},
   MRCLASS = {60J67 (60D05)},
  MRNUMBER = {3602842},
       DOI = {10.1007/s00440-015-0677-x},
       URL = {http://dx.doi.org/10.1007/s00440-015-0677-x},
       eprint={\arxiv{1303.4725}},
	}

@article {zhan-duality2,
    AUTHOR = {Zhan, Dapeng},
     TITLE = {Duality of chordal {SLE}, {II}},
   JOURNAL = {Ann. Inst. Henri Poincar\'e Probab. Stat.},
  FJOURNAL = {Annales de l'Institut Henri Poincar\'e Probabilit\'es et
              Statistiques},
    VOLUME = {46},
      YEAR = {2010},
    NUMBER = {3},
     PAGES = {740--759},
      ISSN = {0246-0203},
   MRCLASS = {60J67 (60H05)},
  MRNUMBER = {2682265 (2011i:60155)},
       DOI = {10.1214/09-AIHP340},
       URL = {http://dx.doi.org/10.1214/09-AIHP340},
       eprint={\arxiv{0803.2223}}
}

@article {zhan-duality1,
    AUTHOR = {Zhan, Dapeng},
     TITLE = {Duality of chordal {SLE}},
   JOURNAL = {Invent. Math.},
  FJOURNAL = {Inventiones Mathematicae},
    VOLUME = {174},
      YEAR = {2008},
    NUMBER = {2},
     PAGES = {309--353},
      ISSN = {0020-9910},
     CODEN = {INVMBH},
   MRCLASS = {60J67},
  MRNUMBER = {2439609 (2010f:60239)},
       DOI = {10.1007/s00222-008-0132-z},
       URL = {http://dx.doi.org/10.1007/s00222-008-0132-z},
       eprint={\arxiv{0712.0332}}
}

@article{bg-permuton-msrble,
       author = {{Borga}, Jacopo and {Gwynne}, Ewain},
        title = "{Reconstructing SLE-decorated Liouville quantum gravity surfaces from random permutons}",
      journal = {ArXiv e-prints},
         year = 2024,
        month = sep, 
          doi = {10.48550/arXiv.2409.15494},
archivePrefix = {arXiv},
       eprint = {\arxiv{2409.15494}},
 primaryClass = {math.PR},
       adsurl = {https://ui.adsabs.harvard.edu/abs/2024arXiv240915494B}
}

@incollection {sheffield-icm, 
    AUTHOR = {Sheffield, Scott},
     TITLE = {What is a random surface?},
 BOOKTITLE = {I{CM}---{I}nternational {C}ongress of {M}athematicians. {V}ol.
              2. {P}lenary lectures},
     PAGES = {1202--1258},
 PUBLISHER = {EMS Press, Berlin},
      YEAR = {[2023] \copyright 2023},
   MRCLASS = {60G60 (60G57 60J67 60K35)},
  MRNUMBER = {4680280},
       eprint = {\arxiv{2203.02470}},
}

@ARTICLE{bhsy-baxter-permuton, 
 Author = {Borga, Jacopo and Holden, Nina and Sun, Xin and Yu, Pu},
 Title = {Baxter permuton and {Liouville} quantum gravity},
 FJournal = {Probability Theory and Related Fields},
 Journal = {Probab. Theory Relat. Fields},
 ISSN = {0178-8051},
 Volume = {186},
 Number = {3-4},
 Pages = {1225--1273},
 Year = {2023},
 Language = {English},
 DOI = {10.1007/s00440-023-01193-w},
 URL = {hdl.handle.net/20.500.11850/593436},
 zbMATH = {7698593}, 
 eprint = {\arxiv{2203.12176}}, 
}

@incollection {ghs-mating-survey,
    AUTHOR = {Gwynne, Ewain and Holden, Nina and Sun, Xin},
     TITLE = {Mating of trees for random planar maps and {L}iouville quantum
              gravity: a survey},
 BOOKTITLE = {Topics in statistical mechanics},
    SERIES = {Panor. Synth\`eses},
    VOLUME = {59},
     PAGES = {41--120},
 PUBLISHER = {Soc. Math. France, Paris},
      YEAR = {2023},
   MRCLASS = {60J67 (82B44 83C45)},
  MRNUMBER = {4619311},
       eprint = {\arxiv{1910.04713}},
}

@book{bp-lqg-notes, 
       author = {{Berestycki}, Nathana{\"e}l and {Powell}, Ellen},
        title = "{Gaussian free field and Liouville quantum gravity}",
      PUBLISHER = {Cambridge University Press},
 	note={To appear}, 
         year = 2024, 
       eprint = {\arxiv{2404.16642}}, 
}

@article{gwynne-ams-survey,
    AUTHOR = {Gwynne, Ewain},
     TITLE = {Random surfaces and {L}iouville quantum gravity},
   JOURNAL = {Notices Amer. Math. Soc.},
  FJOURNAL = {Notices of the American Mathematical Society},
    VOLUME = {67},
      YEAR = {2020},
    NUMBER = {4},
     PAGES = {484--491},
      ISSN = {0002-9920},
   MRCLASS = {60D05 (28A80 53A70 60J67 81T40 83C45)},
  MRNUMBER = {4186266},
       DOI = {10.1090/noti},
       URL = {https://doi.org/10.1090/noti},
       eprint = {\arxiv{1908.05573}},
}

@article{gm-uniqueness, 
    AUTHOR = {Gwynne, Ewain and Miller, Jason},
     TITLE = {Existence and uniqueness of the {L}iouville quantum gravity
              metric for {$\gamma\in(0,2)$}},
   JOURNAL = {Invent. Math.},
  FJOURNAL = {Inventiones Mathematicae},
    VOLUME = {223},
      YEAR = {2021},
    NUMBER = {1},
     PAGES = {213--333},
      ISSN = {0020-9910},
   MRCLASS = {83C45 (30F99 58 60)},
  MRNUMBER = {4199443},
       DOI = {10.1007/s00222-020-00991-6},
       URL = {https://doi.org/10.1007/s00222-020-00991-6},
   eprint = {\arxiv{1905.00383}},
}

@article{local-metrics,
    AUTHOR = {Gwynne, Ewain and Miller, Jason},
     TITLE = {Local metrics of the {G}aussian free field},
   JOURNAL = {Ann. Inst. Fourier (Grenoble)},
  FJOURNAL = {Universit\'{e} de Grenoble. Annales de l'Institut Fourier},
    VOLUME = {70},
      YEAR = {2020},
    NUMBER = {5},
     PAGES = {2049--2075},
      ISSN = {0373-0956},
   MRCLASS = {60D05 (60G15 60G60)},
  MRNUMBER = {4245606},
       URL = {http://aif.cedram.org/item?id=AIF_2020__70_5_2049_0},
   eprint = {\arxiv{1905.00379}},
}

@article{dddf-lfpp,
    AUTHOR = {Ding, Jian and Dub\'{e}dat, Julien and Dunlap, Alexander and
              Falconet, Hugo},
     TITLE = {Tightness of {L}iouville first passage percolation for
              {$\gamma \in (0,2)$}},
   JOURNAL = {Publ. Math. Inst. Hautes \'{E}tudes Sci.},
  FJOURNAL = {Publications Math\'{e}matiques. Institut de Hautes \'{E}tudes
              Scientifiques},
    VOLUME = {132},
      YEAR = {2020},
     PAGES = {353--403},
      ISSN = {0073-8301},
   MRCLASS = {60K35 (60G15 83C45)},
  MRNUMBER = {4179836},
       DOI = {10.1007/s10240-020-00121-1},
       URL = {https://doi.org/10.1007/s10240-020-00121-1},
       eprint = {\arxiv{1904.08021}},
}

@ARTICLE{gms-tutte, 
    AUTHOR = {Ewain Gwynne and Jason Miller and Scott Sheffield},
     TITLE = {The {T}utte embedding of the mated-{CRT} map converges to {L}iouville quantum gravity},
   JOURNAL = {Ann. Probab.},
  FJOURNAL = {Annals of Probability},
      YEAR = {2021},
    VOLUME = {49},
    NUMBER = {4},
     PAGES = {1677-1717},
      ISSN = {0091-1798},
       DOI = {10.1214/20-AOP1487},
      SICI = {0091-1798(2021)49:4<1677:TTEOTM>2.0.CO;2-Z},
   eprint = {\arxiv{1705.11161}},
}

@article{shef-kpz,
       AUTHOR = {Duplantier, Bertrand and Sheffield, Scott},
     TITLE = {Liouville quantum gravity and {KPZ}},
   JOURNAL = {Invent. Math.},
  FJOURNAL = {Inventiones Mathematicae},
    VOLUME = {185},
      YEAR = {2011},
    NUMBER = {2},
     PAGES = {333--393},
      ISSN = {0020-9910},
     CODEN = {INVMBH},
   MRCLASS = {81T40 (60K35)},
  MRNUMBER = {2819163 (2012f:81251)},
MRREVIEWER = {Lee-Peng Teo},
       DOI = {10.1007/s00222-010-0308-1},
       URL = {http://dx.doi.org/10.1007/s00222-010-0308-1},
       eprint={\arxiv{0808.1560}}
       }

@article{wedges, 
    AUTHOR = {Duplantier, Bertrand and Miller, Jason and Sheffield, Scott},
     TITLE = {Liouville quantum gravity as a mating of trees},
   JOURNAL = {Ast\'{e}risque},
  FJOURNAL = {Ast\'{e}risque},
    NUMBER = {427},
      YEAR = {2021},
     PAGES = {viii+257},
      ISSN = {0303-1179},
      ISBN = {978-2-85629-941-8},
   MRCLASS = {60-02 (60D05 60J67 82B20 82B41 83C45)},
  MRNUMBER = {4340069},
       DOI = {10.24033/ast},
       URL = {https://doi.org/10.24033/ast},
   eprint = {\arxiv{1409.7055}},
}

@article{kahane,
AUTHOR = {Kahane, Jean-Pierre},
     TITLE = {Sur le chaos multiplicatif},
   JOURNAL = {Ann. Sci. Math. Qu\'ebec},
  FJOURNAL = {Annales des Sciences Math\'ematiques du Qu\'ebec},
    VOLUME = {9},
      YEAR = {1985},
    NUMBER = {2},
     PAGES = {105--150},
      ISSN = {0707-9109},
   MRCLASS = {60G57 (60G42)},
  MRNUMBER = {829798 (88h:60099a)},
MRREVIEWER = {S. D. Chatterji}
}

@article {rhodes-vargas-log-kpz,
    AUTHOR = {Rhodes, R{\'e}mi and Vargas, Vincent},
     TITLE = {K{PZ} formula for log-infinitely divisible multifractal random
              measures},
   JOURNAL = {ESAIM Probab. Stat.},
  FJOURNAL = {ESAIM. Probability and Statistics},
    VOLUME = {15},
      YEAR = {2011},
     PAGES = {358--371},
      ISSN = {1292-8100},
   MRCLASS = {60G57 (28A78 28A80 60E07)},
  MRNUMBER = {2870520},
MRREVIEWER = {Makoto Yamazato},
       DOI = {10.1051/ps/2010007},
       URL = {http://dx.doi.org/10.1051/ps/2010007},
      eprint={\arxiv{0807.1036}}
}

@ARTICLE{lqg-tbm1,
    AUTHOR = {Miller, Jason and Sheffield, Scott},
     TITLE = {Liouville quantum gravity and the {B}rownian map {I}: the
              {${\mathrm QLE}(8/3,0)$} metric},
   JOURNAL = {Invent. Math.},
  FJOURNAL = {Inventiones Mathematicae},
    VOLUME = {219},
      YEAR = {2020},
    NUMBER = {1},
     PAGES = {75--152},
      ISSN = {0020-9910},
   MRCLASS = {60D05 (60J67 60J80 83C45)},
  MRNUMBER = {4050102},
       DOI = {10.1007/s00222-019-00905-1},
       URL = {https://doi.org/10.1007/s00222-019-00905-1},
   eprint = {\arxiv{1507.00719}}, 
}

@article{lqg-tbm2,
    AUTHOR = {Miller, Jason and Sheffield, Scott},
     TITLE = {Liouville quantum gravity and the {B}rownian map {II}:
              {G}eodesics and continuity of the embedding},
   JOURNAL = {Ann. Probab.},
  FJOURNAL = {The Annals of Probability},
    VOLUME = {49},
      YEAR = {2021},
    NUMBER = {6},
     PAGES = {2732--2829},
      ISSN = {0091-1798},
   MRCLASS = {60D05 (60J67 60J80 83C45)},
  MRNUMBER = {4348679},
       DOI = {10.1214/21-aop1506},
       URL = {https://doi.org/10.1214/21-aop1506},
   eprint = {\arxiv{1605.03563}}, 
}

@ARTICLE{my-cle-uniqueness,
       author = {{Miller}, Jason and {Yuan}, Yizheng},
        title = "{Existence and uniqueness of the conformally covariant geodesic metric on non-simple conformal loop ensemble gaskets}",
      journal = {ArXiv e-prints},
         year = 2025,
        month = aug, 
archivePrefix = {arXiv},
       eprint = {\arxiv{2508.10470}},
 primaryClass = {math.PR},
       adsurl = {https://ui.adsabs.harvard.edu/abs/2025arXiv250810470M}
}

@ARTICLE{amy-cle-tightness,
       author = {{Ambrosio}, Valeria and {Miller}, Jason and {Yuan}, Yizheng},
        title = "{Tightness of approximations to metrics on non-simple conformal loop ensemble gaskets}",
      journal = {ArXiv e-prints},
         year = 2025,
        month = jul, 
          doi = {10.48550/arXiv.2507.15589},
archivePrefix = {arXiv},
       eprint = {\arxiv{2507.15589}},
 primaryClass = {math.PR},
       adsurl = {https://ui.adsabs.harvard.edu/abs/2025arXiv250715589A}
}

@article{bg-bipolar-directed,
       author = {{Borga}, Jacopo and {Gwynne}, Ewain},
        title = "{Directed distances in bipolar-oriented triangulations: exact exponents and scaling limits}",
      journal = {ArXiv e-prints},
         year = 2025,
        month = oct, 
          doi = {10.48550/arXiv.2510.26123},
archivePrefix = {arXiv},
       eprint = {\arxiv{2510.26123}},
 primaryClass = {math.PR},
       adsurl = {https://ui.adsabs.harvard.edu/abs/2025arXiv251026123B}
}

@article {ffno-baxter-family,
    AUTHOR = {Felsner, Stefan and Fusy, \'{E}ric and Noy, Marc and Orden, David},
     TITLE = {Bijections for {B}axter families and related objects},
   JOURNAL = {J. Combin. Theory Ser. A},
  FJOURNAL = {Journal of Combinatorial Theory. Series A},
    VOLUME = {118},
      YEAR = {2011},
    NUMBER = {3},
     PAGES = {993--1020},
      ISSN = {0097-3165},
   MRCLASS = {05A05 (05A15 05A19 05C10 05C30)},
  MRNUMBER = {2763051},
MRREVIEWER = {Paul Klingsberg},
       DOI = {10.1016/j.jcta.2010.03.017},
       URL = {https://doi.org/10.1016/j.jcta.2010.03.017},
       eprint={\arxiv{0803.1546}}
}

@ARTICLE{bl-higher-permuton,
       author = {{Borga}, Jacopo and {Lin}, Andrew},
        title = "{High-dimensional permutons: theory and applications}",
      journal = {ArXiv e-prints},
         year = 2024,
        month = dec, 
          doi = {10.48550/arXiv.2412.19730},
archivePrefix = {arXiv},
       eprint = {\arxiv{2412.19730}},
 primaryClass = {math.PR},
       adsurl = {https://ui.adsabs.harvard.edu/abs/2024arXiv241219730B}
}

@article {bbf-baxter,
    AUTHOR = {Bonichon, Nicolas and Bousquet-M\'{e}lou, Mireille and Fusy, \'{E}ric},
     TITLE = {Baxter permutations and plane bipolar orientations},
   JOURNAL = {S\'{e}m. Lothar. Combin.},
  FJOURNAL = {S\'{e}minaire Lotharingien de Combinatoire},
    VOLUME = {61A},
      YEAR = {2009/11},
     PAGES = {Art. B61Ah, 29},
   MRCLASS = {05A15 (05A05 05A19 05C30)},
  MRNUMBER = {2734180},
MRREVIEWER = {Timothy Y. Chow},
eprint={\arxiv{0805.4180}} 
}

@inproceedings{schnyder-embedding,
	author = {Schnyder, Walter},
	title = {Embedding Planar Graphs on the Grid},
	booktitle = {Proceedings of the First Annual ACM-SIAM Symposium on Discrete Algorithms},
	series = {SODA '90},
	year = {1990},
	isbn = {0-89871-251-3},
	location = {San Francisco, California, USA},
	pages = {138--148},
	numpages = {11},
	url = {http://dl.acm.org/citation.cfm?id=320176.320191},
	acmid = {320191},
	publisher = {Society for Industrial and Applied Mathematics},
	address = {Philadelphia, PA, USA},
}

@article {schnyder-poset,
    AUTHOR = {Schnyder, Walter},
     TITLE = {Planar graphs and poset dimension},
   JOURNAL = {Order},
  FJOURNAL = {Order. A Journal on the Theory of Ordered Sets and its
              Applications},
    VOLUME = {5},
      YEAR = {1989},
    NUMBER = {4},
     PAGES = {323--343},
      ISSN = {0167-8094},
   MRCLASS = {06A07 (05C10 05C75)},
  MRNUMBER = {1010382},
MRREVIEWER = {Graham Brightwell},
       DOI = {10.1007/BF00353652},
       URL = {https://doi.org/10.1007/BF00353652},
}

@ARTICLE{hs-cardy-embedding,
    AUTHOR = {Holden, Nina and Sun, Xin},
     TITLE = {Convergence of uniform triangulations under the {C}ardy
              embedding},
   JOURNAL = {Acta Math.},
  FJOURNAL = {Acta Mathematica},
    VOLUME = {230},
      YEAR = {2023},
    NUMBER = {1},
     PAGES = {93--203},
      ISSN = {0001-5962},
   MRCLASS = {60D05 (57Q15)},
  MRNUMBER = {4567714},
       eprint = {\arxiv{1905.13207}}, 
}

@ARTICLE{ghs-map-dist,
    AUTHOR = {Gwynne, Ewain and Holden, Nina and Sun, Xin},
     TITLE = {A mating-of-trees approach for graph distances in random
              planar maps},
   JOURNAL = {Probab. Theory Related Fields},
  FJOURNAL = {Probability Theory and Related Fields},
    VOLUME = {177},
      YEAR = {2020},
    NUMBER = {3-4},
     PAGES = {1043--1102},
      ISSN = {0178-8051},
   MRCLASS = {60D05 (60G50)},
  MRNUMBER = {4126936},
       DOI = {10.1007/s00440-020-00969-8},
       URL = {https://doi.org/10.1007/s00440-020-00969-8},
   eprint = {\arxiv{1711.00723}}, 
}

@ARTICLE{lsw-schnyder-wood,
 Author = {Li, Yiting and Sun, Xin and Watson, Samuel S.},
 Title = {Schnyder woods, {{\(\mathrm{SLE}_{16}\)}}, and {Liouville} quantum gravity},
 FJournal = {Transactions of the American Mathematical Society},
 Journal = {Trans. Am. Math. Soc.},
 ISSN = {0002-9947},
 Volume = {377},
 Number = {4},
 Pages = {2439--2493},
 Year = {2024},
 Language = {English},
 DOI = {10.1090/tran/8887},
 zbMATH = {7876026},
   eprint = {\arxiv{1705.03573}},
}

@article{legall-uniqueness,
AUTHOR = {{Le Gall}, Jean-Fran{\c{c}}ois},
     TITLE = {Uniqueness and universality of the {B}rownian map},
   JOURNAL = {Ann. Probab.},
  FJOURNAL = {The Annals of Probability},
    VOLUME = {41},
      YEAR = {2013},
    NUMBER = {4},
     PAGES = {2880--2960},
      ISSN = {0091-1798},
   MRCLASS = {60D05 (05C80 60F17)},
  MRNUMBER = {3112934},
       DOI = {10.1214/12-AOP792},
       URL = {http://dx.doi.org/10.1214/12-AOP792},
eprint={\arxiv{1105.4842}}
}

@article{miermont-brownian-map,
AUTHOR = {Miermont, Gr{\'e}gory},
     TITLE = {The {B}rownian map is the scaling limit of uniform random
              plane quadrangulations},
   JOURNAL = {Acta Math.},
  FJOURNAL = {Acta Mathematica},
    VOLUME = {210},
      YEAR = {2013},
    NUMBER = {2},
     PAGES = {319--401},
      ISSN = {0001-5962},
   MRCLASS = {60D05 (05Cxx 52C17 60F05 60G57 60J65)},
  MRNUMBER = {3070569},
       DOI = {10.1007/s11511-013-0096-8},
       URL = {http://dx.doi.org/10.1007/s11511-013-0096-8},
eprint={\arxiv{1104.1606}}
}

@article {dov-dl,
    AUTHOR = {Dauvergne, Duncan and Ortmann, Janosch and Vir\'{a}g, B\'{a}lint},
     TITLE = {The directed landscape},
   JOURNAL = {Acta Math.},
  FJOURNAL = {Acta Mathematica},
    VOLUME = {229},
      YEAR = {2022},
    NUMBER = {2},
     PAGES = {201--285},
      ISSN = {0001-5962},
   MRCLASS = {60K35 (60B20 82B43)},
  MRNUMBER = {4554223},
       DOI = {10.4310/acta.2022.v229.n2.a1},
       URL = {https://doi.org/10.4310/acta.2022.v229.n2.a1},
       eprint = {\arxiv{1812.00309}},
}

@article{bm-baxter-permutation, 
    AUTHOR = {Borga, Jacopo and Maazoun, Micka\"{e}l},
     TITLE = {Scaling and local limits of {B}axter permutations and bipolar
              orientations through coalescent-walk processes},
   JOURNAL = {Ann. Probab.},
  FJOURNAL = {The Annals of Probability},
    VOLUME = {50},
      YEAR = {2022},
    NUMBER = {4},
     PAGES = {1359--1417},
      ISSN = {0091-1798},
   MRCLASS = {60C05 (05A05 60J67)},
  MRNUMBER = {4420422},
MRREVIEWER = {Elvira Di Nardo},
       DOI = {10.1214/21-aop1559},
       URL = {https://doi.org/10.1214/21-aop1559},
  eprint={\arxiv{2008.09086}}
}

@ARTICLE{borga-strong-baxter,
Author = {Borga, Jacopo},
Title = {The permuton limit of strong-{Baxter} and semi-{Baxter} permutations is the skew {Brownian} permuton},
FJournal = {Electronic Journal of Probability},
Journal = {Electron. J. Probab.},
ISSN = {1083-6489},
Volume = {27},
Pages = {53},
Note = {Id/No 158},
Year = {2022},
Language = {English},
DOI = {10.1214/22-EJP886},
zbMATH = {7628820},
eprint = {\arxiv{2112.00159}},
}

@article {fps-counting-bipolar,
    AUTHOR = {Fusy, {\'E}ric and Poulalhon, Dominique and Schaeffer, Gilles},
     TITLE = {Bijective counting of plane bipolar orientations and
              {S}chnyder woods},
   JOURNAL = {European J. Combin.},
  FJOURNAL = {European Journal of Combinatorics},
    VOLUME = {30},
      YEAR = {2009},
    NUMBER = {7},
     PAGES = {1646--1658},
      ISSN = {0195-6698},
   MRCLASS = {05A19 (05A10)},
  MRNUMBER = {2548656 (2010j:05047)},
MRREVIEWER = {A. Sapounakis},
       DOI = {10.1016/j.ejc.2009.03.001},
       URL = {http://dx.doi.org/10.1016/j.ejc.2009.03.001},
       eprint={\arxiv{arXiv:0803.0400}}
}

@article {baxter-permutation,
    AUTHOR = {Baxter, Glen},
     TITLE = {On fixed points of the composite of commuting functions},
   JOURNAL = {Proc. Amer. Math. Soc.},
  FJOURNAL = {Proceedings of the American Mathematical Society},
    VOLUME = {15},
      YEAR = {1964},
     PAGES = {851--855},
      ISSN = {0002-9939},
   MRCLASS = {54.85},
  MRNUMBER = {0184217 (32 \#1690)},
MRREVIEWER = {E. Dyer},
}

@article {dokos-pak-bipolar-permuton,
    AUTHOR = {Dokos, Theodore and Pak, Igor},
     TITLE = {The expected shape of random doubly alternating {B}axter
              permutations},
   JOURNAL = {Online J. Anal. Comb.},
  FJOURNAL = {Online Journal of Analytic Combinatorics},
    NUMBER = {9},
      YEAR = {2014},
     PAGES = {1--12},
      ISSN = {1931-3365},
   MRCLASS = {05A05 (05A15 05A16)},
  MRNUMBER = {3238333},
MRREVIEWER = {Eugenijus Manstavi{\v{c}}ius},
}

@ARTICLE{kmsw-bipolar,
    AUTHOR = {Kenyon, Richard and Miller, Jason and Sheffield, Scott and
              Wilson, David B.},
     TITLE = {Bipolar orientations on planar maps and {${\mathrm SLE}_{12}$}},
   JOURNAL = {Ann. Probab.},
  FJOURNAL = {The Annals of Probability},
    VOLUME = {47},
      YEAR = {2019},
    NUMBER = {3},
     PAGES = {1240--1269},
      ISSN = {0091-1798},
   MRCLASS = {60J67 (05C10 28C20 82B20)},
  MRNUMBER = {3945746},
       DOI = {10.1214/18-AOP1282},
       URL = {https://doi.org/10.1214/18-AOP1282}, 
   eprint = {\arxiv{1511.04068}},  
}

@article {benjamini-schramm-topology,
    AUTHOR = {Benjamini, Itai and Schramm, Oded},
     TITLE = {Recurrence of distributional limits of finite planar graphs},
   JOURNAL = {Electron. J. Probab.},
  FJOURNAL = {Electronic Journal of Probability},
    VOLUME = {6},
      YEAR = {2001},
     PAGES = {no. 23, 13 pp. (electronic)},
      ISSN = {1083-6489},
   MRCLASS = {82B41 (05C80 52C26 60G50)},
  MRNUMBER = {1873300 (2002m:82025)},
MRREVIEWER = {Olle H{\"a}ggstr{\"o}m},
       DOI = {10.1214/EJP.v6-96},
       URL = {http://dx.doi.org/10.1214/EJP.v6-96},
       eprint={\arxiv{0011019}}
}

@preamble{
   "\def\cprime{$'$} "
}

@book{lawler-book,
       AUTHOR = {Lawler, Gregory F.},
     TITLE = {Conformally invariant processes in the plane},
    SERIES = {Mathematical Surveys and Monographs},
    VOLUME = {114},
 PUBLISHER = {American Mathematical Society},
   ADDRESS = {Providence, RI},
      YEAR = {2005},
     PAGES = {xii+242},
      ISBN = {0-8218-3677-3},
   MRCLASS = {60-02 (30-02 30C35 31A15 60J65 81T40 82B27)},
  MRNUMBER = {2129588 (2006i:60003)},
MRREVIEWER = {Zhen-Qing Chen},
       }

@article{DenisovWachtel2015,
  author  = {Denisov, Denis and Wachtel, Vitali},
  title   = {Random Walks in Cones},
  journal = {Annals of Probability},
  volume  = {43},
  number  = {3},
  pages   = {992--1044},
  year    = {2015},
  doi     = {10.1214/13-AOP867}
}

@article{Hola1999,
  author  = {Hol{\'a}, {\v L}ubica},
  title   = {Complete metrizability of generalized compact-open topology},
  journal = {Topology and its Applications},
  volume  = {91},
  number  = {2},
  pages   = {159--167},
  year    = {1999},
  doi     = {10.1016/S0166-8641(97)00193-4}
}

@article{Beer2014,
  author  = {Beer, Gerald and Caserta, Agata and Di Maio, Giuseppe and Lucchetti, Roberto},
  title   = {Convergence of partial maps},
  journal = {Journal of Mathematical Analysis and Applications},
  volume  = {419},
  number  = {2},
  pages   = {1274--1289},
  year    = {2014},
  doi     = {10.1016/j.jmaa.2014.05.040}
}

@article{bgw-bipolar-universality,
       author = {{Borga}, Jacopo and {Gwynne}, Ewain  and {Wang}, Yuanzheng},
        title = "{Universality of directed distances in bipolar-oriented planar maps}",
      journal = {ArXiv e-prints},
         year = 2026,
          doi = {10.48550/arXiv.2510.26123},
archivePrefix = {arXiv},
       eprint = {\arxiv{???}},
 primaryClass = {math.PR}
}

@article{bgw-bipolar-universality-prelim,
       author = {{Borga}, Jacopo and {Gwynne}, Ewain  and {Wang}, Yuanzheng},
        title = "{Busemann functions for directed distances in bipolar-oriented planar maps}",
      journal = {ArXiv e-prints},
         year = 2026,
          doi = {10.48550/arXiv.2510.26123},
archivePrefix = {arXiv},
 primaryClass = {math.PR}
}

@article{davit-oriol-bipolar-joint,
       author = {{Kldiashvili}, Davit and Sole Pi, Oriol},
        title = "{Scaling limits for weighted Baxter permutations and
bipolar-oriented planar maps}",
      journal = {In preparation},
         year = 2026,
archivePrefix = {arXiv},
 primaryClass = {math.PR}
}

@book{CastaingValadier1977,
  author    = {Castaing, Charles and Valadier, Michel},
  title     = {Convex Analysis and Measurable Multifunctions},
  series    = {Lecture Notes in Mathematics},
  volume    = {580},
  publisher = {Springer-Verlag},
  address   = {Berlin--Heidelberg},
  year      = {1977},
  doi       = {10.1007/BFb0087685}
}

@article{bouvel2018semi,
  title={Semi-Baxter and strong-Baxter: two relatives of the Baxter sequence},
  author={Bouvel, Mathilde and Guerrini, Veronica and Rechnitzer, Andrew and Rinaldi, Simone},
  journal={SIAM Journal on Discrete Mathematics},
  volume={32},
  number={4},
  pages={2795--2819},
  year={2018},
  publisher={SIAM}
}

@article{fusy2024enumeration,
  title={On the enumeration of plane bipolar posets and transversal structures},
  author={Fusy, {\'E}ric and Narmanli, Erkan and Schaeffer, Gilles},
  journal={European Journal of Combinatorics},
  volume={116},
  pages={103870},
  year={2024},
  publisher={Elsevier}
}

@article{BaeumlerHutchcroft2026,
  author        = {B{\"a}umler, Johannes and Hutchcroft, Tom},
  title         = {On self-similar random quotients of the line},
  year          = {2026},
  eprint        = {\arxiv{2610.39953}},
  archivePrefix = {arXiv},
  primaryClass  = {math.PR},
  doi           = {10.48550/arXiv.2610.39953},
  url           = {https://arxiv.org/abs/2610.39953}
}
\bibliographystyle{hmralphaabbrv}

\end{document}